\documentclass[11pt]{amsart}
\usepackage{xcolor}
\usepackage{mathrsfs}
\usepackage{amsmath,amsthm,amssymb,amscd}
\usepackage{graphicx} 
\usepackage{booktabs} 
\usepackage[normalem]{ulem} % for \sout
\usepackage{float}
\usepackage[hyperfootnotes=false, colorlinks, linkcolor={blue}, citecolor={magenta}, filecolor={blue}, urlcolor={blue}, plainpages=false, pdfpagelabels]{hyperref}
\usepackage[overload]{textcase} 
\usepackage{mathtools}
\usepackage[numbers,sort&compress]{natbib} 
\usepackage{etoolbox} 
\apptocmd{\sloppy}{\hbadness 10000\relax}{}{} 
\usepackage[left=2.5cm, right=2.5cm, top=3cm]{geometry}
\allowdisplaybreaks
\usepackage{enumerate}
\usepackage{bm}
\usepackage{url}
\usepackage[multiple]{footmisc}

\usepackage{colonequals}
\usepackage{longtable} 
\usepackage[ampersand]{easylist}
\usepackage{ltablex,booktabs}
\usepackage{tikz}
\usetikzlibrary{calc,intersections,through,backgrounds}

\usepackage{cancel}
\usepackage{pgfplots} %%%
\pgfplotsset{compat=1.7} %%%
\colorlet{penblue}{black}
\colorlet{penred}{black}
\colorlet{navy}{black}

\newcommand{\Q}{{\mathbb Q}}
\newcommand{\Z}{{\mathbb Z}}
\newcommand{\R}{{\mathbb R}}
\newcommand{\C}{{\mathbb C}}
\newcommand{\N}{{\mathbb N}}
\newcommand{\Pj}{{\mathbb P}}
\newcommand{\F}{{\mathbb F}}

\newcommand{\p}{\mathfrak p}

\newcommand{\GL}{{\rm GL}}

\newcommand{\SL}{{\rm SL}}

\newcommand{\Sp}{{\rm Sp}}

\newcommand{\trace}{{\rm tr}}

\newcommand{\new}{{\rm new}}

\newcommand{\chk}{{\Xi}}

\newcommand{\KlQ}{Q} % Klingen subgroup 
\newcommand{\SigQ}{P} % Siegel subgroup 
\newcommand{\K}{{\rm K}}
\newcommand{\UHP}{{\mathcal H}}  % Upper Half Plane
\newcommand\Cone{{\mathcal C}_1}
\newcommand\Czero{{\mathcal C}_0}

\newcommand{\diagonedelta}{\begin{bsmallmatrix}1&\\ &\delta\end{bsmallmatrix}}
\newcommand\inv{^{-1}}
\newcommand{\bmid}{\hskip0.01in\vert \hskip0.01in}
\newcommand{\bmmid}{\hskip0.01in\vert\vert \hskip0.01in}
\newcommand\floor{\operatorname{floor}}
\newcommand{\PNZ}{\mathbb{P}(\Z/N\Z)}
\newcommand{\PkZ}{\mathbb{P}(\Z/k\Z)}
\newcommand{\ppi}{\pi}
\newcommand{\qhat}{{\hat q}}
\newcommand{\diag}{\operatorname{diag}}
\newcommand{\oneinv}{\operatorname{\text{\rm $1$-inv}}}

\newcommand{\oneinvs}{{\operatorname{\text{\rm $1$-inv}}}_s}
\newcommand{\zeroinv}{\operatorname{\text{\rm $0$-inv}}}
\newcommand{\secondzeroinv}{\Delta}
\newcommand{\thirdzeroinv}{\delta}

\newcommand{\zrep}{\begin{bsmallmatrix}a&1/N\\ -N&0\end{bsmallmatrix}}	
\newcommand{\abcd}{\begin{bsmallmatrix}a&b\\c&d\end{bsmallmatrix}}	
\newcommand{\abcdgreek}{\begin{bsmallmatrix}\alpha&\beta\\ \gamma& \delta\end{bsmallmatrix}}	
\newcommand{\Mstar}{M_{\star}}	
\newcommand{\newg}{g}	
\newcommand{\aatwo}{a_2}
\newcommand{\ddtwo}{d_2}	
\newcommand{\fftwo}{f_2}	
\newcommand{\fftwotilde}{{\tilde f}_2}	
\newcommand{\qqtwo}{q_2}	
\newcommand{\qqtwotilde}{{\tilde q}_2}	
\newcommand{\pptwo}{p_2}	
\newcommand{\bbtwo}{b_2}
\newcommand{\eetwo}{e_2}
\newcommand{\hhtwo}{h_2}
\newcommand{\gggcd}{g}
\newcommand{\GGgcd}{G}
\newcommand{\sskew}{\operatorname{skew}}
\newcommand\basisW{\mathcal B}
\newcommand\shat{\hat s}

\newcommand\antidiag{\operatorname{antidiag}}
\newcommand\Gr{\operatorname{Gr}}
\newcommand\GrisoQ{\Gr_{\Q}^{\text{\rm iso}}\left(2,4\right)}
\newcommand\GrisoC{\Gr_{\C}^{\text{\rm iso}}\left(2,4\right)}

\newcommand\CalLN{{\mathcal L}_N}
\newcommand\LamN{{\Lambda}_N}
\newcommand\LamNs{{\Lambda}_{N_s}}
\newcommand\LamNstar{{\Lambda}_N^{*}}

\newcommand\ww{\omega}
\newcommand{\SSS}{{\mathcal S}}
\newcommand\arep{a}
\newcommand\aswitch{a_o}

\newcommand{\abcdswitch}{\begin{bsmallmatrix}\aswitch&b\\c& d\end{bsmallmatrix}}	
\newcommand\aswitcho{a_o}
\newcommand\lcm{\operatorname{lcm}}  
\newcommand\tGammaone{\tilde{\Gamma}_1}
\newcommand{\KlQp}{\KlQ^{+}}
\newcommand{\KlQm}{\KlQ^{-}}
\newcommand{\KlQpm}{\KlQ^{\pm}}
\newcommand{\Gammayp}{\Gamma_y^{+}}
\newcommand{\Gammaym}{\Gamma_y^{-}}
\newcommand{\Gammaypm}{\Gamma_y^{\pm}}
\newcommand{\davetheta}{\begin{bsmallmatrix}\gggcd&t\\ 0&\delta\end{bsmallmatrix}}
\newcommand{\muhomo}{\mu}
\newcommand{\Codim}{\operatorname{Codim}}
\newcommand{\Coeff}{\operatorname{Coeff}}

\newcommand{\Eone}{E_1}
\newcommand{\Bd}{\operatorname{Bd}}
\newcommand{\tGamma}{{\tilde \Gamma}}
\newcommand{\ubar}{{\bar u}}
\newcommand{\zbar}{{\bar z}}
\newcommand{\dbar}{{\bar d}}
\newcommand{\tGoneo}{\tGammaone(\ell_1) \cap \Gamma_0(\ell_2)}
\newcommand{\IM}{\operatorname{Im}}
\newcommand{\UU}{V}

\newcommand{\mat}[4]{{\setlength{\arraycolsep}{0.5mm}\left[
		\begin{array}{cc}#1&#2\\#3&#4\end{array}\right]}}
\newcommand{\forget}[1]{}
\def\qdots{\mathinner{\mkern1mu\raise0pt\vbox{\kern7pt\hbox{.}}\mkern2mu
		\raise3.4pt\hbox{.}\mkern2mu\raise7pt\hbox{.}\mkern1mu}}

\newtheorem{lemma}{Lemma}[section]
\newtheorem{theorem}[lemma]{Theorem}
\newtheorem{corollary}[lemma]{Corollary}
\newtheorem{proposition}[lemma]{Proposition}
\newtheorem{definition}[lemma]{Definition}
\newtheorem{remark}[lemma]{Remark}

\newcommand\blfootnote[1]{%
	\begingroup
	\renewcommand\thefootnote{}\footnote{#1}%
	\addtocounter{footnote}{-1}%
	\endgroup
}
\usepackage[toc,page, title, titletoc]{appendix}
\makeatother
\makeatletter
\newcommand\appendix@section[1]{%
	\refstepcounter{section}%
	\orig@section*{Appendix \@Alph\c@section: #1}%
	\addcontentsline{toc}{section}{Appendix \@Alph\c@section: #1}%
}
\g@addto@macro\appendix{\let\section\appendix@section}
\let\orig@section\section
\makeatother
\makeatletter
\def\thickhline{%
	\noalign{\ifnum0=`}\fi\hrule \@height \thickarrayrulewidth \futurelet
	\reserved@a\@xthickhline}
\def\@xthickhline{\ifx\reserved@a\thickhline
	\vskip\doublerulesep
	\vskip-\thickarrayrulewidth
	\fi
	\ifnum0=`{\fi}}
\makeatother

\title{The Cusp structure of the Stable Klingen and the codimension of its cusp forms}

\author[C.~Poor]{Cris Poor}
\address{Department of Mathematics, Fordham University, Bronx, NY 10458 USA}
\email{poor@fordham.edu}

\author[M.~Roy]{Manami Roy}
\address{Department of Mathematical Sciences, Lafayette College, Easton, PA 18042 USA}
\email{royma@lafayette.edu}

\author[D.~Yuen]{David S.~Yuen}
\address{92-1507 Punawainui St., Kapolei, HI 96707 USA}
\email{yuen888@hawaii.edu}

\date{}

\begin{document}
	
	\blfootnote{\hspace*{0.2in} Key words and phrases.  Satake compactification, stable Klingen subgroup, cusp structure, dimension formulas}
	\begin{abstract}
We classify the 1-cusps and the 0-cusps in the Satake compactification of 
the stable Klingen subgroup for general level $N$.  
Furthermore, we determine the cusp structure by classifying 
the $0$-cusps in the closure of each $1$-cusp.    
We introduce invariants of double cosets for both the $1$-cusps and the $0$-cusps of the stable Klingen.  
The invariants for the $0$-cusps are new even in the case of the paramodular groups.  
As applications, for even weights $k \ge 6$, we give the codimension of the cusp forms inside the stable Klingen forms for general level.  
For prime level, we give the codimension and compute new dimensions 
of stable Klingen forms for weights~$k \ge 4$.  
We also compute the complete generating function in the case~$N=5$.  
	\end{abstract}
	\maketitle
	\tableofcontents
	%
%%%%%%%%%%%%%%%%%%%%%%%%%%%%%%%%%%%%%%	
%%%%%%%%%%%%%%%%%%%%%%%%%%%%%%%%%%%%%%
	\section{Introduction}\label{sec:intro}
	%%%%%%%%%%%%%%%%%%%%%%%%%%%%%%%%%%%%%
	%%%%%%%%%%%%%%%%%%%%%%%%%%%%%%%%%%%%%
	Let $\Gamma$ be a congruence subgroup of $\Sp(4,\Q)$, and let $M_k(\Gamma)$
	and $S_k(\Gamma)$ denote the spaces of Siegel modular forms and cusp forms,
	respectively, of degree~$2$ and weight~$k$ with respect to~$\Gamma$.
	Determining $\dim M_k(\Gamma)$ and $\dim S_k(\Gamma)$ is one of the most
	basic problems in the theory of Siegel modular forms, and also one of the
	most difficult and enduring. In degree one,
	the Riemann-Roch theorem applied to the compactified modular curve of a
	congruence subgroup of $\SL(2,\Z)$ settles the corresponding question
	uniformly for every such subgroup for $k\ge 2$. In degree~$2$, there are two general
	methods for computing $\dim S_k(\Gamma)$, both of which require the weight
	to be large: (i) the Riemann-Roch-Hirzebruch theorem, applied to a smooth
	toroidal compactification of $\Gamma\backslash\UHP_2$, where $\UHP_2$
	denotes the Siegel upper half space of degree~$2$, which yields
	$\dim S_k(\Gamma)$ for $k\ge4$ once the relevant cohomological obstructions
	are shown to vanish, and (ii) the Selberg trace formula, which applies for
	$k\ge5$, the range in which Godement's kernel function converges; see
	\cite[Sect.~2.1]{Ibukiyama2007}. Both methods are uniform in principle, but
	neither produces a programmable formula without substantial work. For weights
	$k\le3$ neither method applies, and there is no general way to compute
	$\dim S_k(\Gamma)$. A list of references of dimension formulae is maintained at~\cite{SchmidtTable}.  
	Despite these efforts, computable formulas for $\dim S_k(\Gamma)$ are available
	essentially only when the level is one, a prime, squarefree, or a very small
	non-squarefree level.

	Our article concerns the codimension of the Siegel cusp forms inside the
	space of Siegel modular forms,
	\begin{equation}\label{codimdef}
		\dim M_k(\Gamma)-\dim S_k(\Gamma).
	\end{equation}
	Knowledge of \eqref{codimdef} is what allows one to pass between dimension
	formulas for $M_k(\Gamma)$ and $S_k(\Gamma)$. The trace formula and the
	representation-theoretic methods mentioned earlier yield information about
	cusp forms, whereas constructions and the determination of graded
	rings yield information about all modular forms.
	In this article we determine the codimension~\eqref{codimdef} for the stable
	Klingen subgroups $\Gamma=\K_s(N)$ of arbitrary level~$N$, which adds the bottom line to Table~\ref{tab:history}. In order to make the formula~\eqref{codimdef} computable, we classify the $0$-cusps and the $1$-cusps of the Satake compactification of $\K_s(N)$, the elliptic modular groups associated to each $1$-cusp, and the invariants of these modular groups needed for the elliptic dimension formulas. 
	\begin{table}[ht]
		\caption{Levels $N$ for which $\dim S_k(\Gamma)$ and
			$\dim M_k(\Gamma)-\dim S_k(\Gamma)$ are known. Here $p$ denotes a prime.}
		\label{tab:history}
		\centering
		\small
		\renewcommand{\arraystretch}{1.25}
		\begin{tabular}{@{}l p{0.40\textwidth} p{0.40\textwidth}@{}}
			\hline
			$\Gamma$ & $\dim S_k(\Gamma)$ & $\dim M_k(\Gamma)-\dim S_k(\Gamma)$\\
			\hline
			$\Sp(4,\Z)$ &\cite{Igusa1962,Igusa1964} & \cite{Igusa1962,Igusa1964}\\
			$\K(N)$ & $N=p$ \cite{Ibukiyama1985}; $N$ squarefree \cite{IbukiyamaKitayama2017};
			$N=4$ \cite{PoorYuen2013}
			& all $N$ \cite{Reefschlager1973,PoorYuen2013}\\
			$\Gamma_0(N)$ & $N=p$ \cite{Hashimoto1983}; $N=4$ \cite{Tsushima2003}
			& $N$ squarefree \cite{MR1096467}; $8\nmid N$ \cite{Shukla2018}\\
			$\Gamma_0'(N)$ & $N=p$ \cite{HashimotoIbukiyama1985, Ibukiyama2007}; $N=4$ \cite{RoySchmidtYi2023}
			& $N=p$ \cite{Ibukiyamathesis,MR1255043}; $N=4$ \cite{RoySchmidtYi2023}\\
			$B(N)$ & $N=p$ \cite{HashimotoIbukiyama1985} & $N=p$ \cite{Ibukiyamathesis, MR1255043, Ibukiyama1991, HashimotoIbukiyama1985}\\\hline
				$K_s(N)$ & $N=p$ \cite{HashimotoIbukiyama1985, Ibukiyama2007}; $N=4$ \cite{RoySchmidtYi2023}& all $N$ \\
			\hline
		\end{tabular}
	\end{table}
%%%%%%%%%%%%%%%%%%%%%%%%%%%%%%%%%%%%%%	
%%%%%%%%%%%%%%%%%%%%%%%%%%%%%%%%%%%%%%
\subsection{The stable Klingen subgroup}\label{subsec:stableklingen}
%%%%%%%%%%%%%%%%%%%%%%%%%%%%%%%%%%%%%%	
%%%%%%%%%%%%%%%%%%%%%%%%%%%%%%%%%%%%%%
	The stable Klingen congruence subgroup  of $\Sp(4,\Q)$ is given by 
\begin{equation*}
	\K_s(N)=\Sp(4,\Q)\cap
	\begin{bsmallmatrix}
		\Z&N\Z&\Z&\Z\\\Z&\Z&\Z&N_s^{-1}\Z\\\Z&N\Z&\Z&\Z\\N\Z&N\Z&N\Z&\Z
	\end{bsmallmatrix}   
\end{equation*}
where $N_s = N/N^\flat$, with $N^\flat=\prod\limits_{p\mid N}p$, where $p$ runs over the primes dividing $N$. 
Accordingly, the stable Klingen, $\K_s(N)$, is a subgroup of 
the paramodular group 
\begin{equation*}
	\K(N)=\Sp(4,\Q)\cap
	\begin{bsmallmatrix}
		\Z&N\Z&\Z&\Z\\\Z&\Z&\Z&N^{-1}\Z\\\Z&N\Z&\Z&\Z\\N\Z&N\Z&N\Z&\Z
	\end{bsmallmatrix}.
\end{equation*}
It contains the Klingen congruence subgroup $\Gamma_0'(N)$ and $\K_s(N)=\Gamma_0'(N)$ if and only if $N$ is squarefree. Note that $\K_s(4)$ was called the ``middle''
group $M(4)$ in~\cite{RoySchmidtYi2023}.

 Paramodular forms of degree~$2$ are of considerable
current interest, in particular because of the paramodular conjecture of
Brumer and Kramer~\cite{BrumerKramer2014}, and the theory of new- and oldforms
of Roberts and Schmidt~\cite{RobertsSchmidt2007}. The stable Klingen subgroup~$\K_s(N)$ of the paramodular group~$\K(N)$, 
introduced in~\cite{LNM2342} by Johnson-Leung, Roberts, and Schmidt, 
is crucial for the advanced Hecke theory of the paramodular group for non-squarefree level. When $p^2\mid N$, the paramodular Hecke
operators at~$p$ admit no ``upper block'' expressions. Consequently, it is hard to find formulas relating the
Hecke eigenvalues at~$p$ of a paramodular newform to its Fourier coefficients. In~\cite{LNM2342} this difficulty is overcome by working in the
larger spaces $M_k(\K_s(N))\supset M_k(\K(N))$.  The spaces $M_k(\K_s(N))$ and $S_k(\K_s(N))$ are thus of intrinsic interest, and their dimensions are known only for
$\K_s(p)=\Gamma_0'(p)$~\cite{HashimotoIbukiyama1985, MR1255043, Ibukiyama2007}  and for
$\K_s(4)=M(4)$~\cite{RoySchmidtYi2023}.

In this paper we determine the cusp structure of the stable Klingen, i.e., we completely classify 
the $1$-cusps and $0$-cusps 
in the Satake compactification of the stable Klingen 
for general level~$N$, as well as the incidence relations among their closures.    
By a theorem of Satake~\cite{Satake1957-1958} this allows us to compute the codimension 
of the cusp forms~$S_k(K_s(N))$ inside the stable Klingen forms~$M_k(K_s(N))$ 
for even weights~$k \ge 6$ (Theorem~\ref{th11} below).  As an application we compute $\dim M_k(K_s(p))$ for 
prime level~$p$, relying on Hashimoto and Ibukiyama~\cite{HashimotoIbukiyama1985}  for the dimension of the 
space of cusp forms.  

%%%%%%%%%%%%%%%%%%%%%%%%%%%%%%%%%%%%%%	
%%%%%%%%%%%%%%%%%%%%%%%%%%%%%%%%%%%%%%
\subsection{Satake's codimension formula}\label{subsec:satake}
%%%%%%%%%%%%%%%%%%%%%%%%%%%%%%%%%%%%%%	
%%%%%%%%%%%%%%%%%%%%%%%%%%%%%%%%%%%%%%

The codimension formula~\eqref{codimdef} is governed by the boundary
of the Satake compactification
$\SSS(\Gamma\backslash\UHP_2)$~\cite{Satake1956, Baily1958, Satake1960, BailyBorel1966},
which consists of finitely many modular curves, the $1$-cusps,
and finitely many points, the $0$-cusps.
Satake~\cite{Satake1957-1958} proved that for even weights $k>2n$,
the global $\Phi$-operator maps $M_k(\Gamma)$ \emph{onto} the space of
compatible families of modular forms on the boundary components; compare~\cite{Klingen1967, Klingen1990} for
a construction via Klingen Eisenstein series.
 In degree~$2$, the weight condition is $k\ge6$. The restriction on the weight stems from the
convergence of Poincar\'e series. For results on weight $k=4$,
see~\cite{BochererIbukiyama2012} for $\Gamma_0(N)$ with $N$ squarefree
and~\cite{RoySchmidtYi2023} for levels dividing~$4$. The codimension problem
is thus reduced to the determination of the cusp structure of~$\Gamma$, which
is of interest in its own right.

We now make this precise for the stable Klingen subgroup. A summary of the method for any degree~$n$ is given
in \cite[Sect.~3]{PoorYuen2013}; it is based on \cite{Satake1957-1958a} and
on the surjectivity of the global $\Phi$-operator proven
in~\cite{Satake1957-1958}.

We define the symplectic group $\Sp(4)$ with respect to the form
$J=\begin{bsmallmatrix}&&1\\&&&1\\-1\\&-1\end{bsmallmatrix}$,
and use the following parabolic subgroups,
the Borel (B), Siegel (P), and the Klingen (Q),
\begin{equation*}\label{BPQeq}
	B=\begin{bsmallmatrix}
		*&0&*&*\\
		*&*&*&*\\
		0&0&*&*\\
		0&0&0&*
	\end{bsmallmatrix} \cap \Sp(4),\quad
	P=\begin{bsmallmatrix}
		*&*&*&*\\
		*&*&*&*\\
		0&0&*&*\\
		0&0&*&*
	\end{bsmallmatrix} \cap \Sp(4),\quad
	\KlQ=\begin{bsmallmatrix}
		*&0&*&*\\
		*&*&*&*\\
		*&0&*&*\\
		0&0&0&*
	\end{bsmallmatrix} \cap \Sp(4).
\end{equation*}
Consider the homomorphisms $\omega\colon \KlQ(\R) \rightarrow \SL(2,\R)$ and
$\iota_1\colon\SL(2,\R) \rightarrow  \KlQ(\R)$  given by
\begin{align}\label{omegaiotadef}
	\omega\colon  \KlQ(\R) &\longrightarrow \SL(2,\R),  &
	\iota_1\colon\SL(2,\R) &\longrightarrow  \KlQ(\R),\\
	\begin{bsmallmatrix}
		a&0&b&*\\
		*&*&*&*\\
		c&0&d&*\\
		0&0&0&*
	\end{bsmallmatrix}&\longmapsto \begin{bsmallmatrix}
		a&b\\
		c&d\\
	\end{bsmallmatrix},&
	\begin{bsmallmatrix}
		a&b\\
		c&d\\
	\end{bsmallmatrix}&\longmapsto \begin{bsmallmatrix}
		a&0&b&0\\
		0&1&0&0\\
		c&0&d&0\\
		0&0&0&1
	\end{bsmallmatrix}.\nonumber
\end{align}

For a subgroup $\Gamma \subseteq \Sp(4,\Q)$ commensurable with~$\Sp(4,\Z)$,
we now define the Satake compactification
$\SSS\left( \Gamma\backslash \UHP_2 \right)$ as a set.
The symplectic group~$\Sp(4,\C)$ acts naturally from the left on the
Grassmannians
$\Gr_{\C}(2,4)= M_{4 \times 2}^{\text{\rm rank $2$}}(\C)/\GL(2,\C)$ and
$\GrisoC=\{ [M] \in \Gr_{\C}(2,4): M' J M=0\}$, where $M'$ is the transpose
of~$M$. The two standard rational boundary components are the images
$j_1(\UHP_1)$ and $j_0(\{\infty\})$ of the injections
\begin{alignat*}2
	j_1: \UHP_1 &\to \GrisoC, \qquad\quad \,\,  &  j_0: \{\infty\} &\to \GrisoC, \qquad \\
	\tau &\mapsto \begin{bsmallmatrix}
		1&0\\
		0&1\\
		\tau\inv&0\\
		0&0
	\end{bsmallmatrix}\GL(2,\C), &  \infty&\mapsto \begin{bsmallmatrix}
		1&0\\
		0&1\\
		0&0\\
		0&0
	\end{bsmallmatrix}\GL(2,\C).
\end{alignat*}
The parabolic subgroups $\KlQ(\Q)$ and $P(\Q)$ are the stabilizers
in~$\Sp(4,\Q)$ of $j_1(\UHP_1)$ and $j_0(\{\infty\})$, respectively.
Group translations of the standard boundary components,
$\UHP_{2,1}^*= \Sp(4,\Q)j_1(\UHP_1)$ and
$\UHP_{2,0}^*= \Sp(4,\Q)j_0(\{\infty\})$, are called rational boundary
components, and the Satake compactification is defined as the set of
$\Gamma$-orbits,
$\SSS\left( \Gamma\backslash \UHP_2 \right)=
\Gamma \backslash\UHP_2 \cup  \Gamma \backslash\UHP_{2,1}^* \cup
\Gamma \backslash\UHP_{2,0}^* $.
A $1$-cusp is a subset
$\Gamma y j_1(\UHP_1) \subset \Gamma \backslash \UHP_{2,1}^*$,
and a $0$-cusp is an element
$\Gamma x j_0(\infty) \in \Gamma \backslash \UHP_{2,0}^*$.
Each double coset in a finite disjoint decomposition
$\Sp(4,\Q) = \cup_y \Gamma y \KlQ(\Q) $ corresponds to a $1$-cusp
in the disjoint union
$\Gamma\backslash\UHP_{2,1}^*= \cup_y (\Gamma\backslash \Gamma y j_1(\UHP_1))$.
Similarly, each double coset in
$\Sp(4,\Q) = \cup_x \Gamma x P(\Q) $ corresponds to a $0$-cusp
in the disjoint union
$\Gamma\backslash\UHP_{2,0}^*= \cup_x (\Gamma\backslash \Gamma x j_0(\{\infty\}))$.
Each $0$-cusp is a point and each $1$-cusp has the structure of a modular
variety,
$\Gamma\backslash \Gamma y j_1(\UHP_1) \cong \Gamma_y\backslash \UHP_1$
for $\Gamma_y = \omega\left(y\inv\Gamma y \cap \KlQ(\Q)  \right)$.

Let $X(\Gamma)$ be a fixed set of representatives for the double cosets
$\Gamma\backslash \Sp(4,\Q) /\SigQ(\Q)$, and let $Y(\Gamma)$ be a fixed set of
representatives for the double cosets $\Gamma\backslash \Sp(4,\Q) / \KlQ(\Q)$.
Satake's codimension formula, see \cite[Theorem 3.3]{RoySchmidtYi2023},
is the following for $\Gamma=\K_s(N)$.
\begin{theorem}
	\label{th11}
	Let $N \in \N$.
	For even $k \ge 6$, we have
	\begin{equation}\label{codim}
		\dim M_k(\K_s(N))-\dim S_k(\K_s(N))
		=|X(\K_s(N))|+\sum_{y\in Y(\K_s(N))}\dim  S_k(\K_s(N)_{y}).
	\end{equation}
\end{theorem}

%%%%%%%%%%%%%%%%%%%%%%%%%%%%%%%%%%%%%%	
%%%%%%%%%%%%%%%%%%%%%%%%%%%%%%%%%%%%%%
\subsection{Main results}
%%%%%%%%%%%%%%%%%%%%%%%%%%%%%%%%%%%%%%
%%%%%%%%%%%%%%%%%%%%%%%%%%%%%%%%%%%%%%
	In order to compute the codimension formula \eqref{codim}, 
	we classify the $1$-cusps in~Theorem~\ref{Thm:1cups}, 
	the subgroup~$K_s(N)_y$ for~$y\in Y(K_s(N))$ in Theorem~\ref{Thm:Gammay}, 
	and the $0$-cusps in Theorem~\ref{Thm:0cups}.  
The incidence relations of the closures of the $1$-cusps at $0$-cusps 
in Theorem~\ref{Thm:Incidence} go beyond the information needed for the codimension formula~\eqref{codim}, and are used to study a global $\Phi$ map 
in section~\ref{secrefine}.    
Previously, the cusp structure of~$K_s(4)$ has been given in~\cite{RoySchmidtYi2023}, 
and that of~$K_s(p)$ in~\cite{Ibukiyamathesis, MR1255043} for prime levels~$p$.  
	Since the stable Klingen and the paramodular groups are closely related, 
	we preface our new results with the corresponding known results for the paramodular group.  
	\smallskip
	
	Reefschl\"ager~\cite{Reefschlager1973} proved that the number of 
	$1$-cusps of $\K(N)$ is $\tau(N)$, the number of positive divisors of~$N$.  
	We have the disjoint union, compare Theorem~{1.2} of~\cite{PoorYuen2013},  
	\begin{equation}
		\label{paraonecusp}
		\Sp(4,\Q) = \bigcup_{m \in \N: \, m|N} K(N)\, 
		\Cone(m)
		\, \KlQ(\Q), 
		\text{ with } \Cone(m) = 
		\left(\begin{smallmatrix}1&m&0&0\\0&1&0&0\\0&0&1&0\\0&0&-m&1\end{smallmatrix}\right).  
	\end{equation}
	There should be more $1$-cusps for the stable Klingen, and indeed there are, 
	corresponding to the divisors of $m^\flat=\prod_{\text{\rm prime } p \mid m} p$, 
the largest squarefree  divisor of~$m$. 
	Define a monomorphism~$\iota_2$ by 
	\begin{align}
		\label{iotatwodef}
		\iota_2\colon  \SL(2,\R) &\longrightarrow \Sp(4,\R), \\
		\begin{bsmallmatrix}
			a&b\\
			c&d\\
		\end{bsmallmatrix}  &\longmapsto 
		\begin{bsmallmatrix}
			1&0&0&0\\
			0&a&0&b\\
			0&0&1&0\\
			0&c&0&d
		\end{bsmallmatrix}. \nonumber 
	\end{align}

	\begin{theorem}\label{Thm:1cups}
		Let $N \in \N$.  
		We have a disjoint double coset decomposition
		\begin{align*}
			\Sp(4,\Q) = \bigcup_{m,\arep \in \N: \, m|N, \, \arep|m^{\flat}} 
			K_s(N)\, 
%			&\iota_2\left(\begin{bsmallmatrix}\arep&1/N\\ -N&0\end{bsmallmatrix}\right)
%			\Cone(m)
&\Cone(m,a)
			\, \KlQ(\Q), 
			\text{ with } \\
&\Cone(m,a) \hskip-0.03in :=\,
			\iota_2\left(\begin{bsmallmatrix}\arep&1/N\\ -N&0\end{bsmallmatrix}\right)\mathcal{C}_1(m) =
			\begin{bmatrix}1&m&0&0\\0&\arep&-\frac mN&\frac 1N\\0&0&1&0\\0&-N&0&0\end{bmatrix}.  
		\end{align*}
		The number of $1$-cusps for $K_s(N)$ is 
		$\vert Y(K_s(N)) \vert =\sum_{m \mid N}  \tau(m^{\flat})  =\tau(N^2)$.  
	\end{theorem}
	
	For~$\K(N)$, 
	the modular structure of a $1$-cusp parameterized by~$\Cone(m)$ 
is given by~\cite[Th.~4.3]{PoorYuen2013}  
	\begin{equation}
\label{eqparacusp}
		\K(N)_{\Cone(m)}
=\omega\left(\Cone(m)^{-1} \K(N) \Cone(m) \cap  \KlQ(\Q)\right) 
		= \diagonedelta  \tilde{\Gamma}_1(\ell)  \diagonedelta\inv, 
	\end{equation}
	where $m \vert N$, $\ell=\gcd(m, N/m)$, $\delta=N/(m \ell)$, and 
	$\tilde{\Gamma}_1(\ell)$ is the congruence subgroup 
	$$
	\tilde{\Gamma}_1(\ell)=
	\left\{\begin{bsmallmatrix}a&b\\ c&d\end{bsmallmatrix}\in \SL(2,\Z): a\equiv d\equiv \pm 1 \bmod \ell,\, c\equiv 0 \bmod \ell \right\}. 
	$$
	
\begin{theorem}
\label{Thm:Gammay} 
Let $N,m,\arep \in \N$ with $m \bmid N$, and $\arep \bmid m^{\flat}$.  
Set $k=N^{\flat}$, $\ell=\gcd(m,N/m)$, $N=m\ell \delta$, 
$\gggcd=\gcd(\delta, \frac{k}{\arep})$, and 
$\Cone(m,a)=\iota_2\zrep \Cone(m)$.  We have 
$$
K_s(N)_{\Cone(m,a)}=
\omega\left(\Cone(m,a)\inv K_s(N) \Cone(m,a) \cap \KlQ(\Q)  \right)= 
\theta\,\left( {\tilde \Gamma}_1(\ell) \cap \Gamma_0(\ell \gggcd)\,  \right)\theta\inv, 
$$
where $\theta = 
\begin{bsmallmatrix}\gggcd&t\\ 0&\delta\end{bsmallmatrix} $ 
for any $t=-v \frac{m}{\ell}$ with $v \in \Z$ satisfying $v\arep \equiv 1 \bmod k/\arep$.  
\end{theorem}

	To describe the zero cusps we decompose $N=f^2 N_o$ with 
$f, N_o \in \N$ and $N_o$ squarefree.  
	The number of $0$-cusps for~$K(N)$ is $\sum_{w\mid f} \phi'(w)=1 + \floor(f/2)$, 
if we make use of the convenient function $\phi'(w)= \vert  (\Z/w\Z)^{\times}/\{\pm 1\} \vert$.       
	We have the disjoint union~\cite[Th.~1.3]{PoorYuen2013},  
	\begin{equation}
		\label{para0cusp}
		\Sp(4,\Q) = \bigcup_{w,\zbar} K(N)\, 
		\Czero(wz)
		\, \SigQ(\Q), 
		\text{ with } \Czero(x) = 
		\left(\begin{smallmatrix}1&0&0&0\\0&1&0&0\\0&x&1&0\\x&0&0&1\end{smallmatrix}\right),   
	\end{equation}
	where $w \bmid f$, $ \zbar \in (\Z/w\Z)^{\times}/\{\pm 1\}$,  
and $z\in \Z$, coprime to~$N$,  
gives the class of~$\zbar$ in $(\Z/w\Z)^{\times}/\{\pm 1\}$.  
These double cosets are independent of the choice of~$z\in \Z$, coprime to~$N$, as long as 
$z$ represents the class of~$\zbar$.  
	The zero cusps for the stable Klingen are augmented by an additional divisor of~$(N/w^2)^{\flat}$.

	\begin{theorem}\label{Thm:0cups}
		Let $N \in \N$ with $N=f^2N_o$ for $f,N_o\in \N$ and $N_o$ squarefree.  
		We have a disjoint double coset decomposition 
		\begin{equation*}
			\Sp(4,\Q) = \bigcup_{w, \zbar, b} K_s(N)\, 
\Czero(wz,b) 
			\, \SigQ(\Q), 
			\text{with }\Czero(wz,b) \hskip-0.03in 
:=  \iota_2\left(\begin{bsmallmatrix}1&b/N\\ 0&1\end{bsmallmatrix} \right)\mathcal{C}_0(wz) = 
			\begin{bmatrix}1&0&0&0\\ \frac{bwz}{N}&1&0&\frac bN\\0&w z&1&0\\wz&0&0&1\end{bmatrix}   
		\end{equation*}
		where  $w \bmid f$, 
		$z\in \Z$, coprime to $N$, is any choice giving the class of 
		$ \zbar \in (\Z/w\Z)^{\times}/\{\pm 1\}$, and  $b \bmid (N/w^2)^{\flat}$.  
		The number of $0$-cusps for $\K_s(N)$ is 
		$\vert X(K_s(N)) \vert 
= \sum_{w \vert f} \phi'(w)\, \tau\left( (N/w^2)^\flat \right)$.  
	\end{theorem}

Our final theorem completely describes the incidence relations among the $0$-cusps 
and the closures of the $1$-cusps.  
The definition of the topology is the subtle aspect of the Satake compactification 
and we refer to~\cite{Satake1957-1958a, freitag83} for this.  
In general, there is a continuous map 
$\Psi_{2,1,y}: \SSS\left(\Gamma_y \backslash \UHP_1 \right) \to 
\SSS\left(\Gamma \backslash \UHP_2 \right)$ given by sending 
$\Gamma_y \tau \mapsto \Gamma y j_1(\tau)$, for $\tau \in \UHP_1$, 
and $\Gamma_y \rho(\infty) \mapsto \Gamma y \iota_1(\rho) j_0(\infty)$, 
for $\rho \in \SL(2,\Q)$.  
The $1$-cusps $\Gamma y j_1( \UHP_1)$ are recovered as the connected components 
of $\Gamma \backslash \UHP_{2,1}^*$, and   
the image of $\SSS\left(\Gamma_y \backslash \UHP_1 \right)$ under~$\Psi_{2,1,y}$ 
is the closure of the $1$-cusp $\Gamma y j_1(\UHP_1)$ in 
$\SSS\left(\Gamma \backslash \UHP_2 \right)$.  
The $0$-cusps of $\SSS\left(\Gamma_y \backslash \UHP_1 \right)$  correspond to 
the double cosets of the finite disjoint decomposition 
$\SL(2,\Q)= \cup_{\rho} \Gamma_y \rho P_1(\Q)$, where  
$P_1(\Q)=\{\abcd \in \SL(2,\Q): c=0\}$.  
The consequence of the topology that we most need is that 
the $0$-cusp in $\SSS\left(\Gamma_y \backslash \UHP_1 \right)$ corresponding to the double coset 
$\Gamma_y \rho P_1(\Q)$ is sent by $\Psi_{2,1,y}$ to the $0$-cusp in 
$\SSS\left(\Gamma \backslash \UHP_2 \right)$ corresponding to the double coset 
$\Gamma y \iota_1(\rho) P(\Q)$.  

\begin{theorem}\label{Thm:Incidence}
Let $\SSS\left(K_s(N)\backslash \UHP_2 \right)$  be the Satake compactification of the stable Klingen.  
Consider a $1$-cusp corresponding to the double coset represented by 
$\Cone(m,a)=\iota_2\left(\begin{bsmallmatrix}a&1/N\\ -N&0\end{bsmallmatrix}\right)\Cone(m)$ 
with $m \bmid N$ and $a \bmid m^\flat$.    
Set $\ell= \gcd(m, N/m)$, $\delta=N/(m\ell)$,   
$k=N^\flat$, $\gggcd=\gcd(\delta, k/a)$, and    
select $v \in \Z$ such that $va \equiv 1 \bmod (k/a)$.  
\vskip0.1in

The $0$-cusps of $\SSS\left(K_s(N)_{\Cone(m,a)}\backslash \UHP_1 \right)$ 
correspond to double cosets 
$K_s(N)_{\Cone(m,a)}\backslash \SL(2,\Q)/ P_1(\Q)$ whose 
representatives~$\rho \in \SL(2,\Q)$  are enumerated by 
		\begin{equation*}
\rho=
			\begin{bsmallmatrix}\gggcd&-v \frac{m}{\ell}\\ 0&\delta\end{bsmallmatrix}
\begin{bsmallmatrix}*&*\\ \ell\gggcd*&d \end{bsmallmatrix} 
\begin{bsmallmatrix}u&*\\ q&* \end{bsmallmatrix} 
\begin{bsmallmatrix}\gggcd&-v \frac{m}{\ell}\\ 0&\delta\end{bsmallmatrix}\inv,  
		\end{equation*}
where $q \bmid \gggcd\ell$, $ \ubar \in (\Z/\gcd(q, \gggcd\ell/q)\Z)^{\times}$,   %% 
and $ \dbar \in (\Z/\gcd\left( \ell,\lcm(q,\gggcd\ell/q) \right)\Z)^{\times}/\{\pm 1\}$, with $u \in \ubar$ and $d \in \dbar$ chosen coprime to~$N$.  Set  $\GGgcd=\gcd(g,q)$. 
\vskip0.1in

The closure in $\SSS\left(K_s(N)\backslash \UHP_2 \right)$ of the $1$-cusp 
corresponding to $K_s(N) \Cone(m,a) \KlQ(\Q)$ contains the $0$-cusp in 
$\SSS\left(K_s(N)\backslash \UHP_2 \right)$  
corresponding to 
$K_s(N) \iota_2\left(\begin{bsmallmatrix}1&b/N\\ 0&1 \end{bsmallmatrix}  \right) 
\Czero\left( w z\right) P(\Q)	 $ 
for $w=\frac{\ell\GGgcd}{q}$, $z=d$, and $b=\frac{\gggcd}{\GGgcd} \gcd(a, \frac{qm}{\ell})$.  
Equivalently, we have $\Cone(m,a) \iota_1(\rho) \in 
K_s(N) \iota_2\left(\begin{bsmallmatrix}1&b/N\\ 0&1 \end{bsmallmatrix}  \right) 
\Czero\left( w z\right) P(\Q)$.  
	\end{theorem}

%%%%%%%%%%%%%%%%%%%%%%%%%%%%%%%%%%%%
%%%%%%%%%%%%%%%%%%%%%%%%%%%%%%%%%%%%	
	\subsection{Applications to dimensions}
%%%%%%%%%%%%%%%%%%%%%%%%%%%%%%%%%%%%
%%%%%%%%%%%%%%%%%%%%%%%%%%%%%%%%%%%%
	
	When $N$ is {\em squarefree\/,} $K_s(N)=\Gamma'_0(N)\hskip-0.05in:=K(N) \cap \Sp(4,\Z)$. 
	In this case, for even $k\ge 6$, equation~{(\ref{codim})} becomes 
	\begin{align}\label{codimsqfree}
		&\dim M_k(K_s(N))-\dim S_k(K_s(N)) =\tau(N)+\sum_{y\in Y}\dim  S_k(K_s(N)_{y})  \\
		&=\tau(N)+\sum_{\arep \vert m \vert N}\dim  S_k(\Gamma_0(N/m)) \nonumber 
		=\tau(N)+\sum_{ m \vert N} \tau(m) \dim  S_k(\Gamma_0(N/m)).  
	\end{align}	
	In particular, when $N=p$ is prime we have, for even $k \ge 4$, 
	\begin{equation}
		\label{newdimapp}
		\dim M_k\left( \Gamma'_0(p) \right) 
		=\dim S_k\left( \Gamma'_0(p) \right) 
		+2+\dim S_k\left( \Gamma_0(p) \right) + 2 \dim S_k\left( \SL(2,\Z) \right).  
	\end{equation}
 This formula is due to Satake~\cite{Satake1957-1958} 
and Ibukiyama~\cite{Ibukiyamathesis,MR1255043} 
for even $k\ge 6$, and it is a new result here for $k=4$; see Lemma~\ref{crislemma}. The dimension of $S_k(\Gamma'_0(p))$ is known for~$k \ge 5$ by 
	Theorem~{3.3} of Hashimoto and Ibukiyama~\cite{HashimotoIbukiyama1985}, 
and for $k\in\{3,4\}$ by Ibukiyama~\cite{Ibukiyama2007}, 
	but the dimension of  $M_4(\Gamma'_0(p))$ above is new.  
In Proposition~\ref{proplast} we use equation~{(\ref{newdimapp})} and a global $\Phi$ map to 
give the generating function for $\dim M_k\left( \Gamma'_0(5) \right)$ 
for all weights~$k$.   
\vspace*{0.1in}

This article is organized as follows.  
Section~\ref{seconecusps} classifies the $1$-cusps of Theorem~\ref{Thm:1cups}.  
We parameterize representatives for $1$-cusps by a finite projective space.  
We algorithmically reduce these representatives to a normal form 
and prove their inequivalence by developing new invariants for double cosets.  
In Section~\ref{secmodular}, we determine the modular group of each $1$-cusp 
as in Theorem~\ref{Thm:Gammay}.  The proof solves systems of congruences corresponding 
to the divisibilities defining the group~$K_s(N)$.  
In Section~\ref{seczerocusps}, we follow Gritsenko and Hulek~\cite{MR1607981} to realize the paramodular group 
as an orthogonal group, and we develop a new theory of double coset invariants in 
Propositions~\ref{propzeroinvinvariance}, \ref{propsecondzeroinvinvariance}, and~\ref{propthirdzeroinvinvariance}.  
 In Section~\ref{secclasszerocusps}, we classify the $0$-cusps in Theorem~\ref{Thm:0cups}.  
We again algorithmically reduce representatives in a finite projective space to a normal form 
and this time prove inequivalence by the invariants of section~\ref{seczerocusps}.  
In Section~\ref{secincidence} we explain the cusp structure of the stable Klingen~$K_s(N)$ for general 
level~$N$ and prove Theorem~\ref{Thm:Incidence} by computing the invariants of cusps of 
$1$-cusps in Propositions~\ref{prop72}, \ref{propsecondzeroproofks}, and~\ref{propthirdzeroproofks}.   
We also use these invariants 
in subsection~\ref{subsecparincidence} 
to give a new proof of the cusp structure of the paramodular group   from~\cite{PoorYuen2013}.  
Section~\ref{secrefine} defines a refined global $\Phi$ map that preserves 
trivial character in all weights, and shows how to make use of this map in examples  
such as $\dim   M_3\left( K(9) \right)=1$.   
Proposition~\ref{daveprop} gives levels~$N$ for which all paramodular and stable Klingen forms of odd 
weight are necessarily cusp forms.  
In Lemma~\ref{crislemma}, we show that the global~$\Phi$ map is a surjection from 
$M_4\left(\Gamma_0'(p)\right)$ to the modular forms on the 
boundary of the Satake compactification for $k=4$, 
which gives  \eqref{newdimapp}.  
As a new application of the codimension 
formula in equation~{(\ref{newdimapp})} and the refined global $\Phi$ map, 
we compute the generating function of~$M_k\left( K_s(5) \right)$ 
in Proposition~\ref{proplast}.  
Proposition~\ref{propDS} studies the elliptic modular groups  
$\Gamma_1(\ell_1) \cap \Gamma_0(\ell_2)$ for $\ell_1 \mid \ell_2$ that are the refined modular groups of the one cusps of the stable Klingen.

\smallskip

{\bf Acknowledgement.\/}   
We thank Tomoyoshi Ibukiyama for valuable discussions. This project began at a SQuaRE hosted by the American Institute for Mathematics. The authors thank AIM for providing a supportive and mathematically rich environment. We also thank the Institute for Computational and Experimental Research in Mathematics (ICERM), supported by NSF Grant No.~DMS-1929284, for hosting the workshop ``Siegel modular forms in LMFDB,'' where this work was further discussed.
MR was partially supported by an AMS-Simons Research Enhancement Grant number 141639 for PUI Faculty.

	%%%%%%%%%%%%%%%%%%%%%% troy
	%%%%%%%%%%%%%%%%%%%%%%
	%%%%%%%%%%%%%%%%%%%%%%
	%%%%%%%%%%%%%%%%%%%%%%
	\section{Preliminaries} 
    \label{secprelim}
  %%%%%%%%%%%%%%%%%%%
	%%%%%%%%%%%%%%%%%%%
   %%%%%%%%%%%%%%%%%%%
	Before beginning the classifications of $K_s(N)\backslash \Sp(4,\Q) / \KlQ(\Q)$ and $K_s(N)\backslash \Sp(4,\Q) / \SigQ(\Q)$, it is worthwhile 
	to review the close relationship between $\Gamma^0(N)$ and 
the finite projective space~$\PNZ$, which we now define.     
	Define a relation~$\sim$ on~$\Z^2$ by $(x_1,y_1) \sim (x_2,y_2)$ if and only if 
	there exists an $s \in \Z$ with $\gcd(N,s)=1$ such that $(sx_1,sy_1) \equiv (x_2,y_2) \bmod N$.  
	This is an equivalence relation and~$\PNZ$ is the set of equivalence classes of this relation 
	restricted to coprime ordered pairs of integers; that is, 
	$\PNZ= \{ (x,y) \in \Z^2: \gcd(x,y)=1 \}/{\sim}$.  
	For a coprime ordered pair $(x,y) \in \Z$ we write $[(x,y)]$ for the equivalence class 
	of~$(x,y)$ in~$\PNZ$.  
In particular, by taking $s=1$ we see that $(x_1,y_1) \equiv (x_2,y_2) \bmod N$ implies 
$[(x_1,y_1)] = [(x_2,y_2)]$ in $\PNZ$. The following map~$\ppi$ is a bijection.  
	\begin{align*}
		\label{ppidef}
		\ppi\colon  \Gamma^0(N)\backslash \SL(2,\Z) &\longrightarrow \PNZ, \\
		\Gamma^0(N)
		\begin{bsmallmatrix}
			a&b\\
			c&d\\
		\end{bsmallmatrix}  &\longmapsto 
		[(a,b)]. \nonumber 
	\end{align*} 
	We have 
	$\vert \Gamma^0(N)\backslash \SL(2,\Z)  \vert  = \vert \PNZ  \vert  = N \prod_{p \mid N} (1+\frac1p)$.
	Equality in $\PNZ$ may be tested by $[(a_1,b_1)]=[(a_2,b_2)]$ if and only if 
	$\begin{vsmallmatrix} a_1 & b_1 \\ a_2 & b_2 \end{vsmallmatrix} \equiv 0 \bmod N$, 
	and a complete enumeration of~$\PNZ$ is given by~$[(q,u)]$ where $q \bmid N$ and for each such $q$, 
we let $u$ range over integers that are relatively prime to $q$ and pick only one $u$ from each coset in $\Z/(N/q)\Z$ that have such.
	A necessary and sufficient condition for a coset $x+(N/q)\Z$ to have such a $u$ is
	$\gcd(x,\ell)=1$ where $\ell = \gcd(q,N/q)$. In summary, we have a disjoint decomposition
	\begin{equation*}\label{eddie}
		\SL(2,\Z)=\bigcup_{[(q,u)] \in \PNZ}\Gamma^0(N)
		\begin{bmatrix} q & u \\ * & * \end{bmatrix}
		= \bigcup_{\substack{q,x:\, q \mid N,\, 0\le x<(N/q):\,\,\gcd(x,\ell)=1\\ u \in x+(N/q)\Z :\,\, \gcd(q,u)=1}}\Gamma^0(N)
		\begin{bmatrix} q & u \\ * & * \end{bmatrix}.  
	\end{equation*}
	For squarefree level this simplifies because~$\ell=1$ and the obstruction 
	$\gcd(x,\ell)=1$ vanishes.  
	We now begin the classifications.    % 
	Recall $\Gamma'_0(N)=K(N) \cap \Sp(4,\Z)$. 
	\smallskip

	\begin{proposition}	\label{Prop1}
		Let $N \in \N$ and $k=N^\flat$ so $N=k N_s$. 
Also, let $N=f^2 N_o$ with $N_o,f \in \N$ and $N_o$ squarefree. Then  we have 
		\begin{align*}
			\displaystyle   
			\K(N) 
			&= \bigcup_{\Gamma^0(N)
				\begin{bsmallmatrix}
					q&u\\
					x&y\\
				\end{bsmallmatrix} \in  \Gamma^0(N)\backslash \SL(2,\Z) } 
			\Gamma_0'(N)\, \iota_2\left(\begin{bmatrix} q & u/N \\ Nx & y \end{bmatrix}\right), \\ 
			\K_s(N) 
			&= \bigcup_{\Gamma^0(N)
				\begin{bsmallmatrix}
					q&u\\
					x&y\\
				\end{bsmallmatrix} \in  \Gamma^0(N)\backslash \Gamma^0(k) } 
			\Gamma_0'(N)\, \iota_2\left(\begin{bmatrix} q & u/N \\ Nx & y \end{bmatrix}\right), \\ 
			\K(N) 
			&= \bigcup_{[(q,u)] \in \PkZ } 
			\K_s(N)\, \iota_2\left(\begin{bmatrix} q & u/N \\ Nx & y \end{bmatrix}\right), \\ 
			\Sp(4,\Q)
			&=\bigcup _{m\mid N}\bigcup_{[(q,u)]  \in \mathbb{P}(\Z/k\Z) } K_s(N)\, \iota_2\left(\begin{bmatrix}q&u/N\\ Nx&y\end{bmatrix}\right)\mathcal{C}_1(m) \KlQ(\Q),\\
			\Sp(4,\Q)
			&	=\bigcup_{\substack{w\mid f \\ \zbar\in (\Z/w\Z)^{\times}/\{\pm 1\}}}\bigcup_{[(q,u)]  \in \mathbb{P}(\Z/k\Z) } K_s(N)\, \iota_2\left(\begin{bmatrix}q&u/N\\ Nx&y\end{bmatrix}\right)\Czero(w z)
			\, \SigQ(\Q). 
		\end{align*}  
		In the last union, $z\in \Z$ is coprime to~$N$ %
		and gives the class of~$ \zbar$ in $(\Z/w\Z)^{\times}/\{\pm 1\}$.  The first three unions are disjoint, and the last three choose $x,y\in \Z$ so that 
		$\begin{bsmallmatrix} q & u \\ x & y \end{bsmallmatrix} \in \SL(2,\Z)$.  
	\end{proposition}
	\begin{proof}
		The first disjoint union is Proposition~{5.2} of~\cite{psy17}.  
		It is also equation~{(5)} of~\cite{bpy16}. 
		For $\Gamma^0(N)
		\begin{bsmallmatrix}
			q&u\\
			x&y\\
		\end{bsmallmatrix} \in  \Gamma^0(N)\backslash \SL(2,\Z)$ 
		we have 
		$ \iota_2\left(\begin{bsmallmatrix}  q & u/N \\ Nx & y \end{bsmallmatrix}\right) =
		\begin{bsmallmatrix}1& & & \\  &  q & &u/N\\ & &1& \\ &Nx& &y\end{bsmallmatrix}\in \K_s(N)$ 
		if and only if $N_s \frac{u}{N} \in \Z$, equivalently $ k \bmid u$, so that the second union follows from 
		the first.  Together the first two unions imply 
		$$
		\K(N) 
		= \bigcup_{ \Gamma^0(k)
			\begin{bsmallmatrix}
				q&u\\
				x&y\\
			\end{bsmallmatrix} \in  \Gamma^0(k)\backslash \SL(2,\Z) } 
		\K_s(N)\, \iota_2\left(\begin{bsmallmatrix} q & u/N \\ Nx & y \end{bsmallmatrix}\right).  
		$$  
		So the third union follows from $\Gamma^0(k)\backslash \SL(2,\Z) \cong \PkZ$.  
		Another choice of $x,y$ has the effect of multiplying 
		$\begin{bsmallmatrix}  q&u\\  x&y\\  \end{bsmallmatrix}$ by an element of~$\Gamma^0(k)$ on the left 
		and the coset 
		$\K_s(N)\, \iota_2\left(\begin{bsmallmatrix} q & u/N \\ Nx & y \end{bsmallmatrix}\right)$ remains 
		unchanged as in the second union.   The fourth union follows by combining the third union with 
		the paramodular $1$-cusp decomposition in equation~{(\ref{paraonecusp})}.  Similarly, the fifth union follows by combining the third union with 
		the paramodular $0$-cusp decomposition in equation~{(\ref{para0cusp})}.
	\end{proof}
	
   %%%%%%%%%%%%%%%%%%%
	%%%%%%%%%%%%%%%%%%%
   %%%%%%%%%%%%%%%%%%%
	\section{Classification of the one-cusps and the proof of Theorem~\ref{Thm:1cups}}
\label{seconecusps}
   %%%%%%%%%%%%%%%%%%%
	%%%%%%%%%%%%%%%%%%%
   %%%%%%%%%%%%%%%%%%%
	In view of the fourth union in Proposition~\ref{Prop1}, 
	in order to classify $K_s(N)\backslash \Sp(4,\Q) / \KlQ(\Q)$, it remains to determine when the  double cosets 
	$K_s(N)\, \iota_2\left(\begin{bsmallmatrix}q_i&u_i/N\\ Nx_i&y_i\end{bsmallmatrix}\right)\mathcal{C}_1(m_i) \KlQ(\Q)$ 
	are equal.  Their equality implies the equality of $\K(N) \Cone(m_i) Q(\Q)$, so that $m_1=m_2$ by equation~{(\ref{paraonecusp})}.   We therefore fix $m \bmid N$ and define an equivalence on~$\PkZ$ 
	such that $[(q_1,u_1)] \approx [(q_2,u_2)]$ 
	precisely when 
$K_s(N)\, \iota_2\left(\begin{bsmallmatrix}q_i&u_i/N\\ Nx_i&y_i\end{bsmallmatrix}\right)\mathcal{C}_1(m) \KlQ(\Q)$ 
%define the same double coset in $K_s(N)\backslash \Sp(4,\Q) / \KlQ(\Q)$
are equal double cosets 
for $i=1,2$.  
	\begin{definition}
		\label{onecuspequivalencedef}
		Let $N,m \in \N$ with $m \bmid N$ and $k = N^\flat$.  
		Let $p_i \in \PkZ$ for $i=1,2$.  
		For any choice $\begin{bsmallmatrix}q_i&u_i\\ x_i&y_i\end{bsmallmatrix} \in \SL(2,\Z)$ 
		with $\ppi\left(\Gamma^0(k) \begin{bsmallmatrix}q_i&u_i\\ x_i&y_i\end{bsmallmatrix}  \right)=p_i$, 
		the coset $K_s(N)\, \iota_2\left(\begin{bsmallmatrix}q_i&u_i/N\\ Nx_i&y_i\end{bsmallmatrix}\right)$ 
		depends only on~$p_i=[(q_i, u_i)]$, as in the third union of Proposition~\ref{Prop1}.   
		\smallskip
		
		We define $p_1 \approx_{N,m} p_2$ to mean 
		$$
		K_s(N)\, \iota_2\left(\begin{bmatrix}q_1&u_1/N\\ Nx_1&y_1\end{bmatrix}\right)\mathcal{C}_1(m) \KlQ(\Q)=
		K_s(N)\, \iota_2\left(\begin{bmatrix}q_2&u_2/N\\ Nx_2&y_2\end{bmatrix}\right)\mathcal{C}_1(m) \KlQ(\Q). 
		$$
	\end{definition}
	
	The relation of Definition~\ref{onecuspequivalencedef} is an equivalence relation and we mostly drop the 
	subscripts~$N,m$, and write~$[(q_1,u_1)] \approx [(q_2,u_2)]$.  
	We have seen we may assume that $[(q,u)] \in \PkZ$ satisfies $q \bmid k$.  
	We now reduce the classification of the $1$-cusps 
	to the case $u=1$ by proving~$[(q,u)] \approx [(q,1)]$.   
	\smallskip

We first make a general comment.  
In the reduction of representatives of double cosets to a canonical form, we often need to show that 
specific $M_1$ and $M_2$ represent the same double coset in 
$A \backslash \Sp(4,\Q) / B$.  To this end, it suffices to find 
matrices~$M_0 \in A$ and~$M_3 \in B$ that satisfy $M_0M_2=M_1M_3$.  
In our proofs we just present matrices~$M_0$ and~$M_3$ that work and the reader may be left wondering 
how they were found.  These matrices were found by beginning with free variables and going back and forth between 
successively more restricted choices of~$M_0$ and~$M_3$, employing current information about one to 
constrain the other, until sufficient conditions were achieved.   
	
	\begin{proposition}
		\label{Prop4}
		Let $N,m \in \N$ with $m \bmid N$ and $k = N^\flat$.  
		If $[(q,u)] \in \PkZ$ with $q \bmid k$ then we have $[(q,u)] \approx [(q,1)]$.     
	\end{proposition}
	\begin{proof}
		Take $x,y \in \Z$ with 
		$\begin{bsmallmatrix}q&u\\x&y\\\end{bsmallmatrix} 
		\in \SL(2,\Z)$.  
		Note we also have $\begin{bsmallmatrix}q&1\\xu&y\\\end{bsmallmatrix} 
		\in \SL(2,\Z)$.  Define 
		\begin{align*}
			M_1   &=\iota_2\left(\begin{bmatrix}q&1/N\\ Nxu&y\end{bmatrix}\right)\mathcal{C}_1(m)\in \Sp(4,\Q); \quad
			M_2   =\iota_2\left(\begin{bmatrix}q&u/N\\ Nx&y\end{bmatrix}\right)\mathcal{C}_1(m)\in \Sp(4,\Q). 
		\end{align*}  
		In order to show~$[(q,1)] \approx [(q,u)]$  it suffices to find $M_0 \in \K_s(N)$ and $M_3 \in  \KlQ(\Q)$ 
		such that $M_0 M_2 = M_1 M_3$.  We do this by fiat.  
		
		Choose $ \qhat \in \Z$ such that $ \qhat q \equiv 1 \bmod k/q$, which is possible since~$k$ is squarefree 
		and~$q \bmid k$.  Set $\alpha= \qhat (u-1)/N$ and set 
		$$
		M_3= \begin{bmatrix}1&0& m^2 \alpha & -m \alpha\\ 0&1& -m \alpha &\alpha\\0&0&1&0\\0&0&0&1\end{bmatrix}
		\in  \KlQ(\Q).  
		$$
		Define $M_0\in \Sp(4,\Q)$ by $M_0=M_1 M_3 M_2\inv$, and compute  
		$$
		M_0= 
		\begin{bmatrix}
			1&0& 0 & 0\\ 
			0&1-x(u-1)(q\qhat  -1)& 0 &\frac1N q (u-1)(q\qhat  -1)\\
			0&0&1&0\\
			0& -Nx (u-1) (ux\qhat -y) &0&1+xu(u-1)(q \qhat -1)
		\end{bmatrix}.  
		$$
		To complete the proof, we will show that $M_0 \in \K_s(N)$.  
		The only entry in question is $M_0[2,4]=\frac1N q (u-1)(q\qhat  -1)$.  
		Note that $(k/q) \bmid (q \qhat -1)$ so that $k \bmid q(q \qhat -1)$. 
		Thus $M_0[2,4] \in \frac{1}{N_s}\Z$ and $M_0 \in \K_s(N)$. 
	\end{proof}
	
	Any point in $\PkZ$ may be written as $[(q,u)]$ with $q \bmid k$, 
	and Proposition~\ref{Prop4} then shows that~$[(q,u)] \approx [(q,1)]$.   
	Our final reduction will be to show that~$[(q,1)] \approx [(a,1)]$ for $a =\gcd(q, m^\flat)$.  
	This is more complicated and seems to require a congruence argument.  
	
	\begin{proposition}
		\label{Prop5}
		Let $N,m \in \N$ with $m \bmid N$ and $k = N^\flat$.  
		Let $p$ be a prime with $p \bmid k$ but $p \nmid m$.  
		Let $A\in \N$ with $(Ap) \bmid k$. 
		We have $[(A,p)], [(Ap,1)] \in \PkZ$ and 
		$[(A,p)] \approx [(Ap,1)]$.     
	\end{proposition}
	\begin{proof}
Note  $\begin{bsmallmatrix}Ap&1\\-1&0\\\end{bsmallmatrix} 
		\in \SL(2,\Z)$ and 
		select $x,y \in \Z$ with 
		$\begin{bsmallmatrix}A&p\\x&y\\\end{bsmallmatrix} 
		\in \SL(2,\Z)$.     
		 This is possible because~$k$ is squarefree and so~$A$ and~$p$ are coprime.  
		Define 
		\begin{align*}
			M_1   &=\iota_2\left(\begin{bmatrix}A&p/N\\ Nx&y\end{bmatrix}\right)\mathcal{C}_1(m)\in \Sp(4,\Q); \quad
			M_2   =\iota_2\left(\begin{bmatrix}Ap&1/N\\ -N&0\end{bmatrix}\right)\mathcal{C}_1(m)\in \Sp(4,\Q). 
		\end{align*}  
		The proposition is proved if we can find 
		$M_0 \in \K_s(N)$ and $M_3 \in  \KlQ(\Q)$ 
		such that $M_0 M_2 = M_1 M_3$. 
		\smallskip

		Let $p^{\ell} \vert\vert N$ so that $p^{\ell} $ and $Np^{-\ell} $ are coprime.  
		By hypothesis $p$ and~$m$ are coprime so that there exists a $\lambda_o \in \Z$ such that 
		$\lambda_o m \equiv 1 \bmod p^{\ell}$.  Use the Chinese Remainder Theorem (CRT) 
to create a $\lambda \in \Z$ satisfying 
		$\lambda \equiv 
		\begin{cases}
			\lambda_o,      & \bmod\, p^{\ell}, \\
			0, & \bmod\, Np^{-\ell}.  
		\end{cases}$ 
		Since $k$ is squarefree and $(Ap) \bmid k$, we know that $Ap$ and $\frac{k}{Ap}$ are coprime so that 
		there is a solution~$g_o \in \Z$ to the congruence 
		$g_o (Ap) \equiv 1-p^2 \bmod \frac{k}{Ap}$.  
		Use the CRT to create  $g \in \Z$ 
		satisfying 
		$g \equiv 
		\begin{cases}
			-\lambda,      & \bmod\, p^{\ell}, \\
			g_o, & \bmod\, Np^{-\ell}.  
		\end{cases}$ 
		Use the CRT to create  $a,b,c,d \in \Z$ 
		satisfying 
		$a,b,c,d \equiv 
		\begin{cases}
			0, -1, 1, 0,      & \bmod\, p^{\ell}, \\
			1, mg, 0, 1, & \bmod\, Np^{-\ell},   
		\end{cases}$ respectively.   
		We have $ad-bc \equiv 
		\begin{cases}
			1,      & \bmod\, p^{\ell}, \\
			1, & \bmod\, Np^{-\ell},   
		\end{cases}$ 
		so that $ad-bc \equiv 1 \bmod N$.  
		Thus 
		$\begin{bsmallmatrix}a&b\\c&d\\\end{bsmallmatrix} \bmod N \in \SL(2,\Z/N \Z)$.  
		By Lemma~{1.38} of~\cite{MR314766}, the reduction modulo~$N$ map from 
		$\SL(2,\Z)$ to $\SL(2,\Z/N \Z)$ is surjective, so that we may alter $a,b,c,d \in \Z$ 
		within their own congruence classes modulo~$N$ 
to obtain $ad-bc=1$ by renaming the variables, if necessary.  
		Since $ad-bc=1$ we may define $M_3 \in \KlQ(\Q)$ by 
		$$
		M_3= 
		\begin{bmatrix}a&0& \frac{m}{N} b & 0\\ 0&1& 0  &0  \\\frac{N}{m} c &0&d&0\\0&0&0&1\end{bmatrix}  
		\begin{bmatrix}1&0& 0 & -\frac{m}{N} g\\ \lambda &1& -\frac{m}{N} g  &\frac{1}{N} g \\ 0 &0&1&-\lambda\\0&0&0&1\end{bmatrix}. 
		$$
		Define $\chk=M_1 M_3 M_2\inv \in \Sp(4,\Q)$ and define 
		$\chk'=\chk \star \begin{bsmallmatrix}N&1&N&N\\N&N&N&N\\N&1&N&N\\1&1&1&N\end{bsmallmatrix}$
		where $\star$ is the entry-wise multiplication of matrices. 
		We claim $\chk'$ is integral and demonstrate it by computing~$\chk'$.      
		$$ 
		\chk'=
		\begin{bsmallmatrix}
			N(m\lambda+a) &-m(b\lambda+g(a-1)) & -m(agm+b\lambda m -b) & -m(Ap(b\lambda +g(a-1))-m\lambda-a+1)\\ 
			N(A\lambda-cp)&N(mgcp+m\lambda dp+gA+p)& mp(mcg+md\lambda -d+1)  &Acgmp^2+Ad\lambda mp^2+A^2gp+A\lambda m + Ap^2-cmp-A  \\
			N\frac{N}{m} c &-N(cg+d\lambda)&N(d-m(cg+d\lambda))&N(c-Ap(cg+d\lambda))\\
			N(\lambda x - yc)&N(cgmy+d\lambda my+xg+y)&my(mcg+md\lambda -d+1)&N(Ap(my(cg+d\lambda)+xg+y)+m(\lambda x -cy)-x)
		\end{bsmallmatrix}  
		$$
		Since $\chk \in \Sp(4,\Q)$, we have $\chk \in \K_s(N)$ if and only if 
		\begin{equation}
			\label{chkentry}
			\chk'[i,j]\equiv \begin{cases}
				0\mod N & \text{if } (i,j)\neq (2,4),\\
				0\mod k & \text{if } (i,j)= (2,4).\\
			\end{cases}	
		\end{equation}
		We first check 
		\begin{equation}
			\label{chkentrypadic}
			\chk'[i,j]	\equiv\begin{cases}
				0\mod p^{\ell} & \text{if } (i,j)\neq (2,4),\\
				0\mod p & \text{if } (i,j)= (2,4).\\
			\end{cases}	
		\end{equation}
		Reducing each integral entry modulo $p^{\ell}$ we have: 
		$$
		\chk' \equiv 
		\begin{bmatrix}
			N&0& 0  & 0\\ 
			N(A\lambda_o-p) &-NA\lambda_o & 0  &-p(A^2\lambda_o+m)  \\
			N\frac{N}{m}  &N\lambda_o &N &N(Ap\lambda_o+1)\\
			N(x\lambda_o-y)&-N x \lambda_o &0&-N(Apx\lambda_o+my)
		\end{bmatrix}  
		\bmod p^{\ell}. 
		$$
		Since $p^\ell \bmid N$, the matrix~$\chk'$ visibly satisfies~{(\ref{chkentrypadic})}.  
		Now we check 
		\begin{equation}
			\label{chkentrypadic1}
			\chk'[i,j]	\equiv\begin{cases}
				0\mod {N}{p^{-\ell}} & \text{if } (i,j)\neq (2,4),\\
				0\mod \frac kp & \text{if } (i,j)= (2,4).\\
			\end{cases}	
		\end{equation}
		Reducing each integral entry modulo $Np^{-\ell}$ we have: 
		$$
		\chk' \equiv 
		\begin{bmatrix}
			N&0& 0  & 0\\ 
			0 &N(Ag_o+p) & 0  &A(Apg_o+p^2-1)  \\
			0  &0 &N &0\\
			0 &N(xg_o+y) &0 & N(Ap(xg_o+y)-x)
		\end{bmatrix}  
		\bmod N p^{-\ell}. 
		$$
		Since~$N$ is divisible by $N p^{-\ell}$ we need only check $\chk'[2,4]\bmod k/p$ 
		to verify the congruence~{(\ref{chkentrypadic1})}.  
		Since $g_o(Ap) \equiv 1-p^2 \bmod k/(Ap)$, 
		we have $A(g_o Ap +p^2-1) \equiv 0 \bmod k/p$.  
		Since $\frac{k}{p} \bmid \frac{N}{p^{\ell}}$, we have $\chk'[2,4] \equiv 0 \bmod k/p$ as well.  
		By congruences~{(\ref{chkentrypadic})} and~{(\ref{chkentrypadic1})} 
we have congruence~{(\ref{chkentry})}, 
		so $\chk \in \K_s(N)$.  
		The equality $\chk M_2 = M_1 M_3$ proves that  $[(A,p)] \approx [(Ap,1)]$.  
	\end{proof}  
	
	\begin{corollary}
		\label{Cortoprop5}
		Let $N \in \N$ with  $k = N^\flat$.  We have 
		\begin{align*}
			\Sp(4,\Q) \subseteq \bigcup_{ m|N, \, \arep|m^{\flat}} 
			K_s(N)\, 
			&\iota_2\left(\begin{bsmallmatrix}\arep&1/N\\ -N&0\end{bsmallmatrix}\right)
			\Cone(m)
			\, \KlQ(\Q).  
		\end{align*}
	\end{corollary}
	\begin{proof} 
		From Proposition~\ref{Prop1} we know that every double coset of $K_s(N)\backslash \Sp(4,\Q) / \KlQ(\Q)$ 
		takes the form 
		$K_s(N)\, \iota_2\left(\begin{bsmallmatrix}q&u/N\\ Nx&y\end{bsmallmatrix}\right)\mathcal{C}_1(m) \KlQ(\Q)$ 
		for some $m \bmid N$, $q \bmid k$, and $u \in \Z$.  
		By Proposition~\ref{Prop4}, we know $[(q,u)] \approx [(q,1)]$.  
		Let $p \bmid q$ be a prime that does not divide~$m$.  
		Writing $q=Ap$, Propositions~\ref{Prop5}  and~\ref{Prop4} show that 
		$[(q,1)]=[(Ap,1)] \approx [(A,p)] \approx [(A,1)]$.  
		Removing from~$q$ every prime divisor of~$q$ that does not divide~$m$ we have 
		$[(q,1)]  \approx [(\arep,1)]$ for $\arep=\gcd(q,m)=\gcd(q,m,k)=\gcd(q,m^\flat)$.  
		Hence we may restrict the union to $\arep \bmid m^\flat$.  
	\end{proof} 
	
	We now wish to prove that distinct $(m,\arep)$ with $m \bmid N$ 
and $\arep \bmid m^\flat$ 
	give distinct double cosets 
	$K_s(N)\, 
	\iota_2\left(\begin{bsmallmatrix}\arep&1/N\\ -N&0\end{bsmallmatrix}\right)
	\Cone(m)
	\, \KlQ(\Q)$.  We proceed by a method of invariants.  
	The $1$-cusps of the paramodular group have a nice description in terms of invariants and we will 
	see that the $1$-cusps of the stable Klingen do as well.  
	Consider the lattice $L_N=\diag(1,1,1,N) \Z^4$  and the dual lattice under the standard inner product 
	$L_N^*=\diag(1,1,1,1/N) \Z^4$.  The paramodular group~$K(N)$ stabilizes~$L_N$ and the 
	transpose of the paramodular group~$K(N)'$ stabilizes~$L_N^*$.  
	For any $\sigma \in \Sp(4,\Q)$ define  
	$\oneinv(\sigma)=( \sigma_2' J L_N ) ( \sigma_2' L_N^* )\inv$ 
as a fractional ideal in~$\Z$, where $\sigma_2$ denotes the second  column of~$\sigma$.    
	In~\cite[Prop.~4.2]{PoorYuen2013} it was shown, 
following Gritsenko~\cite[Lem.~2.3]{MR1336601}, that 
	$\oneinv(\sigma)=m\Z$ for any $\sigma \in K(N)\Cone(m) \KlQ(\Q)$, when~$m\bmid N$.    
	It is thus easy to recover our $1$-cusp representative~$\Cone(m)$ from any element of the 
	double coset in the paramodular case, and this argument shows that distinct positive~$m \bmid N$ 
	give distinct double cosets $K(N)\Cone(m) \KlQ(\Q)$.  
	\smallskip
	
	The $1$-cusps of the stable Klingen have an equally pleasant description in terms of invariants.  
	Given a double coset $K_s(N)\sigma_o \KlQ(\Q)$ we can take any $\sigma \in K_s(N)\sigma_o \KlQ(\Q)$, 
	compute  $\oneinv(\sigma)=m\Z$, and conclude that 
	$K_s(N)\sigma_o \KlQ(\Q) \subseteq K(N)\Cone(m) \KlQ(\Q)$, 
	so that, by Corollary~\ref{Cortoprop5}, we have $K_s(N)\sigma_o \KlQ(\Q)= 
	K_s(N)\, \iota_2\left(\begin{bsmallmatrix}\arep&1/N\\ -N&0\end{bsmallmatrix}\right)\Cone(m)\, \KlQ(\Q)$ 
	for some~$\arep \bmid m^\flat$.  
	We will define an invariant~$\oneinvs$ such that for any 
	$\sigma \in K_s(N)\,\iota_2\left(\begin{bsmallmatrix}\arep&1/N\\ -N&0\end{bsmallmatrix}\right)\Cone(m)\,\KlQ(\Q)$ 
	we have $\oneinvs(\sigma)=\arep\Z$, when~$ \arep \bmid m^\flat$.   
	This will show that, for fixed~$m$, distinct 
$\arep \bmid m^\flat$ give distinct double cosets.  
	Moreover, this furnishes an algorithm for computing the $1$-cusp representative 
	$\iota_2\left(\begin{bsmallmatrix}\arep&1/N\\ -N&0\end{bsmallmatrix}\right)\Cone(m)$ 
in the case of the stable Klingen.  %july
The insight is that $\K_s(N)=K(N) \cap K(N_s)$ stabilizes both the lattices~$L_N^*$ 
and~$L_{N_s}^*$.   
	
	\begin{definition}
		\label{oneinvmdef}
		Let $N,m \in \N$ with $m \bmid N$.  
For any $n \in \N$, 
		set $L_n^*=\diag(1,1,1,1/n) \Z^4$. 
		For $\sigma \in \Sp(4,\Q)$ define the fractional ideal in~$\Z$, 
		$\oneinvs(\sigma)=(\sigma_2' L_{N_s}^{*})\, (\sigma_2' L_N^*)\inv$.  
	\end{definition}

	\begin{proposition}
		\label{invprop}
		Let $N,m,\arep \in \N$ with $m \bmid N$, $\arep \bmid m^\flat$, and $k = N^\flat$. 
The function~$\oneinvs$ is constant on double cosets $K_s(N)\backslash \Sp(4,\Q)/ \KlQ(\Q)$. 
For any $\sigma \in K_s(N)\,\iota_2\left(\begin{bsmallmatrix}\arep&1/N\\ 
			-N&0\end{bsmallmatrix}\right)\Cone(m)\,\KlQ(\Q)$, 
		we have $\oneinvs(\sigma)=\arep\Z$.        
	\end{proposition}
	\begin{proof}
We show that~$\oneinvs$ is an invariant.  
For $g \in  K_s(N)$, we have 
$[(g\sigma)_2]' L_{N_s}^*=[g \sigma_2]' L_{N_s}^*= \sigma_2' g' L_{N_s}^*=\sigma_2'  L_{N_s}^*$ 
because $g'$ stabilizes~$L_{N_s}^*$.  
In the same way we have 
$[(g\sigma)_2]' L_{N}^*=\sigma_2'  L_{N}^*$ 
because $g'$ stabilizes~$L_{N}^*$. 
For $p \in \KlQ(\Q)$, note that $(\sigma p)_2 = \sigma p_2 = p_{22} \sigma_2$, where $p_{22} \in \Q^{\times}$.  
Therefore $[(\sigma p)_2]' L_{N_s}^*=p_{22} \sigma_2'L_{N_s}^*$ and $[(\sigma p)_2]' L_{N}^*=p_{22} \sigma_2'L_{N}^*$, 
so that $\oneinvs(\sigma)=(\sigma_2' L_{N_s}^{*})\, (\sigma_2' L_N^*)\inv$ 
is invariant under both the left action of $g \in  K_s(N)$ and the right action of~$p \in \KlQ(\Q)$.  

		Now consider $y=\iota_2\left(\begin{bsmallmatrix}\arep&1/N\\ -N&0\end{bsmallmatrix}\right)\Cone(m)$ so that 
		$$
		y=
		\begin{bmatrix}
			1 & m & 0  & 0 \\ 
			0 & \arep & -m/N  & 1/N  \\
			0  & 0 & 1 & 0\\
			0 & -N & 0 & 0
		\end{bmatrix}; \quad 
		y_2=
		\begin{bmatrix}
			m  \\ 
			\arep  \\
			0 \\
			-N 
		\end{bmatrix}.  
		$$
		In order to compute $\oneinvs(y)$, we first compute 
		$y_2' L_{N_s}^*= m\Z +a\Z+N\frac{1}{N_s}\Z=a\Z+k\Z=a\Z$, 
and   $y_2' L_{N}^*= m\Z +a\Z+N\frac{1}{N}\Z=\Z$.  
		Accordingly,  
$\oneinvs(y)=(y_2' L_{N_s}^{*})\, (y_2' L_N^*)\inv=(a\Z)(\Z)\inv=a\Z$.   
	\end{proof}
	\smallskip
	
	{\it Proof of Theorem~\ref{Thm:1cups}.\/}  
	By Corollary~\ref{Cortoprop5}, 
	all double cosets of $K_s(N)\backslash \Sp(4,\Q) / \KlQ(\Q)$ are equal to 
	$K_s(N)\, \iota_2\left(\begin{bsmallmatrix}\arep&1/N\\ 
		-N&0\end{bsmallmatrix}\right)\Cone(m)\, \KlQ(\Q)$ 
	for some~$m \bmid N$ and~$\arep \bmid m^\flat$.  
	If we have the equality of double cosets 
	$K_s(N)\, \iota_2\left(\begin{bsmallmatrix}\arep_1&1/N\\ 
		-N&0\end{bsmallmatrix}\right)\Cone(m_1)\, \KlQ(\Q)=
	K_s(N)\, \iota_2\left(\begin{bsmallmatrix}\arep_2&1/N\\ 
		-N&0\end{bsmallmatrix}\right)\Cone(m_2)\, \KlQ(\Q)$,  
	then $m_1\Z=m_2\Z$ because $\oneinv$ takes the same value on these double cosets. 
	Then $m_1=m_2$ because the $m_i$ are positive.  
% 	Let $m=m_1=m_2$.  
	We have $\arep_1\Z=\arep_2\Z$ 
	because $\oneinvs$ gives the same ideal on these double cosets by Proposition~\ref{invprop}, and   
	then $\arep_1=\arep_2$ because the $\arep_i$ are positive divisors of~$m^\flat$.  
	The number of $1$-cusps is thus 
	$\vert Y(K_s(N)) \vert =\sum_{m \mid N}  \tau(m^\flat)$.  
	To identify this sum with~$\tau(N^2)$, note that both 
$\sum_{m \mid N}  \tau(m^\flat)$ and $\tau(N^2)$ 
are multiplicative and agree on prime powers.  
	$\qed$

 %%%%%%%%%%%%%%%%%%%
%%%%%%%%%%%%%%%%%%%
 %%%%%%%%%%%%%%%%%%%
\section{Modular structure of the one-cusps and the proof of Theorem~\ref{Thm:Gammay}}
\label{secmodular}
 %%%%%%%%%%%%%%%%%%%
%%%%%%%%%%%%%%%%%%%
 %%%%%%%%%%%%%%%%%%%

This section determines the modular curves  in the boundary of the Satake compactification 
of the stable Klingen $\Gamma=K_s(N)$.  For each double coset representative $y=\iota_2(\zrep)\Cone(m) \in Y(K_s(N))$ 
with $m \bmid N$ and $\arep \bmid m^{\flat}$, the group 
$\Gamma_y = \omega\left(y\inv K_s(N) y \cap \KlQ(\Q)  \right) \subseteq \SL(2,\Q)$ determines the boundary 
curve~$\SSS\left(\Gamma_y \backslash \UHP_1\right)$ as a compact Riemann surface.    
Since $\Gamma_y \subseteq \omega\left(y\inv K(N) y \cap \KlQ(\Q)  \right)=
\omega\left(\Cone(m)\inv K(N) \Cone(m) \cap \KlQ(\Q)  \right)$, 
from the paramodular case~{(\ref{eqparacusp})} we have 
$\Gamma_y \subseteq  \diagonedelta  \tilde{\Gamma}_1(\ell)  \diagonedelta\inv$ 
for $\ell=\gcd(m,N/m)$ and $N=m\ell \delta$.  
Therefore $\sigma \in \Gamma_y$ lets us define 
$\sigma_o =\diagonedelta\inv \sigma \diagonedelta \in \tilde{\Gamma}_1(\ell) $.  
Given $\sigma_o  \in \tilde{\Gamma}_1(\ell) $, 
the full membership $\sigma \in \Gamma_y$ amounts to a single extra congruence,
which we will prove,  
saying that a suitable conjugate of~$\sigma_o$ in $\tilde{\Gamma}_1(\ell)$ 
lies in $\tilde{\Gamma}_1(\ell,\newg) =\{\abcdgreek \in \tilde{\Gamma}_1(\ell): \beta \equiv 0 \bmod \newg  \}$ 
for $\newg=\gcd(\delta, k/\arep)$.  
Since $\tilde{\Gamma}_1(\ell,\newg)$ is conjugate to 
$\tilde{\Gamma}_1(\ell) \cap \Gamma_0(\ell\newg)$, 
the boundary curves in the Satake compactification 
of the stable Klingen are similar to the paramodular case but more varied. 
\smallskip

To begin the analysis, 
the membership $\sigma \in \omega\left(y\inv K_s(N) y \cap \KlQ(\Q)  \right) $ means that 
there is an $M_3 \in \KlQ(\Q)$ with $\omega(M_3)=\sigma$ and $y M_3 y\inv \in K_s(N)$.  
These conditions amount to~$M_3$ being symplectic along with divisibility conditions 
that force $y M_3 y\inv$ into the stable Klingen.  
The following lemma organizes and simplifies these divisibility conditions into 
more manageable integrality conditions.

\begin{lemma}
\label{beautifullemma}
Let $N,m,\arep \in \N$ with $m \bmid N$, and $\arep \bmid m^{\flat}$.  
Set $k=N^{\flat}$, $\ell=\gcd(m,N/m)$, $N=m\ell \delta$, and 
$y=\iota_2\zrep \Cone(m)$.  
For any 
$M_3 = 
\begin{bsmallmatrix}
\aswitch & & b & e\\ 
f&g& h & p\\
c& &d&q\\
 & & & r
\end{bsmallmatrix} \in M_{4\times 4}(\Q)$, define $\Mstar \in M_{4\times 4}(\Q)$ by  
\begin{align*}
\Mstar&= 
\begin{bmatrix}
\aswitch&e+mp & b-m^2 p & \frac{m}{N}(g-\aswitch-fm)\\ 
\frac{m}{N} c& r & \frac{m}{N}(r-d-qm) & 
\frac{1}{k}\left(-c \frac{m^2}{N}+N \arep^2 p -\arep[(g-fm)-(r-qm)]  \right)\\
c& q &d& \frac{m}{N} c\\
f & Np &h+mp  & g
\end{bmatrix}.  
\end{align*}
We have $y M_3 y\inv \in K_s(N)$ if and only if $\Mstar$ is integral 
and $M_3$ is symplectic, i.e., 
$\aswitch d-bc=1$, $gr=1$, $de=bq+hr$, and $ce=\aswitch q+fr$.  
In the affirmative case we have 
$g=r=\epsilon$, $\epsilon=\pm1$,
$ \aswitch \equiv d \equiv \epsilon\bmod \ell$, and 
$\abcdswitch \in \diagonedelta  \tilde{\Gamma}_1(\ell)  \diagonedelta\inv$. %% 
\end{lemma}
\begin{proof}
Assume that $M_0=y M_3 y\inv \in K_s(N)$.  
Then $M_3=y\inv M_0 y$ is symplectic and $M_0$ is given by
\begin{equation}
\label{Mnought}
M_0=
\begin{bsmallmatrix}
\aswitch+fm&N(e+mp) & b+em+hm+m^2 p & \arep(e+mp)+\frac{m}{N}(\aswitch-g+fm)\\ 
f\arep-\frac{m}{N} c&-mq+ r+Np\arep & \arep(mp+h)+\frac{m}{N}(r-d-qm) & 
\frac{1}{N}\left(-c \frac{m^2}{N}+N \arep^2 p -\arep[(g-fm)-(r-qm)]  \right)\\
c& Nq &d+mq& \frac{m}{N} c +q\arep\\
-fN & -N^2 p &-N(h+mp)  & g-fm-Np\arep
\end{bsmallmatrix}.   
\end{equation}
The integrality of the lower left $2\times 2$ block of~$\Mstar$ follows from 
the corresponding entries of the matrix $M_0 \in K_s(N)$.  
The integrality of the remaining entries of~$\Mstar$ follows from 
the corresponding entries of $M_0$ and the entries of~$\Mstar$ 
directly below and to the left.  

Conversely, suppose that $M_3$ is symplectic and~$\Mstar$ is integral.  
Then $M_0=y M_3 y\inv $ is symplectic and, 
by using the integrality of the corresponding entry of~$\Mstar$ 
as well as entries of~$\Mstar$ directly below and to the left, 
we see that 
$
M_0 \in
\Sp(4,\Q)\cap
		\begin{bsmallmatrix}
			\Z&N\Z&\Z&\Z\\\Z&\Z&\Z&(k/N)\Z\\\Z&N\Z&\Z&\Z\\N\Z&N\Z&N\Z&\Z
		\end{bsmallmatrix}  =\K_s(N).
$

Finally, suppose we are in the affirmative case. 
The equations $\aswitch d-bc=1$ and $gr=1$ follow from~$M_3$ being symplectic.  
Then $gr=1$ implies $g=r=\epsilon$ with $\epsilon=\pm1$.
The integrality of~$\aswitch,d$ follows from that of~$\Mstar$.  
Since $N= m \ell \delta$, the assertion $c \in \ell \delta\Z$ follows from 
$\Mstar[2,1]= \frac{m}{N} c \in \Z$.  
Since $\Mstar[4,2]=Np$ and $\Mstar[1,3] = b - m^2p \in \Z$, we have 
$b \in \Z + \frac{m^2}{N} \Z = \frac{1}{N/(m\ell)} \Z = \frac{1}{\delta} \Z$.  
From $\Mstar[1,4] = \frac{m}{N}(g-\aswitch-fm) \in \Z$ and $\Mstar[2,3] = \frac{m}{N}(r-d-qm) \in \Z$, 
we obtain $g \equiv \aswitch \bmod \ell$ and $r \equiv d \bmod \ell$, noting $\ell \bmid m$, 
so that 
$ \aswitch \equiv d \equiv \epsilon \bmod \ell$.  
Thus $\abcdswitch\in \diagonedelta  \tilde{\Gamma}_1(\ell)  \diagonedelta\inv$.
\end{proof}

The proof of Proposition~\ref{prop2-Gammay} below introduces many integer parameters. 
The following elementary lemma gives necessary and sufficient conditions
for the existence of an integer satisfying two separate congruences, and we leave its 
proof to the reader.

\begin{lemma}
\label{lemmatwocongruence}
Let $n_1, n_2 \in \N$, and $a_1, a_2, b_1, b_2 \in \Z$ with $\gcd(n_1,a_1)=1$ and $\gcd(n_2,a_2)=1$.  
The two congruences 
$a_1 x \equiv b_1 \bmod n_1$ and  $ a_2 x \equiv b_2 \bmod n_2$, 
have a simultaneous solution~$x \in \Z$ if and only if 
$a_1 b_2 \equiv a_2 b_1 \bmod \gcd(n_1,n_2)$.  
\end{lemma}

\begin{proposition}\label{prop2-Gammay}  %% 
Let $N,m,\arep  \in \N$ with $m \bmid N$, and $\arep  \bmid m^{\flat}$.  
Set $k=N^{\flat}$, $\ell=\gcd(m,N/m)$, $N=m\ell \delta$, and 
$y=\iota_2\zrep \Cone(m)$.  
Let $\begin{bsmallmatrix}\aswitch &b\\ c&d\end{bsmallmatrix}\in \SL(2,\Q)$ be given.  
We have $\abcdswitch \in \omega\left(y\inv K_s(N) y \cap \KlQ(\Q)  \right) $ 
if and only if 
\begin{align*}
\quad i)&\quad \begin{bmatrix}\aswitch &b_o\\ \ell c_o&d_o\end{bmatrix}:= 
\begin{bmatrix}1&0\\ 0&\delta\end{bmatrix}\inv 
\begin{bmatrix}\aswitch &b\\  c &d \end{bmatrix} 
\begin{bmatrix}1&0\\ 0&\delta\end{bmatrix} \in  \tilde{\Gamma}_1(\ell), \text{ and \hskip1.0in}\\
\quad ii)&\quad
\arep  b_o \equiv \frac{m}{\ell} \frac{m}{\arep } c_o + \frac{m}{\ell}(\aswitch -d_o) \bmod \gcd(\delta, k/\arep ).  
\end{align*}
\end{proposition}
\begin{proof} 
Assume that $\abcdswitch \in \omega\left(y\inv K_s(N) y \cap \KlQ(\Q)  \right) $.  
This means there exists an $M_3 \in \KlQ(\Q)$, 
\begin{equation}
\label{eqMthree}
M_3 = 
\begin{bmatrix}
\aswitch & & b & e\\ 
f&g& h & p\\
c& &d&q\\
 & & & r
\end{bmatrix}, 
\end{equation}
such that $y M_3 y\inv \in K_s(N)$.  
By Lemma~\ref{beautifullemma}, $\Mstar$ is integral and $M_3$ is symplectic, 
so $\aswitch d-bc=1$, $gr=1$, $de=bq+hr$, and $ce=\aswitch q+fr$.    Furthermore, 
still using Lemma~\ref{beautifullemma}, we have 
$\abcdswitch\in \diagonedelta  \tilde{\Gamma}_1(\ell)  \diagonedelta\inv$,  %
which is item~{$ i$},
and additionally 
$g=r=\epsilon$, $\epsilon=\pm1$,
$ \aswitch  \equiv d \equiv \epsilon\bmod \ell$, 
We write $\aswitch = \epsilon + \aatwo \ell$ and $d_o= \epsilon + \ddtwo \ell$ for some $\aatwo, \ddtwo \in \Z$. 
Note that we have~$d_o=d$.   
%\smallskip
\vskip0.1in

Since $\gcd(m/\ell, \delta)=1$, there exist integers~$w,x$ such that $w \frac{m}{\ell} = 1 + \delta x$.  
From $\Mstar[4,1]=f$ and $\Mstar[3,2]=q$ we see that~$f$ and~$q$ are integers and we will show that 
\begin{equation}
\label{equationfq}
f= \delta \fftwo - w \aatwo, \quad q = \delta \qqtwo - w \ddtwo, \quad \text{for some $\fftwo,\qqtwo \in\Z$.  }
\end{equation}
From $\Mstar[2,3]=\frac{m}{N}\left( r-d-qm\right) \in \Z$ and  
$$
\frac{m}{N}\left( r-d-qm\right)=\frac{m}{N}\left( \epsilon-\epsilon-\ddtwo\ell-qm\right)
=-\frac{m}{N}\ell\left( \ddtwo+\frac{m}{\ell} q\right)
=-\frac{1}{\delta}\left( \ddtwo+\frac{m}{\ell} q\right)
$$
we deduce that $\ddtwo+\frac{m}{\ell} q = \delta \qqtwotilde$ for some $\qqtwotilde \in \Z$.  
Similarly, from $\Mstar[1,4]=\frac{m}{N}\left( g-\aswitch -fm\right) \in \Z$ we deduce 
$\aatwo+\frac{m}{\ell} f = \delta \fftwotilde$ for some $\fftwotilde \in \Z$.  
Multiplying by~$w$ we have $w \ddtwo + q \equiv 0 \bmod \delta$ and 
$w \aatwo + f \equiv 0 \bmod \delta$, from which~{(\ref{equationfq})} follows. 
\smallskip

From $\Mstar[4,2]=Np \in \Z$ we have $p=\pptwo/N$ for some $\pptwo \in \Z$.  
From $\Mstar[1,3]=b-m^2 p \in \Z$ we have 
$b= \bbtwo + m^2 p = \bbtwo + \frac{m}{\ell \delta} \pptwo$ for some $\bbtwo \in \Z$.  
Therefore $\frac{1}{\delta} b_o =b= \bbtwo + \frac{1}{\delta} \frac{m}{\ell} \pptwo$ and 
$\frac{m}{\ell} \pptwo \equiv b_o \bmod \delta$.  
Finally, 
$\Mstar[2,4]=
\frac{1}{k}\left(-c \frac{m^2}{N}+N \arep^2 p -\arep [(g-fm)-(r-qm)]  \right)
\in \Z$ and $g=r$ give the congruence 
$
- c_o m+ \arep^2 \pptwo -\arep m(q-f) \equiv 0 \bmod k  
$.  
Every term is divisible by~$\arep $, and $\arep  \bmid m^{\flat} \bmid k$, so 
$
- \frac{m}{\arep } c_o + \arep  \pptwo -m(q-f) \equiv 0 \bmod \frac{k}{\arep }  
$, or   
$ \arep  \pptwo \equiv \frac{m}{\arep } c_o  +m(q-f) \bmod \frac{k}{\arep }$.  
Along with $\frac{m}{\ell} \pptwo \equiv b_o \bmod \delta$, 
we see that~$\pptwo$ satisfies two congruences meeting the hypotheses of 
Lemma~\ref{lemmatwocongruence}, and so 
$$
\arep  b_o \equiv \frac{m}{\ell} 
\left( \frac{m}{\arep } c_o  +m(q-f)  \right) \bmod \gcd(\delta,\frac{k}{\arep } ).
$$
However, $q-f \equiv w(\aatwo-\ddtwo) \bmod \delta$ by~{(\ref{equationfq})}.  
Therefore we have $\frac{m}{\ell}(q-f) \equiv \aatwo-\ddtwo \bmod \delta$ and 
$m\frac{m}{\ell}(q-f) \equiv m( \aatwo-\ddtwo) \bmod \delta$ as well.  
Making this substitution we have the desired congruence 
$
\arep  b_o \equiv 
\frac{m}{\ell} 
 \frac{m}{\arep } c_o  + m(\aatwo-\ddtwo) \equiv 
\frac{m}{\ell} 
 \frac{m}{\arep } c_o  + \frac{m}{\ell} (\aswitch -d_o)  \bmod \gcd(\delta,\frac{k}{\arep } )
$, proving item~{$ ii$}.  
\smallskip

Conversely, assume items $i$ and~$ii$.  
From item~$i$, $\begin{bsmallmatrix}\aswitch &b_o\\ \ell c_o&d_o\end{bsmallmatrix} \in  \tilde{\Gamma}_1(\ell) $,  
we see that $\aswitch = \epsilon +\aatwo \ell$ and $d_o=\epsilon+\ddtwo \ell$ for some $\epsilon \in \{\pm 1\}$, and some $\aatwo, \ddtwo \in \Z$.  From~$\aswitch d-bc=1$ we derive 
\begin{equation}
\label{eqdet}
\aswitch d_o-b_o c_o \ell=1; \quad \aatwo\ddtwo \ell - b_o c_o = -\epsilon (\aatwo+\ddtwo).
\end{equation}
Item~$ii$, $\arep  b_o \equiv \frac{m}{\ell} \frac{m}{\arep } c_o + \frac{m}{\ell}(\aswitch -d_o) \bmod \gcd(\delta, k/\arep )$, 
may be rewritten, using $w\frac{m}{\ell} \equiv 1 \bmod \delta$ and $\aswitch -d_o=\ell(\aatwo-\ddtwo)$,  as the congruence 
$\arep  b_o \equiv \frac{m}{\ell} \frac{m}{\arep } c_o + \frac{m}{\ell}wm(\aatwo-\ddtwo) \bmod \gcd(\delta, k/\arep )$.  
By Lemma~\ref{lemmatwocongruence}, 
this is precisely the condition that a solution $p_o \in \Z$ exists to the simultaneous congruences 
$$
\frac{m}{\ell} p_o \equiv b_o \bmod \delta;\quad 
\arep  p_o \equiv  \frac{m}{\arep } c_o + mw(\aatwo-\ddtwo) \bmod  \frac{k}{\arep }.  
$$
Fix some solution $p_o \in \Z$.  
From $\frac{m}{\ell} p_o \equiv b_o \bmod \delta$ we have $  p_o \equiv w b_o \bmod \delta$ and 
$p_o-w b_o = \delta \eta_o$ for some $\eta_o \in \Z$.  
\smallskip

We sequentially define the entries $g,r,f,q,p,e, h \in \Q$ of a matrix~$M_3$, written as in~{(\ref{eqMthree})}.  
Define $g=r=\epsilon$.  
Since~$\arep $ and~$k/\arep $ are coprime, there exist integers $v,y$ such that $v\arep  =1 +\frac{k}{\arep } y$.  
Since $\aswitch d_o-b_o c_o \ell=1$ by~{(\ref{eqdet})}, we know that~$\aswitch $ and~$c_o \ell$ are coprime and that 
$\aswitch +vmc_o$ and~$c_o \ell$ are also coprime in light of~$\ell \bmid m$.  
Take $\qqtwo, \eetwo \in \Z$ such that 
\begin{equation}
\label{eqqtwoetwo}
(\aswitch +vmc_o)\qqtwo - (c_o \ell)\eetwo = -c_o \eta_o.  
\end{equation}
We define $f=-w \aatwo$ and $q= \delta \qqtwo - w \ddtwo$.  
Set $p_2=p_o+vm\delta \qqtwo$, so that~$p_2$ satisfies the same first congruence as~$p_o$, 
namely 
$\frac{m}{\ell} p_2 \equiv b_o \bmod \delta$, but a slightly altered second congruence 
\begin{align}
\label{eqptwoqf}
\arep  \pptwo &\equiv \arep  p_o + \arep vm \delta \qqtwo 
\equiv \frac{m}{\arep } c_o + mw(\aatwo-\ddtwo) +m \delta \qqtwo 
\equiv \frac{m}{\arep } c_o +m \left((\delta \qqtwo - w \ddtwo)-(-w\aatwo)  \right) \notag \\
&\equiv \frac{m}{\arep } c_o + m(q-f)  \bmod \frac{k}{\arep }.  
\end{align}
We still have $\pptwo \equiv w b_o \bmod \delta$ but, setting  $\eta=\eta_o + vm\qqtwo$, we now have 
$$
\pptwo-w b_o = p_o+vm\delta \qqtwo-w b_o 
=\delta(\eta_o + vm\qqtwo) = \delta \eta .  
$$
We set $p=\pptwo/N$, $e= \eetwo-\pptwo/(\ell\delta)$, $\hhtwo = \epsilon(d \eetwo - b_o \qqtwo - \eta \ddtwo)$,  
and $h=\hhtwo -\pptwo/(\ell\delta)$.  
We have thus completed defining~$M_3 \in M_{4 \times 4}(\Q)$.  
\smallskip

We wish to show that~$M_3$ is symplectic.  The first two conditions, $\aswitch d-bc=1$ and $gr=1$, 
are already established and we only need to check the last two conditions, 
$de=bq+hr$ and $ce=\aswitch q+fr$.  
\begin{align*}
bq+hr-de &=  
\frac{1}{\delta}b_o (\delta \qqtwo - w \ddtwo)+(\hhtwo -\frac{\pptwo}{\ell\delta})\epsilon-d(\eetwo-\frac{\pptwo}{\ell\delta}) \\
&= 
b_o \qqtwo -\frac{w}{\delta} b_o \ddtwo + \epsilon \hhtwo-d \eetwo +\frac{\ddtwo \pptwo}{\delta} 
= b_o \qqtwo +\frac{\ddtwo}{\delta}\left( \pptwo-w b_o \right) + \epsilon \hhtwo - d \eetwo  \\
&= 
b_o \qqtwo +\ddtwo \eta + \epsilon \hhtwo - d \eetwo =0
\end{align*}
since $\epsilon \hhtwo = d \eetwo - b_o \qqtwo - \eta \ddtwo$.  
Checking the condition $ce=\aswitch q+fr$ has more steps.  
\begin{align*}
\aswitch q+fr-ce &=  
(\epsilon + \aatwo\ell)(\delta \qqtwo-w \ddtwo)+(- w \aatwo)\epsilon-\ell \delta c_o (\eetwo-\frac{\pptwo}{\ell\delta}) \\
&= 
(\epsilon + \aatwo\ell)\delta \qqtwo -\epsilon w \ddtwo - w \aatwo\ddtwo\ell - \epsilon w \aatwo 
-\delta c_o \ell \eetwo + c_o \pptwo \\
&= 
\delta \aswitch  \qqtwo - \epsilon w(\aatwo+\ddtwo) - w \aatwo\ddtwo\ell-\delta c_o \ell \eetwo + c_o \pptwo 
\end{align*}
We use~{(\ref{eqdet})} to make the substitution $\aatwo\ddtwo\ell= b_o c_o - \epsilon (\aatwo+\ddtwo)$.  
\begin{align*}
\aswitch q+fr-ce &=  
\delta \aswitch  \qqtwo - \epsilon w(\aatwo+\ddtwo) 
- w (b_o c_o - \epsilon (\aatwo+\ddtwo))-\delta c_o \ell \eetwo + c_o \pptwo \\
&= 
\delta \aswitch  \qqtwo-\delta c_o \ell \eetwo +c_o(\pptwo-w b_o) 
=\delta \aswitch  \qqtwo-\delta c_o \ell \eetwo +\delta c_o \eta.   
\end{align*}
To show $\aswitch q+fr-ce =0$ it suffices to show $ \aswitch  \qqtwo- c_o \ell \eetwo + c_o \eta=0$.  
Recall that $\eta=\eta_o+vm\qqtwo$, so that 
$ \aswitch  \qqtwo- c_o \ell \eetwo + c_o \eta
=\aswitch  \qqtwo- c_o \ell \eetwo + c_o (\eta_o+vm\qqtwo)
=(\aswitch +vm c_o)\qqtwo - c_o \ell \eetwo +c_o \eta_o=0$
due to the choice of $\qqtwo, \eetwo$ in~{(\ref{eqqtwoetwo})}.  
Thus $M_3$ is symplectic.  
\smallskip 

We now check that the~$\Mstar$ associated to~$M_3$ is integral.  
By direct substitution we have 
\begin{equation*}
\label{eqMstarbright}
\Mstar = 
\begin{bmatrix}
\aswitch  & \eetwo & \frac{1}{\delta}\,(b_o - \frac{m}{\ell}\pptwo) & \frac{\aatwo}{\delta}(w\frac{m}{\ell}-1)\\ 
c_o &\epsilon & \frac{\ddtwo}{\delta}(w\frac{m}{\ell}-1) 
& \frac{1}{k/\arep }\left( \arep  \pptwo -\frac{m}{\arep }c_o -m(q-f) \right)\\
c &q &d &c_o \\
f &\pptwo &\hhtwo & \epsilon
\end{bmatrix}.   
\end{equation*}
The following three established congruences show that~$\Mstar$ is indeed integral,  
$$
\frac{m}{\ell} p_2 \equiv b_o \bmod \delta;\quad w \frac{m}{\ell}  \equiv 1 \bmod \delta;\quad 
 \arep  \pptwo \equiv \frac{m}{\arep } c_o + m(q-f)  \bmod \frac{k}{\arep }. 
$$  
Since $M_3$ is symplectic and~$\Mstar$ is integral, we have
$M_0= y M_3 y \inv \in K_s(N)$ by Lemma~\ref{beautifullemma}.  We conclude
$$
\abcdswitch =\omega\left( M_3 \right) = \omega\left( y\inv M_0 y \right) 
\in \omega\left(y\inv K_s(N) y \cap \KlQ(\Q)  \right).  
$$
\end{proof}

Proposition~\ref{prop2-Gammay} has done the hard work.  
The following reformulation of~Proposition~\ref{prop2-Gammay} proves Theorem~\ref{Thm:Gammay}, 
that the open Riemann surface given by a $1$-cusp of the stable Klingen is  
isomorphic  to 
${\tilde \Gamma}_1(\ell) \cap \Gamma_0(\ell \gggcd) \backslash \UHP_1$ for some~$\ell,\gggcd \in \N$.  

\begin{theorem}
\label{Thm:Gammaytemp} 
Let $N,m,\arep \in \N$ with $m \bmid N$, and $\arep  \bmid m^{\flat}$.  
Set $k=N^{\flat}$, $\ell=\gcd(m,N/m)$, $N=m\ell \delta$, $\gggcd=\gcd(\delta, \frac{k}{\arep })$, and 
$y=\iota_2\zrep \Cone(m)$.  We have 
$$
\omega\left(y\inv K_s(N) y \cap \KlQ(\Q)  \right)= 
\theta\left( {\tilde \Gamma}_1(\ell) \cap \Gamma_0(\ell \gggcd) \right)  \theta\inv, 
$$
where $\theta = 
\begin{bsmallmatrix}1&0\\ 0&\delta\end{bsmallmatrix} 
\begin{bsmallmatrix}1&t\\ 0&1\end{bsmallmatrix} 
{\begin{bsmallmatrix}\gggcd&0\\ 0&1\end{bsmallmatrix}}
=\begin{bsmallmatrix}\gggcd&t\\ 0&\delta\end{bsmallmatrix}$ 
for any $t=-v \frac{m}{\ell}$ with $v \in \Z$ satisfying $v\arep  \equiv 1 \bmod k/\arep $.  
\end{theorem}
\begin{proof}
The equivalent identity 
$\omega\left(y\inv K_s(N) y \cap \KlQ(\Q)  \right)= 
\diagonedelta 
\begin{bsmallmatrix}1&t\\ 0&1\end{bsmallmatrix}  
({\tilde \Gamma}_1(\ell) \cap \Gamma^0(\gggcd)) 
%{\tilde \Gamma}_1(\ell, \gggcd)
\begin{bsmallmatrix}1&-t\\ 0&1\end{bsmallmatrix} 
\diagonedelta\inv,
$
where   
${\tilde \Gamma}_1(\ell) \cap \Gamma^0(\gggcd)=
{\begin{bsmallmatrix}\gggcd&0\\ 0&1\end{bsmallmatrix}}
\left( {\tilde \Gamma}_1(\ell) \cap \Gamma_0(\ell \gggcd) \right) 
{\begin{bsmallmatrix}\gggcd&0\\ 0&1\end{bsmallmatrix}}\inv 
$
%$=\{ \abcdgreek \in {\tilde \Gamma}_1(\ell ): \beta \equiv 0 \bmod \gggcd \}$, 
is simpler to prove. 
% \manami{Made the correction here! Should we leave the proof or write a short proof? yes, I think it is fairly easy!} 
Both groups are in 
$\omega\left(y\inv K(N) y \cap \KlQ(\Q)  \right)= 
\diagonedelta {\tilde \Gamma}_1(\ell ) \diagonedelta\inv 
= \diagonedelta 
\begin{bsmallmatrix}1&t\\ 0&1\end{bsmallmatrix}
{\tilde \Gamma}_1(\ell ) 
\begin{bsmallmatrix}1&-t\\ 0&1\end{bsmallmatrix}
\diagonedelta\inv$, so it suffices to assume 
\begin{equation}
\label{eqhyp}
\begin{bsmallmatrix}\aswitcho &b_o\\ c_o \ell& d_o\end{bsmallmatrix} 
\in {\tilde \Gamma}_1(\ell )=
\diagonedelta\inv
\omega\left(y\inv K(N) y \cap \KlQ(\Q)  \right)
\diagonedelta,
\end{equation}
which is item~{{\it i})} of Proposition~\ref{prop2-Gammay}, 
and show that:  
\begin{equation}
\label{eqhyptwo}
\begin{bsmallmatrix}\aswitcho &b_o\\ c_o \ell& d_o\end{bsmallmatrix}  \in 
\begin{bsmallmatrix}1&t\\ 0&1\end{bsmallmatrix}  
%{\tilde \Gamma}_1(\ell, \gggcd)
({\tilde \Gamma}_1(\ell) \cap \Gamma^0(\gggcd))
\begin{bsmallmatrix}1&-t\\ 0&1\end{bsmallmatrix} 
\end{equation}
if and only if 
\begin{equation}
\label{eqhypthree}
\begin{bsmallmatrix}\aswitcho &b_o\\ c_o \ell&d_o\end{bsmallmatrix}  \in 
\diagonedelta\inv 
\omega\left(y\inv K_s(N) y \cap \KlQ(\Q)  \right) 
\diagonedelta.   
\end{equation} 
By Proposition~\ref{prop2-Gammay}, under the assumption~{(\ref{eqhyp})}, 
the second condition~{(\ref{eqhypthree})} is equivalent to 
\begin{equation}
\label{eqhhelp}
\arep  b_o \equiv \frac{m}{\ell} \frac{m}{\arep } c_o + \frac{m}{\ell}(\aswitcho -d_o) \bmod \gggcd.  
\end{equation}
The first condition~{(\ref{eqhyptwo})} is equivalent to 
%%\begin{equation}
$$
\begin{bmatrix}1&-t\\ 0&1\end{bmatrix} 
\begin{bmatrix}\aswitcho &b_o\\ c_o \ell&d_o\end{bmatrix}
\begin{bmatrix}1&t\\ 0&1\end{bmatrix}= 
\begin{bmatrix}
\aswitcho +vmc_o & b_o -vm \left(\frac{\aswitcho -d_o}{\ell}  \right) - v \frac{m}{\ell} \frac{m}{\arep } c_o (v\arep )\\ 
\ell c_o &d_o-vm c_o
\end{bmatrix}
\in {\tilde \Gamma}_1(\ell) \cap \Gamma^0(\gggcd),   
$$
%%\end{equation}
which holds if and only if 
\begin{equation}
\label{eqhhhelp}
b_o \equiv v\frac{m}{\ell} \left(\aswitcho -d_o  \right) + v \frac{m}{\ell} \frac{m}{\arep } c_o (v\arep ) \bmod \gggcd.     
\end{equation}
Since $v\arep  \equiv 1 \bmod \gggcd$, 
conditions~{(\ref{eqhhelp})}  and~{(\ref{eqhhhelp})}  are equivalent, which concludes the proof.  
\end{proof}

%%%%%%%%%%%%%%%%%%%%%%%%%%%%%%%%%%%%%% 
%%%%%%%%%%%%%%%%%%%
%%%%%%%%%%%%%%%%%%%
%%%%%%%%%%%%%%%%%%%
		\section{Invariants for zero-cusps}
\label{seczerocusps}
%%%%%%%%%%%%%%%%%%%
%%%%%%%%%%%%%%%%%%%
%%%%%%%%%%%%%%%%%%%
%%%%%%%%%%%%%%%%%%%
%%%%%%%%%%%%%%%%%%% 

We develop invariants to distinguish the double cosets corresponding to the $0$-cusps of~$\K_s(N)$.  
In order to do this we 
 follow Gritsenko and Hulek~\cite{MR1607981} for their description of the paramodular group 
as an orthogonal group.  

\subsection{The paramodular group as an orthogonal group}

Let $\F$ be a field and let $V=\F^4$ be the vector space with standard 
basis $e_1, e_2, e_3, e_4$.  Each $g \in \GL(4,\F)$ defines a linear map $g:V\to V$, via $x \mapsto gx$,  
given by matrix multiplication.  The induced map 
$\wedge^2g: V \wedge V \to V \wedge V$ is characterized by linearity and by the property that 
$(\wedge^2 g)(x \wedge y) =(gx) \wedge (gy)$ for all $x,y\in V$.  
\begin{definition}
\label{defbilinear}
Define a nondegenerate bilinear form $(\cdot,\cdot): V \wedge V \to \F$ by requiring the equality 
$(x \wedge y, \xi \wedge \eta)\, e_1 \wedge e_2 \wedge e_3 \wedge e_4= x \wedge y\wedge \xi \wedge \eta$ 
for all $x, y, \xi, \eta \in V$.  
\end{definition}
Since $(gx) \wedge (gy)\wedge (g\xi) \wedge (g\eta)=\det(g)\, x \wedge y\wedge \xi \wedge \eta$, 
each $g \in \SL(4,\F)$ acts as an isometry on 
$\left( V \wedge V,  (\cdot,\cdot)\right)$ and, in particular, we have 
$\left( (\wedge^2 g)(x \wedge y), (\wedge^2 g)(\xi \wedge \eta)\right)=
\left(x \wedge y, \xi \wedge \eta \right)$.  
We can compute the action of $g \in \SL(4,\F)$ on $V \wedge V$ by writing 
$\nu \in V \wedge V$ as $\nu = \sum_{\alpha} c_{\alpha} x_{\alpha} \wedge y_{\alpha}$ 
for $c_{\alpha} \in \F$ 
and noting $(\wedge^2 g)\nu = \sum_{\alpha} c_{\alpha} (gx_{\alpha}) \wedge (gy_{\alpha})$.  
This works well for examples.   For a general formula written in terms of matrix multiplication, 
let $M_{4 \times 4}^{\text{\rm skew}}(\F)=\{ m \in M_{4 \times 4}(\F): m'=-m\}$, and 
define an isomorphism, $\sskew: V \wedge V\to M_{4 \times 4}^{\text{\rm skew}}(\F)$,  
by sending each $e_{\alpha} \wedge e_{\beta}$ to the skew matrix with~$1$ in the 
$(\alpha, \beta)$~entry, $-1$ in the $(\beta, \alpha)$~entry, and zeros elsewhere.  
\begin{lemma}[\cite{MR1607981}, page~$463$]
\label{lemskew}
For $g \in \SL(4,\F)$ and $\nu \in V \wedge V$ we have 
$\sskew\left((\wedge^2 g) \nu \right)= g \sskew(\nu) g'$.  
\end{lemma}
One can use the above lemma to show that the representation of $\SL(4,\F)$ on $V \wedge V$ 
is irreducible.  The representation of the subgroup $\Sp(4,\F)$ on $V \wedge V$, however, 
is not irreducible. Each $g\in \Sp(4,\F)$ satisfies $g'Jg=J$ by definition and $gJg'=J$ as a consequence.  
By the above lemma, the element $s=e_1 \wedge e_3 + e_2 \wedge e_4 \in V \wedge V$, 
satisfying $\sskew(s)=J$, is fixed by the symplectic group.  
Setting $S=\F s$ and $W=S^{\perp}=\{ \nu \in V \wedge V: (\nu,s)=0\}$, 
the decomposition of the action of $\Sp(4,\F)$  into irreducibles is 
$V \wedge V = W \oplus S$, when the characteristic of~$\F$ is not equal to two.   
A basis for~$W$ is $\basisW=
[e_1\wedge e_2, e_1\wedge e_4, e_1 \wedge e_3 + e_4 \wedge e_2, e_2\wedge e_3, e_3\wedge e_4]$.   
A convenient notation for the third basis element 
is $\shat=e_1 \wedge e_3 + e_4 \wedge e_2$, so that $(\shat,\shat)=2$.  
In this basis~$\basisW$, the bilinear form~$(\cdot,\cdot)$ is represented by the $5\times 5$~matrix 
$Q=\antidiag(1,1,2,1,1)$.  
This gives a group homomorphism 
from sympletic to orthogonal groups, 
$\Sp(4,\F)/\{\pm I\} \to \{\sigma \in \SL(5,\F): \sigma'Q\sigma=Q  \}$.  
\smallskip

The theory of $0$-cusps in degree two relies on the identification of~$\Sp(4,\Q)/P(\Q)$ 
with an isotropic Grassmannian.  % 
As in the Introduction, we define two Grassmannians.  
\begin{definition}
\label{defgrass}
Let $V = \Q^4$.  
The standard Grassmannian of two dimensional 
subspaces of~$V$ is   
$\Gr_{\Q}\left(2,4\right) = M_{4 \times 2}^{\text{\rm rank $2$}}(\Q)/\GL(2,\Q)$.  
\end{definition}
An element $\alpha \in M_{4 \times 2}(\Q)$ is called  {\em isotropic\/} 
when $\alpha' J \alpha =0$ and we 
denote the set of isotropic elements by 
$M_{4 \times 2}^{\text{\rm iso}}(\Q)= \{ \alpha \in M_{4 \times 2}(\Q):\alpha' J \alpha =0\} $.    
The second set in the following definition is 
called the {\em isotropic Grassmannian.\/}
\begin{definition}
\label{defisograss}
We define the following.
\begin{align*}
M_{4 \times 2}^{\text{\rm rank $2$, iso}}(\Q) &= 
M_{4 \times 2}^{\text{\rm rank $2$}}(\Q)  \cap  M_{4 \times 2}^{\text{\rm iso}}(\Q),\quad 
\Gr_{\Q}^{\text{\rm iso}}\left(2,4\right) = 
 M_{4 \times 2}^{\text{\rm rank $2$, iso}}(\Q)/\GL(2,\Q).  
\end{align*}
\end{definition}

The isotropic Grassmannian~$\GrisoQ$ is naturally related to the symplectic group~$\Sp(4,\Q)$. 
The first two columns of a 
symplectic $\sigma \in   \Sp(4,\Q)$ give an element 
$\pi\sigma=(\sigma_1\,\sigma_2) \in M_{4 \times 2}^{\text{\rm rank $2$, iso}}(\Q)$ 
because $\sigma' J \sigma =J$.  
This induces a map on~$\Sp(4,\Q)/P(\Q)$ that we also call~$\pi$.   
\begin{lemma}
\label{lempi}
The map~$\pi$ is a bijection.  % 
\begin{align*}
\pi: \Sp(4,\Q)/P(\Q) &\to \GrisoQ \\
\sigma P(\Q) &\mapsto  (\sigma_1\,\sigma_2) \GL(2,\Q).  
\end{align*}
\end{lemma}
\begin{proof}
The map~$\pi$ is surjective because any 
$(x\, y) \in M_{4 \times 2}^{\text{\rm rank $2$, iso}}(\Q)$ 
are the first two columns of some element in~$\Sp(4,\Q)$.  
The same observation shows that 
$M_{4 \times 2}^{\text{\rm rank $2$, iso}}(\Q)=\pi \Sp(4,\Q)$. 
To show that~$\pi$ is injective, take $\sigma, \tau \in \Sp(4,\Q)$ and assume 
that $(\sigma_1\,\sigma_2)=(\tau_1\,\tau_2)p$ for some $p \in \GL(2,\Q)$.  
The upper left block of~$\tau\inv\sigma$ is~$p$ and the lower left block is~$0$ so 
$\tau\inv\sigma \in P(\Q)$ and $ \sigma P(\Q) =  \tau P(\Q)$.  
\end{proof}

In view of the bijection~$\pi$, the double cosets 
$\Gamma \backslash \Sp(4,\Q)/P(\Q)$ can be understood as $\Gamma$-orbits 
in the isotropic Grassmannian, $\Gamma \backslash \GrisoQ$.  
This provides a uniform approach to classifying the $0$-cusps of any group~$\Gamma$ 
commensurable with~$\Sp(4,\Z)$.  
\smallskip 

We embed this isotropic Grassmannian into projective space.  
For $x,y\in V$, we have $(x\, y) \in M_{4 \times 2}^{\text{\rm iso}}(\Q)$ if and only if 
$\begin{pmatrix} x' \\ y' \end{pmatrix} J (x\, y) =0$, 
which amounts to 
$\begin{vmatrix} x_1 & y_1 \\ x_3 & y_3 \end{vmatrix}=
\begin{vmatrix} x_4 & y_4 \\ x_2 & y_2 \end{vmatrix}$, 		
after some simplification.  
For such an isotropic~$(x\, y)$ we have 
$(x \wedge y, s)= \begin{vmatrix} x_1 & y_1 \\ x_3 & y_3 \end{vmatrix}-
\begin{vmatrix} x_4 & y_4 \\ x_2 & y_2 \end{vmatrix}=0$, so that $x \wedge y \in W$.  
Furthermore, using Definition~\ref{defbilinear} of the bilinear form~$(\cdot, \cdot)$, 
we have $(x \wedge y, x \wedge y)=0$.  
In this way we obtain a bijection of the isotropic Grassmannian~$\GrisoQ$ 
with a subset of the projective space~$\Pj(W)$, a quadric 
Pl{\"u}cker variety~$\{ [\ww] \in \Pj(W): (\ww,\ww)=0\}$.  
It is important to observe that we may express the action of~$\Sp(4, \Q)$ 
on this Pl{\"u}cker variety in terms of a linear action on a representative~$\ww$ 
in the ambient vector space~$W$.     
\begin{lemma}
\label{lemwedge}
The map $\wedge: \GrisoQ {\to} \{ [\ww] \in \Pj(W): (\ww,\ww)=0\}$ defined by sending 
$(x\, y)\GL(2,\Q)$ to $[x \wedge y]$ is a bijection.  
The natural action of $\sigma \in \Sp(4,\Q)$ on $\GrisoQ$ sends $(x\, y)\GL(2,\Q)$ to 
$(\sigma x\, \sigma y)\GL(2,\Q)$.  The action induced by this bijection 
on $\{ [\ww] \in \Pj(W): (\ww,\ww)=0\}$
is the restriction of the action 
on $\Pj(W)$ characterized by sending $[x \wedge y]$ to $[\sigma x \wedge \sigma y]$ 
for $(x\, y) \in M_{4 \times 2}^{\text{\rm iso}}(\Q)$.   
\end{lemma}
%\smallskip
\begin{proof}
We sketch the surjectivity of the map~$\wedge$.  
Take $[\ww] \in \Pj(W)$ with $(\ww,\ww)=0$.  
Write $\ww=p_{12}e_1\wedge e_2+ p_{14}e_1\wedge e_4+ p_{13}\shat+
p_{23}e_2\wedge e_3+p_{34}e_3\wedge e_4 $ and note the   
Pl{\"u}cker relation $(\ww,\ww)=2(p_{12}p_{34}+p_{14}p_{23}+p_{13}^2 )=0$. 
One of the coordinates other than~$p_{13}$, say~$p_{\alpha\beta}$ 
with $\{\alpha, \beta, \gamma, \delta\}=\{1,2,3,4\}$, can be normalized to~$1$.  
Set $\mat{x_{\alpha}}{y_{\alpha}}{x_{\beta}}{y_{\beta}}=\mat{1}{0}{0}{1}$, 
so that $p_{\alpha\beta}=\det \mat{x_{\alpha}}{y_{\alpha}}{x_{\beta}}{y_{\beta}}=1$, 
and complete to an isotropic $(x\,y) \in M_{4 \times 2}^{\text{\rm  iso}}(\Q)$ 
by selecting $x_{\gamma}= \pm y_{\delta}$ in the complementary minor.  
Assign $x_{\gamma}, x_{\delta}$, and $y_{\gamma}$ to ensure 
$p_{ij}=\det \mat{x_{i}}{y_{i}}{x_{j}}{y_{j}}$ for 
$\{i,j\} \ne \{\gamma, \delta\}$, and use the Pl{\"u}cker relation for 
$\{i,j\} = \{\gamma, \delta\}$.  
\end{proof}

With these geometrical considerations established, the key to understanding the orbits of 
a commensurable group~$\Gamma$ on the isotropic Grassmannian~$\GrisoQ$ is to find a lattice~$\Lambda \subseteq W$ 
stabilized by~$\Gamma$.  For any element $[\ww] \in \Pj(W)$ we may choose a representative $\ww \in \Lambda$.  
The only price we pay for this normalization is that it is really $\pm \ww$ that is uniquely associated to $[\ww] \in \Pj(W)$.  
The dual lattice~$\Lambda^{*}$ will also be stabilized by~$\Gamma$ and numerous invariants of~$[\ww]$ present 
themselves by descending from invariants of~$\Gamma$ on~$W$.  
For example, if $\ww \in \Lambda$ then $(\ww,\ww)$ and~$(\ww, \Lambda)$ are each invariants of the 
$\Gamma$-orbits in~$W$ since, for $g \in \Lambda$, we have $(g\ww,g\ww)=(\ww,\ww)$ and 
$(g\ww, \Lambda)=(\ww, g\inv \Lambda)=(\ww,\Lambda)$.  
If $\ww^* \in \Lambda^*$, the same goes for $(\ww^*,\ww^*)$ and~$(\ww^*, \Lambda^*)$.  
Notice in our case, however, we always have $(\ww,\ww)=(\ww^*,\ww^*)=0$, so that we will require 
more subtle invariants than the norm.  
\smallskip

The paramodular group~$K(N)$ stabilizes the lattice $\CalLN=\diag(1,1,1,N) \Z^4  \subseteq V$, 
and hence stabilizes the lattice $\LamN=\left( \CalLN \wedge \CalLN\right) \cap W \subseteq W$.  
The lattice~$\LamN$ has the following $\Z$-basis 
\begin{equation}
\label{eqbasisLamN}
\LamN=
\langle e_1 \wedge e_2, N e_1 \wedge e_4, N \shat, e_2 \wedge e_3, N e_3 \wedge e_4 \rangle_{\Z}.
\end{equation}
We have $(\LamN, \LamN) = N \Z$ so that $\LamN$ is an integral lattice and we may consider the 
discriminant group, i.e., the quotient of the dual lattice by the lattice.  In order to make the discriminant group 
as small as possible, however, we rescale the bilinear form. 
\begin{definition}
\label{defrescalednorm}
For $v_1, v_2 \in V$, set $(v_1,v_2)_N= \frac{1}{N} (v_1,v_2)$.  
\end{definition} 
With this rescaling of the bilinear form we have $(\LamN, \LamN)_N =  \Z$ so that $\LamN$ is 
still integral with respect to $(\cdot, \cdot)_N$ and the dual lattice 
$\LamNstar =\{ \lambda \in W: \forall \ww \in \LamN, (\lambda,\ww)_N \in \Z\}$ has the $\Z$-basis 
\begin{equation}
\label{eqbasisLamNstar}
\LamNstar=
\langle e_1 \wedge e_2, N e_1 \wedge e_4, \frac12 \shat, e_2 \wedge e_3, N e_3 \wedge e_4 \rangle_{\Z}.
\end{equation}
The discriminant group $\LamNstar/\LamN$ is isomorphic to $\Z/2N\Z$, 
as in~\cite{MR1607981}, page~$464$.    
\begin{lemma}
\label{lemdiscgp}
There is an isomorphism of abelian groups 
\begin{align*}
\LamNstar/\LamN &\to \Z/2N\Z \\ 
\lambda+ \LamN &\mapsto (\lambda+\LamN, \shat).  
\end{align*}
\end{lemma}
\begin{proof}
We have $(\LamNstar, \shat) = (\frac12 \shat \Z, \shat) =\Z$  
and $(\LamN, \shat) = (N \shat \Z, \shat) =2N\Z$ so that the map 
$\LamNstar/\LamN \to \Z/2N\Z $  is well-defined and surjective.  
To see that the map injects, assume that $\lambda \in \LamNstar$ 
with $(\lambda, \shat) \equiv 0 \bmod 2N$.    
Since $\lambda+ \LamN =\lambda_{13} \shat+ \LamN$, we have 
$(\lambda, \shat) \equiv (\lambda_{13} \shat, \shat) \equiv 2 \lambda_{13} \bmod 2N$.  
Therefore $\lambda_{13} \equiv 0 \bmod N$ so that $  \lambda_{13} \shat \in \LamN$ and 
$\lambda \in \LamN$ as well.  
\end{proof}

%%%%%%%%%%%%%%%%%%%%%%%%%%%%%%
%%%%%%%%%%%%%%%%%%%%%%%%%%%%%%
\subsection{Invariants for the paramodular group}
%%%%%%%%%%%%%%%%%%%%%%%%%%%%%%
%%%%%%%%%%%%%%%%%%%%%%%%%%%%%%

We construct invariants for the double cosets parameterizing $0$-cusps by 
choosing representatives for elements in the projective space~$\Pj(W)$ from various  lattices.    
Given $\ww \in W\setminus \{0\}$, let $(\ww,\LamNstar)_N= \alpha \Z$  and 
$(\ww,\LamN)_N= \beta \Z$ for some $\alpha, \beta \in \Q^*$.  
We can then make the normalizations $\pm \frac{\ww}{\beta} \in \LamNstar$ 
and $\pm \frac{\ww}{\alpha} \in \LamN$.   
Accordingly, $\zeroinv(\ww):=(\pm \frac{\ww}{\alpha},\LamN)_N 
=(\ww,\LamN)_N(\ww,\LamNstar)_N\inv$ depends only on the projective class $[\ww] \in \Pj(W)$.  
\begin{definition}
\label{defzeroinv}
For $\sigma \in \Sp(4,\Q)$, define $\zeroinv(\sigma)$ as a fractional ideal in~$\Z$ by 
$$
\zeroinv(\sigma)=\zeroinv(\sigma_1 \wedge \sigma_2)
=(\sigma_1 \wedge \sigma_2,\LamN)_N(\sigma_1 \wedge \sigma_2,\LamNstar)_N\inv
=(\sigma_1 \wedge \sigma_2,\LamN)(\sigma_1 \wedge \sigma_2,\LamNstar)\inv.  
$$
\end{definition}
Recall the double cosets $ K(N)\, \Czero(wz)\, \SigQ(\Q)$ of equation~{(\ref{para0cusp})}.  
The next proposition shows that any element in this double coset determines the ideal~$w\Z$.  
\begin{proposition}
\label{propzeroinvinvariance}
Let $N=N_o f^2$ with $N_o \in \N$ squarefree and $f \in \N$.  
Let $w \bmid f$ and $z \in \Z$ be coprime to~$N$.  
For $\sigma \in K(N)\, \Czero(w z)\, \SigQ(\Q)$, we have $\zeroinv(\sigma)=w\Z$.  
\end{proposition}
\begin{proof}
For $\sigma \in K(N)\, \Czero(w z)\, \SigQ(\Q)$ we may write $\sigma = g\, \Czero(w z) p$ 
with $g \in \K(N)$ and $p \in \SigQ(\Q)$.  
We have $(\wedge \circ \pi) \sigma=(\wedge^2g)
\left[ (\wedge \circ \pi) \Czero(w z)\right] \det 
\left(\begin{smallmatrix}p_{11}&p_{12}\\ p_{21}&p_{22}\end{smallmatrix}\right)$.  
Therefore we have $\zeroinv(\sigma)=$  
$$
 \zeroinv\left[ (\wedge^2g) (\wedge \circ \pi) \Czero(w z)\right]
=\zeroinv\left[ (\wedge \circ \pi) \Czero(w z)\right]
=((\wedge \circ \pi) \Czero(w z),\LamN)_N((\wedge \circ \pi) \Czero(w z),\LamNstar)_N\inv.  
$$
To complete the proof we show 
$((\wedge \circ \pi) \Czero(w z),\LamN)_N =\frac{w^2}{N}\Z$ and 
$((\wedge \circ \pi) \Czero(w z),\LamNstar)_N =\frac{w}{N}\Z$.  
Set $x=w z$.  We have  
$$
\Czero(x)=
\begin{bsmallmatrix}
			1&0&0&0\\
			0&1&0&0\\
			0&x&1&0\\
			x&0&0&1
		\end{bsmallmatrix};  \quad
\pi \Czero(x)=
\begin{bsmallmatrix}
			1&0\\
			0&1\\
			0&x\\
			x&0
		\end{bsmallmatrix};  \quad  
(\wedge \circ \pi) \Czero(x) = 
e_1 \wedge e_2 +x \shat -x^2 e_3 \wedge e_4.  
$$
 Recalling equation~{(\ref{eqbasisLamN})},  
$\LamN=
\langle e_1 \wedge e_2, N e_1 \wedge e_4, N \shat, e_2 \wedge e_3, N e_3 \wedge e_4 \rangle_{\Z}$,  
we have  
\begin{align*}
((\wedge \circ \pi) \Czero(x),\LamN)_N  &=  
(e_1 \wedge e_2 +x \shat -x^2 e_3 \wedge e_4,\LamN)_N =
\frac{1}{N} 
\left( N\Z  +2Nx \Z  +x^2 \Z \right)  \\
&= \frac{1}{N} \gcd(N, x^2) \Z = 
\frac{1}{N} \gcd(N, w^2 z^2) \Z = 
\frac{1}{N} \gcd(N, w^2) \Z = \frac{w^2}{N}\Z.  
\end{align*}
Recalling equation~{(\ref{eqbasisLamNstar})},  %%
$\LamNstar=
\langle e_1 \wedge e_2, N e_1 \wedge e_4, \frac12 \shat, e_2 \wedge e_3, N e_3 \wedge e_4 \rangle_{\Z}$,  we have  
\begin{align*}
((\wedge \circ \pi) \Czero(x),\LamNstar)_N  &=  
(e_1 \wedge e_2 +x \shat -x^2 e_3 \wedge e_4,\LamNstar)_N =
\frac{1}{N} 
\left( N\Z  +x \Z  +x^2 \Z \right)  \\
&= \frac{1}{N} \gcd(N, x) \Z = 
\frac{1}{N} \gcd(N, w z) \Z = 
\frac{1}{N} \gcd(N, w) \Z = \frac{w}{N}\Z.  \qedhere
\end{align*}  
\end{proof}
\smallskip

We now construct a second $0$-cusp invariant for the paramodular group, 
the discriminant invariant.  
The action of $\K(N)$ fixes each element of the discriminant group~$\LamNstar/\LamN$, 
compare Lemma~{1.1} in~\cite{MR1607981}.   
For completeness, we derive this using 
 the following generators 
of the group~$\K(N)$.  
$$
J_N=
\begin{bsmallmatrix}
			1&0&1& 0\\
			0&1&0 &1/N\\
			 -1&0 &1&0\\
			0 & -N&0&1
		\end{bsmallmatrix};  \quad
t(S)=
\begin{bsmallmatrix}
			1&0&e&f\\
			0&1&f&g/N\\
			 0& 0&1&0\\
			 0&0 &0&1
		\end{bsmallmatrix};  \quad  
\text{for $e,f,g \in \Z$, and } 
S=\begin{bmatrix}e&f\\ f&g/N\end{bmatrix}.  
$$
Whereas the element $s =e_1 \wedge e_3 - e_4 \wedge e_2$ is fixed by~$\K(N)$, 
hence by both $J_N$ and $t(S)$, the modified element 
$\shat =e_1 \wedge e_3 + e_4 \wedge e_2$ is also invariant under~$J_N$ 
but transforms under the translation~$t(S)$ by $\shat \mapsto \shat +2f e_1 \wedge e_2$.  
We verify these transformations:  
\begin{align*}
(\wedge^2 J_N) \shat &= 
(\wedge^2 J_N)(e_1 \wedge e_3 + e_4 \wedge e_2) =
J_N e_1 \wedge J_N e_3 + J_N e_4 \wedge J_N e_2 \\
&= (-e_3) \wedge e_1 +(\tfrac1{N} e_2) \wedge (-N e_4) = \shat, \\
(\wedge^2 t(S)) \shat &= 
t(S) e_1 \wedge t(S) e_3 + t(S) e_4 \wedge t(S) e_2 \\
&= 
 e_1 \wedge (e e_1 +f e_2 + e_3) +(f e_1 + \frac{g}{N} e_2 + e_4) \wedge  e_2 
= 2 f e_1 \wedge e_2 + \shat.  
\end{align*}
We use the generators %\end{document}
$ g \in \{ J_N,
t\left(\begin{smallmatrix}1&0\\ 0&0\end{smallmatrix}\right),\,  
t\left(\begin{smallmatrix}0&0\\ 0&1/N\end{smallmatrix}\right),\, 
t\left(\begin{smallmatrix}0&1\\ 1&0\end{smallmatrix}\right) 
\}$ of~$K(N)$ and verify the equality of 
$(\wedge^2 g) \lambda + \LamN $ and  $ \lambda + \LamN $  
in the discriminant group~$\LamNstar/\LamN$.  
By the isomorphism of Lemma~\ref{lemdiscgp}, this equality is equivalent to 
$((\wedge^2 g) \lambda + \LamN, \shat) \equiv ( \lambda + \LamN, \shat) \bmod 2N$, 
or   $((\wedge^2 g) \lambda , \shat) \equiv ( \lambda , \shat) \bmod 2N$, 
noting $(\LamN, \shat)= 2N \Z$.  
Only the last generator $g=t\left(\begin{smallmatrix}0&1\\ 1&0\end{smallmatrix}\right) $ need be checked:   
$$
((\wedge^2 g) \lambda , \shat) = (\lambda , (\wedge^2 g)\inv \shat) 
=(\lambda , \shat -2 e_1 \wedge e_2) 
\equiv (\lambda , \shat ) \bmod 2N, 
$$
because $(\lambda ,  -2 e_1 \wedge e_2) \in (\LamNstar ,  -2 e_1 \wedge e_2)
=(N e_3 \wedge e_4\, \Z ,  2 e_1 \wedge e_2) = 2N \Z$.  
Thus, $\K(N)$ fixes the discriminant group~$\LamNstar/\LamN$ elementwise.  
\begin{definition}
\label{defsecondzeroinv}
For $\sigma \in \Sp(4,\Q)$, let $(\sigma_1 \wedge \sigma_2,\LamN)_N=\beta \Z$ for $\beta \in \Q^{\times}$ and 
define $\secondzeroinv(\sigma)$ as an element of $(\Z/2N\Z) /\{\pm 1\}$ by 
$$
\secondzeroinv(\sigma)=
\left(\pm \frac{\sigma_1 \wedge \sigma_2}{\beta}, \shat \right) \bmod 2N.  
$$
\end{definition}
We refer again to the double cosets $ K(N)\, \Czero(w z)\, \SigQ(\Q)$ of equation~{(\ref{para0cusp})}, 
and recall that each double coset is independent of the choice of   
$z \in \Z$, coprime to~$N$, as long as $z$ represents the class of $\zbar \in   (\Z/w\Z)^{\times} /\{\pm 1\}$.  
The next proposition shows that, given~$w$, any element in this double coset 
determines~$\pm z\bmod w$.  
\begin{proposition}
\label{propsecondzeroinvinvariance}
Let $N=N_o f^2$ with $N_o \in \N$ squarefree and $f \in \N$.  
Let $w \bmid f$ and $z \in \Z$, coprime to~$N$, represent the class $\zbar \in   (\Z/w\Z)^{\times} /\{\pm 1\}$.  
For $\sigma \in K(N)\, \Czero(w z)\, \SigQ(\Q)$, 
we have $\secondzeroinv(\sigma)= \pm \frac{2N}{w}z \bmod 2N$, 
so that   $\frac{w}{2N}\secondzeroinv(\sigma) \equiv \pm z\bmod w$, 
and $\zbar=(\frac{w}{2N}\secondzeroinv(\sigma) \bmod w)$.  
\end{proposition}
\begin{proof}
Consider $[\ww]=\ww \Q^{\times} \in \Pj(W)$.  Let $(\ww,\LamN)_N=\beta\Z$.  
If we rescale we have $ \pm \ww/\beta \in \LamNstar$ and $ \pm \ww/\beta +\LamN\in \LamNstar/\LamN$. 
Thus $ \pm \ww/\beta +\LamN$ is an invariant of the $\K(N)$-orbit of~$[\ww] \in \Pj(W)$.  
We apply this to $\ww=(\wedge \circ \pi) \Czero(x)= e_1 \wedge e_2 +x \shat -x^2 e_3 \wedge e_4$ and note that we have 
already calculated $(\ww,\LamN)_N=\beta\Z=\frac{w^2}{N}\Z$ 
when $x=w z$ in the proof of Proposition~{\ref{propzeroinvinvariance}}, so that 
$$
\pm \frac{\ww}{\beta}= \pm 
\left(\frac{N}{w^2} e_1 \wedge e_2 +\frac{N}{w^2}x \shat -\frac{N}{w^2} x^2 e_3 \wedge e_4\right) 
= \pm 
\left(\frac{N}{w^2} e_1 \wedge e_2 +\frac{N}{w}z\shat -N z^2 e_3 \wedge e_4\right).   
$$
Therefore 
$ (\pm \frac{\ww}{\beta} , \shat) 
= (\pm \frac{N}{w}z \shat , \shat) = \pm 2\frac{N}{w} z$, 
and  $\secondzeroinv(\sigma) = \pm 2\frac{N}{w} z \bmod 2N $ takes the same value on each 
$\sigma \in  K(N)\, \Czero(w z)\, \SigQ(\Q)$.  
Equivalently, $\zbar=(\pm z\mod w)=(\frac{w}{2N}\secondzeroinv(\sigma) \bmod w)$ is an invariant.  
\end{proof}

%%%%%%%%%%%%%%%%%%%%%%%%%%%%%%
%%%%%%%%%%%%%%%%%%%%%%%%%%%%%%
\subsection{Construction of a zero-cusp invariant for the stable Klingen}
%%%%%%%%%%%%%%%%%%%%%%%%%%%%%%
%%%%%%%%%%%%%%%%%%%%%%%%%%%%%%   

For the final invariant, we use the definition $\K_s(N)=K(N) \cap K(N_s)$ to see that the stable 
Klingen~$\K_s(N)$ stabilizes the lattice $\LamNs$ as well as~$\LamN$.  
\begin{definition}
\label{defthirdzeroinv}
Let $\sigma \in \Sp(4,\Q)$.   Define a fractional ideal in $\Z$ by 
$$
\thirdzeroinv(\sigma)=
\left(\sigma_1 \wedge \sigma_2, \LamNs \right)_{N_s} 
\left(\sigma_1 \wedge \sigma_2, \LamN \right)_{N} \inv.  
$$
\end{definition}
\begin{proposition}
\label{propthirdzeroinvinvariance}
Let $N=N_o f^2$ with $N_o \in \N$ squarefree and $f \in \N$.  
Let $w \bmid f$ and $z \in \Z$ be coprime to~$N$.  
Let $b \in \N$ satisfy $b \bmid \left( \frac{N}{w^2} \right)^\flat$.  
For $\sigma \in  K_s(N)\, 
			\iota_2\left(\begin{bsmallmatrix}1&b/N\\ 0&1\end{bsmallmatrix} \right)\mathcal{C}_0(wz) 
			\, \SigQ(\Q) $, 
we have $\thirdzeroinv(\sigma)= b \Z$.   
In particular, the value of~$\thirdzeroinv(\sigma)$ is independent of the choice of~$z$.  
\end{proposition}
\begin{proof}
The projective invariant 
$\thirdzeroinv(\ww)=
\left(\ww, \LamNs \right)_{N_s} 
\left(\ww, \LamN \right)_{N} \inv$ 
is clearly an invariant of the orbit~$\K_s(N) [\ww]$. %   
It remains to compute this invariant, setting $x=w z$, for 
$\ww =(\wedge \circ \pi) \sigma$ with 
$$
\sigma = \iota_2\left(\begin{bsmallmatrix}1&b/N\\ 0&1\end{bsmallmatrix} \right)\mathcal{C}_0(x) =
\begin{bsmallmatrix}
			1& & & \\
			 &1& &b/N\\
			  & &1& \\
			 &  & &1
		\end{bsmallmatrix}
\begin{bsmallmatrix}
			1& & & \\
			 &1& & \\
			  &x &1& \\
			x &  & &1
		\end{bsmallmatrix}= 
\begin{bsmallmatrix}
			1& 0&0 &0 \\
			\frac{b}{N} x &1&0 &b/N\\
			 0 & x&1& 0\\
			 x& 0 &0 &1
		\end{bsmallmatrix}; \quad 
\pi \sigma = 
\begin{bsmallmatrix}
			1& 0 \\
			\frac{b}{N} x &1\\
			 0 & x\\
			 x& 0 
		\end{bsmallmatrix}.  
$$
We have $\ww =(\wedge \circ \pi) \sigma= 
e_1 \wedge e_2 +x \shat +x^2\frac{b}{N}e_2 \wedge e_3 -x^2 e_3 \wedge e_4$.   
To complete the proof we show that 
$(\ww,\LamNs)_{N_s} =\frac{b w^2}{N}\Z$ and 
$(\ww,\LamN)_N =\frac{w^2}{N}\Z$.     
Recall that $b \bmid k$ for $k =N^\flat$, that $z$ is coprime to~$N$, 
and that   $b \bmid \left( \frac{N}{w^2} \right)^\flat \mid \frac{N}{w^2}$.  
We compute 
\begin{align*}
(\ww,\LamNs)_{N_s} &= 
\frac{1}{N_s} 
\left( N_s \Z + 2N_s x \Z +N_s x^2 \frac{b}{N} \Z + x^2 \Z \right) =
\frac{1}{N} 
\left( N \Z + 2N x \Z + x^2 b \Z + k x^2 \Z \right)\\ 
&= 
\frac{1}{N} 
\left( N \Z + x^2 b \Z \right) = 
\frac{1}{N}  \gcd(N, x^2 b) \Z= 
\frac{1}{N}  \gcd(N, w^2z^2 b) \Z= 
\frac{1}{N}  \gcd(N, w^2 b) \Z \\ 
&= \frac{w^2}{N} \gcd(\frac{N}{w^2} ,b ) \Z = \frac{w^2}{N} b \Z .  
\end{align*}
The second computation is simpler:  
\begin{align*}
(\ww,\LamN)_{N} &= 
\frac{1}{N} 
\left( N \Z + 2N x \Z + x^2 b \Z + x^2 \Z \right) =
\frac{1}{N} 
\left( N \Z + x^2 \Z \right)=\frac{1}{N}  \gcd(N, x^2 ) \Z\\ 
&= 
\frac{1}{N}  \gcd(N, w^2z^2) \Z= 
\frac{1}{N}  \gcd(N, w^2 ) \Z 
= \frac{w^2}{N}  \Z .  \qedhere
\end{align*}
\end{proof}
\smallskip

\begin{corollary}
\label{cordistinctnesszerocusps}
The double cosets 
$K_s(N)\, 
			\iota_2\left(\begin{bsmallmatrix}1&b/N\\ 0&1\end{bsmallmatrix} \right)\mathcal{C}_0(wz) 
			\, \SigQ(\Q) $
of Theorem~{\ref{Thm:0cups}} are distinct  
for distinct triples~$(w, \zbar, b)$, where  $w \bmid f$, 
$ \zbar \in (\Z/w\Z)^{\times}/\{\pm 1\}$, and  $b \bmid (N/w^2)^{\flat}$, and where 
$z\in \Z$, coprime to $N$, gives the class of~$\zbar$.  			  
\end{corollary}
\begin{proof}
 Given two triplets $(w_1, \zbar_1, b_1)$ and $(w_2, \zbar_2, b_2)$, assume that the corresponding double cosets are same. Using Proposition~\ref{propzeroinvinvariance} for the invariant $\zeroinv$, we get that $w_1=w_2$. Now assume that $w=w_1=w_2$ is fixed. Using 
 Proposition~\ref{propsecondzeroinvinvariance} for the invariant  $\secondzeroinv$, we can find a $z\in \Z$, coprime to $N$, such that $\zbar_1=\zbar_2=(\pm z \bmod w)$. Finally, fixing~$w$ and $z$, and 
using Proposition~\ref{propthirdzeroinvinvariance}  for the invariant  $\thirdzeroinv$, we  get that $b_1=b_2$. This proves the distinctness of these double cosets when any of these three parameters are distinct.  
\end{proof}

		%%%%%%%%%%%%%%%%%%%%%%%%%%%%%%%%%%%%%% 
%%%%%%%%%%%%%%%%%%%
	%%%%%%%%%%%%%%%%%%%
   %%%%%%%%%%%%%%%%%%%
		\section{Classification of the zero-cusps and the proof of Theorem~\ref{Thm:0cups}}
\label{secclasszerocusps}
%%%%%%%%%%%%%%%%%%%
	%%%%%%%%%%%%%%%%%%%
   %%%%%%%%%%%%%%%%%%%
		In view of the fifth union in Proposition~\ref{Prop1}, 
		in order to classify $K_s(N)\backslash \Sp(4,\Q) / \SigQ(\Q)$, it remains to determine when double cosets 
		$K_s(N)\, \iota_2\left(\begin{bsmallmatrix}q_i&u_i/N\\ Nx_i&y_i\end{bsmallmatrix}\right)\mathcal{C}_0(w_i z_i)\KlQ(\Q)$ 
		are equal.  Their equality implies the equality of $\K(N)\mathcal{C}_0(w_iz_i) \SigQ(\Q)$, so that by equation~{(\ref{para0cusp})}, $w_1=w_2$ and $z_1, z_2$ 
represent the same class in $(\Z/w\Z)^\times/\{\pm 1\}$ if we set~$w=w_1=w_2$.     
We therefore fix $w \bmid f$ and $z \in \N$ and define an equivalence relation on~$\PkZ$ 
		such that $[(q_1,u_1)] \approx [(q_2,u_2)]$ 
		precisely when 
		these elements define the same double coset in $K_s(N)\backslash \Sp(4,\Q) / \SigQ(\Q)$.  
		\begin{definition}
			\label{0cuspequivalencedef}
			Let $N, N_o, f, k \in \N$ with $N=f^2N_o$, $N_o$ squarefree, and $k = N^\flat$.  
			Let $p_i \in \PkZ$ for $i=1,2$. Suppose $w \bmid f$, and fix $z\in \Z$, coprime to~$N$, 
		to	represent a class in $(\Z/w\Z)^{\times}/\{\pm 1\}$. 
			For any choice $\begin{bsmallmatrix}q_i&u_i\\ x_i&y_i\end{bsmallmatrix} \in \SL(2,\Z)$ 
			with $\ppi\left(\Gamma^0(k) \begin{bsmallmatrix}q_i&u_i\\ x_i&y_i\end{bsmallmatrix}  \right)=p_i$, 
			the coset $K_s(N)\, \iota_2\left(\begin{bsmallmatrix}q_i&u_i/N\\ Nx_i&y_i\end{bsmallmatrix}\right)$ 
			depends only on~$p_i$, as in the third union of Proposition~\ref{Prop1}.   
			\smallskip
			
			We define $p_1 \approx_{N,w,z} p_2$ to mean 
			$$
			K_s(N)\, \iota_2\left(\begin{bmatrix}q_1&u_1/N\\ Nx_1&y_1\end{bmatrix}\right)\mathcal{C}_0(wz) \SigQ(\Q)=
			K_s(N)\, \iota_2\left(\begin{bmatrix}q_2&u_2/N\\ Nx_2&y_2\end{bmatrix}\right)\mathcal{C}_0(wz) \SigQ(\Q). 
			$$
		\end{definition}
		
		The relation of Definition~\ref{0cuspequivalencedef} is an equivalence relation and we mostly drop the 
		subscripts~$N,w,z$, and write~$[(q_1,u_1)] \approx [(q_2,u_2)]$.  
		For $i=1,2$, let us write 
		\begin{align}
			\label{equ:M1M2}
			M_i=\iota_2\left(\begin{bmatrix}q_i&u_i/N\\ Nx_i&y_i\end{bmatrix}\right)\mathcal{C}_0(wz).
		\end{align}
The equivalence~$[(q_1,u_1)] \approx [(q_2,u_2)]$ holds if and only if 
$M_0 M_2 =M_1 M_3$ for some~$M_3 \in \SigQ(\Q)$ and~$M_0 \in K_s(N)$.   
The next  proposition gives a flexible family of equivalences.  
		\begin{proposition}
			\label{Prop2-0cusp}
			Let $A,B,u, v \in \Z$. Let $N,w\in \N$ with $w^2\bmid N$, 
and $k=N^{\flat}$. Let $z\in \Z$ be coprime to~$N$ 
			and give a class  $\zbar \in (\Z/w\Z)^{\times}/\{\pm 1\}$.  
Suppose  $[(Av,B)], [(A,Bu)] \in \PkZ$.
			If $\gcd(u,Nv)=1$, then $[(Av,B)]\approx [(A,Bu)]$.
		\end{proposition}
		\begin{proof}
			First, note that $\gcd(Bu, Av)=1$, so there exist $x_0, y_0\in \Z$ such that  
 $Av  y_0-B u x_0 = 1$. 
Choose $ M_1=\iota_2\left(\begin{bsmallmatrix}Av&B/N\\ Nux_0&y_0\end{bsmallmatrix}\right)\mathcal{C}_0(wz)$  and $M_2=\iota_2\left(\begin{bsmallmatrix}A&Bu/N\\ Nx_0&vy_0\end{bsmallmatrix}\right)\mathcal{C}_0(wz)$
			so that 
			$q_1y_1 - u_1x_1= q_2y_2 - u_2x_2=Av  y_0-B u x_0 =1$ 
in the set up of Definition~\ref{0cuspequivalencedef} and equation~{(\ref{equ:M1M2})}.  
			
			Since $k$ is squarefree, $B$ and $\frac k{\gcd(B,k)}$ are coprime. Furthermore, since $\gcd(z,N)=1$ and $\gcd(u,N)=1$, $Buz^2$ is invertible modulo $\frac k{\gcd(B,k)}$. Choose an integer $E_2$  that  satisfies the congruence
			$Bu z^2 E_2\equiv A(1-vu) \bmod \frac k{\gcd(B,k)}$ and set
			\begin{align*}
				M_3&= \begin{bmatrix}
					1 & \frac{E_2N z}{w} & \frac{E_2 N}{w^2} & 0 \\
					0 & 1 & 0 & 0 \\
					0 & 0 & 1 & 0 \\
					0 & 0 & -\frac{E_2 N z}{w} & 1 
				\end{bmatrix}. 
			\end{align*}
			It is easy to check that $M_3$ is symplectic. %  
			Next define $M_0\in \Sp(4,\Q)$ by $M_0=M_1 M_3 M_2\inv$, and compute that 
			$$
			M_0= 
			\begin{bmatrix}
				1 & 0 & \frac{E_2 N}{w^2} & 0 \\
				0 & vy_0 \left(Av+B E_2 z^2\right)-Bx_0 & 0
				& \frac{-B (-A + A vu + B E_2 u z^2)}{N} \\
				0 & 0 & 1 & 0 \\
				0 & N \left( E_2 vy_0^2z^2+uvy_0
				x_0-x_0y_0\right) & 0 & A
				y_0-B u \left(E_2 y_0 z^2+u
				x_0\right) \\
			\end{bmatrix}.  
			$$
			To complete the proof that $[(Av,B)]\approx [(A,Bu)]$, we will show that $M_0 \in \K_s(N)$.  
			The only entry in question is $M_0[2,4]= \frac{-B}{N}(-A + Av u + B E_2 u z^2)$.  
			We must show  $B (-A + Av u + B E_2 u z^2) \equiv 0 \bmod k$. 
This congruence is equivalent to 
$$\frac B{\gcd(B,k)} (-A + A vu + B E_2 u z^2) \equiv 0 \bmod \frac k{\gcd(B,k)}.$$
This congruence follows from $B u z^2 E_2 \equiv A(1-vu) \bmod  k/{\gcd(B,k)}$.  
			Thus it follows from our choice of $E_2$ that $M_0[2,4] \in \frac{1}{N_s}\Z$,  
and that $M_0 \in \K_s(N)$. 
		\end{proof}

			\begin{proposition}
				\label{Prop3-0cusp}
				Let $A, B \in \Z$. Let $N,w\in \N$ with $w^2\bmid N$ and $k=N^{\flat}$. 
				Let $z\in \Z$, coprime to~$N$, represent a class 
$\zbar \in(\Z/w\Z)^{\times}/\{ \pm 1 \}$.  
				Let  $p$ be a prime with $p\bmid N$.  Suppose $[(A,Bp)] \in \PkZ$ with $(Bp)\bmid k$. We have $ [(Ap,B)] \in \PkZ$. 
				If $p\nmid \frac N{w^2}$ 	then $ [(Ap,B)] \approx [(A,Bp)]$.
			\end{proposition}
			\begin{proof}
				Since $\gcd(A, Bp)=1$, we know that~$B$ is coprime to~$A$. 
				Since $(Bp)\bmid k$ and~$k$ is squarefree, $B$ is also coprime to~$p$.  
				Therefore~$B$ is coprime to~$Ap$ and $[(Ap,B)] \in \PkZ$. 
				Select $x_1,y_1 \in \Z$ with 
				$\begin{bsmallmatrix}Ap&B\\x_1&y_1\\\end{bsmallmatrix} 
				\in \SL(2,\Z)$ and   
				$x_2,y_2 \in \Z$ with   $\begin{bsmallmatrix}A&Bp\\x_2&y_2\\\end{bsmallmatrix} 
				\in \SL(2,\Z)$.  
				Define, following~{(\ref{equ:M1M2})},  
				\begin{align*}
					M_1   &=\iota_2\left(\begin{bmatrix}Ap&B/N\\ Nx_1&y_1\end{bmatrix}\right)
					\Czero(z w)\in \Sp(4,\Q); \quad
					M_2   =\iota_2\left(\begin{bmatrix}A&Bp/N\\ Nx_2&y_2\end{bmatrix}\right)
					\Czero(z w)\in \Sp(4,\Q). 
				\end{align*}  
				The proposition follows if we find 
				$M_0 \in \K_s(N)$ and $M_3 \in  \SigQ(\Q)$    %%  
				such that $M_0 M_2 = M_1 M_3$. 
				\smallskip
				
				We will use the Chinese Remainder Theorem (CRT), 
				so we factor~$N$ and~$w$ into powers of~$p$ and factors coprime to~$p$.  
				Let $p^r \bmmid N$ so that  $N_2=N p^{-r}$ is coprime to~$p$.  
				Let $p^s \bmmid w$ so that  $w_2=w p^{-s}$ is coprime to~$p$. 
				Since $p\nmid \frac N{w^2}$ we have $r=2s$.  
				Since $w^2 \bmid N$ we have $N_2=w_2^2 N_3$ for some $N_3 \in \N$.  
				
				We define the entries needed to make~$M_3$.  
				Note that $s\ge 1$ since $ p\bmid N$.  
				Since~$z$ is coprime to~$N=N_2 p^{2s}$, 
				there exists an $f_o \in \Z$ such that $f_o z \equiv 1 \bmod p^{2s}$.  
				Use the CRT to create an $f' \in \Z$ 
				satisfying 
				$f' \equiv 
				\begin{cases}
					f_o,      & \bmod\, p^{8s}, \\
					0, & \bmod\, N_2^4.\   
				\end{cases}$ 
				Since~$k$ is squarefree and~$(Bp)\bmid k$, we see~$Bp$ is coprime to~$\frac{k}{Bp}$, 
				and, of course, $z$ is coprime to~$\frac{k}{Bp}$.   
				Thus there is an $e_o \in \Z$ such that $e_o Bp z^2 \equiv 1 \bmod \frac{k}{Bp}$.  
				Set $e_2= A (1-p^2) e_o$ and   
				$e_1=\frac{N}{w^2} e_2$.  
				Use the CRT to select an $e \in \Z$ 
				such that 
				$e \equiv 
				\begin{cases}
					0,      & \bmod\, p^{8s}, \\
					e_1, & \bmod\, N_2^4.  
				\end{cases}$ 
				Use the CRT to create  $a,b_2,c_2,d \in \Z$ 
				satisfying 
				$a,b_2,c_2,d \equiv 
				\begin{cases}
					0, -1, 1, 0,      & \bmod\, p^{8s}, \\
					1, z e_1, 0, 1, & \bmod\, N_2^4,   
				\end{cases}$ respectively. 
				We have $ad-b_2c_2 \equiv 1 \bmod N^4$ and, 
				since the modulo~$N^4$ reduction map from $\SL(2,\Z)$ to $\SL(2,\Z/N^4 \Z)$ surjects,  
				we may assume that $ad-b_2c_2=1$ by reselecting the variables $a,b_2,c_2,d$ 
				within their own equivalence classes modulo~$N^4$.  
				Define $M_3 \in \SigQ(\Q)$ by 
				$$
M_3= 
				\begin{bmatrix}
					a& w b_2& 0 & 0 \\ 
					\frac{c_2}{w}&d& 0  &0  \\
					0 &0&d&-\frac{c_2}{w}\\
					0&0&-w b_2&a
				\end{bmatrix}  
				\begin{bmatrix}
					1&0& e & \frac{f'}{w}\\ 
					0 &1& \frac{f'}{w}  &0  \\ 
					0 &0&1&0\\
					0&0&0&1
				\end{bmatrix}. 
				$$
				Define $M_0=M_1 M_3 M_2\inv \in \Sp(4,\Q)$ and define 
				$\chk'=M_0 \star \begin{bsmallmatrix}N&1&N&N\\N&N&N&N\\N&1&N&N\\1&1&1&N\end{bsmallmatrix}$.  
				Now $\chk'$ is not obviously integral, 
but if we note that $N^3 M_0 = (N M_1) (N M_3) (N M_2\inv)$ is integral, 
then $\chk''=N^3 \chk'$ is also integral.  
				Since $M_0 \in \Sp(4,\Q)$, we have $M_0 \in \K_s(N)$ if and only if 
				\begin{equation}
					\label{chkentry54}
					\chk''[i,j]\equiv \begin{cases}
						0\mod N^4 & \text{if } (i,j)\neq (2,4),\\
						0\mod N^3k & \text{if } (i,j)= (2,4).\\
					\end{cases}	
				\end{equation}
				We first check 
				\begin{equation}
					\label{chkentrypadic54}
					\chk''[i,j]	\equiv\begin{cases}
						0\mod p^{8s} & \text{if } (i,j)\neq (2,4),\\
						0\mod p^{6s+1} & \text{if } (i,j)= (2,4).\\
					\end{cases}	
				\end{equation}
				Reducing each integral entry modulo $p^{8s}$,  and 
				writing $f_o z = 1+M p^{2s}$, 
				we have: 
				\begin{align*}
					\chk'' 
					&\equiv N^2
					\begin{bmatrix}
						0 & MN_3 w_2^3 y_2 p^{5s} & * & *\\ 
						-A M N_3^2 w_2^3 p^{5s+1} 
						&N_3w_2^4(-AN_3^2f_o x_2p+BM y_2z p^{2s}-B y_2z)p^{4s} 
						& * 
						& *  \\
						N_3^2 w_2^4 z(N_3-M  p^{2s}) p^{4s}  &-M N_3^2 w_2^3 x_2 p^{5s} 
						&* & *\\
						-M N_3^2 w_2^3 x_1 p^{5s} 
						&N_3 w_2^4 (M y_1 y_2 z p^{2s}-N_3^2 f_o  x_1 x_2- y_1 y_2 z)p^{4s} 
						& * 
						&*
					\end{bmatrix} \\
					&\equiv N^2 
					\begin{bmatrix}
						* & * & -N_3^2 f_o w_2^4 p^{4s} & -BMN_3 w_2^3 p^{5s+1}\\ 
						*
						& * 
						& -B M N_3 w_2^3 p^{5s}  
						&w_2^2(-B^2 M  z p^{2s}+A^2N_3^2f_o+B^2 zt)p^{2s+1}  \\
						*  & *
						&0 & A M N_3^2 w_2^3 p^{5s}\\
						*
						& *
						& - M N_3 w_2^3 y_1 p^{5s} 
						&N_3 w_2^4  (-B M  y_1 z p^{2s+1}+A N_3^2 f_o x_1+B  y_1 z p)p^{4s}
					\end{bmatrix} 
					\bmod p^{8s}. 
				\end{align*} 
				From this it is clear that $\chk'' \bmod p^{8s}$ satisfies~{(\ref{chkentrypadic54})}.
				Now we check 
				\begin{equation}
					\label{chkentrypadic154}
					\chk''[i,j]	\equiv\begin{cases}
						0\mod N_2^4 & \text{if } (i,j)\neq (2,4),\\
						0\mod N_2^3\frac kp & \text{if } (i,j)= (2,4).\\
					\end{cases}	
				\end{equation}
				Reducing each integral entry modulo $N_2^4$ we have: 
				$$
				\chk'' \equiv N^2 
				\begin{bsmallmatrix}
					N^2& 0 & N^2 e_1  & 0\\ 
					0 & N^2(B  e_2 y_2 z^2 + B  p^2 x_2 -B  x_2 +  p)  
					& 0  &BN(-B  e_2 p z^2 - A  p^2 + A )  \\
					0  &0 &N^2 &0\\
					0 &N^2 (e_2 y_1 y_2 z^2 +  x_1 y_2 - x_2 y_1)
					&0 & N^2(p-B  e_2 p y_1 z^2 - A  p^2 y_1 +A  y_1 )
				\end{bsmallmatrix}  
				\bmod N_2^4. 
				$$
				Since~$N^4$ is divisible by $N_2^4$ we need only check $\chk''[2,4]\bmod N_2^3 k/p$ 
				to verify~{(\ref{chkentrypadic154})}.  
				Thus we need to show 
				$ BN(-B  e_2 p z^2 - A  p^2 + A ) \equiv 0 \bmod N_2 (k/p)$. 
				Remembering that $(Bp) \bmid k$, this is equivalent to 
				$B  e_2 p z^2 \equiv A(1-p^2) \bmod k/(Bp)$.  
				Using $e_2= A (1-p^2) e_o$, the desired conclusion follows from 
				$e_o Bp z^2 \equiv 1 \bmod  k/(Bp)$, 
				which is the congruence we used to define~$e_o$.    
				By~{(\ref{chkentrypadic54})} and~{(\ref{chkentrypadic154})} we have~{(\ref{chkentry54})}, 
				so $M_0 \in \K_s(N)$.  
				The equality $M_0 M_2 = M_1 M_3$ proves that  $ [(Ap,B)] \approx [(A,Bp)]$.
			\end{proof} 

	Propositions~\ref{Prop2-0cusp},  and~\ref{Prop3-0cusp}, will 
allow us to select representatives of the special form~$[(1,u)]$,
with $u|k$,
 for the equivalence 
classes in $\PkZ/{\approx}$.  
%   
%The following lemma follows from Dirichlet's Theorem on primes in arithmetic progression.  
%
%
%			\begin{lemma}
%				\label{lem:gcdreduction}
%				Let $N\in \N$ and $a\in \Z$. There exist infinitely many primes $p$ such that 
%				$$pa\equiv \gcd(a,N) \bmod N.$$
%			\end{lemma}
%			\begin{proof}
%				For any $u \in \Z$, we have  
%				
%				\begin{align}
%					\label{equ:gcdreduction}
%					ua \equiv \gcd(a,N) \bmod N  \Leftrightarrow u\frac a{\gcd(a,N) } \equiv 1 \bmod \frac N{\gcd(a,N) }.
%				\end{align}
%				Since $\frac a{\gcd(a,N)}$ and $\frac N{\gcd(a,N) }$ are coprime, there is always a solution $u_o \in  \Z$ to~{(\ref{equ:gcdreduction})}. Note that $u_o $ is also coprime to $\frac N{\gcd(a,N) }$. 
%The general solution to~\eqref{equ:gcdreduction} is 
%$u=u_o+\lambda\frac N{\gcd(a,N) }$, $\lambda \in \N$, 
%and, by Dirichlet's Theorem, this arithmetic progression contains infinitely many primes. 
%				\medit{Leave the proof during editing but omit the proof in published versions. ??} 
%\end{proof}
%			
The following theorem proves Theorem~\ref{Thm:0cups} of the Introduction.  %  
			\begin{theorem}
				Let $N, N_o, f \in \N$ with $N=f^2N_o$  and $N_o$ squarefree.  We have a disjoint double coset decomposition 
				\begin{align}
					\label{equ:0cusp-decomp}
					\Sp(4,\Q)
					&=\bigcup_{\substack{w\mid f \\ \zbar\in (\Z/w\Z)^{\times}/\{\pm 1\}}} \bigcup_{\substack{b \bmid (N/w^2)^{\flat}}}K_s(N)\iota_2\left(\begin{bmatrix}1&b/N\\ 0&1\end{bmatrix} \right)\mathcal{C}_0(wz)\SigQ(\Q).
				\end{align}
				where  $w \bmid f$, $ \zbar \in (\Z/w\Z)^{\times}/\{\pm 1\}$, 
$b \bmid (N/w^2)^{\flat}$, and 
				$z\in \Z$, coprime to $N$, gives the class of 
				$\zbar$.  
			\end{theorem}
			
			\begin{proof}  % 
According to Proposition~{\ref{Prop1}}, 
we know that $\Sp(4,\Q)$ is a union of double cosets of the form 
$K_s(N)\, \iota_2\left(\begin{bsmallmatrix}q&u/N\\ Nx&y\end{bsmallmatrix}\right)\Czero(w z)
			\, \SigQ(\Q)$
for $[(q,u)] \in \PkZ$	and $k=N^\flat$. 
We may assume that $u \in \N$ and $u \bmid k$, which reverses the usual roles 
of~$q$ and~$u$.    
If $u>1$, let $u=p_1\cdots p_s$  where the $p_i$, $1\le i \le s$,  
are distinct primes dividing~$k$ and coprime to~$q$.       
Applying Proposition~\ref{Prop3-0cusp}, if $p_i\nmid \frac{N}{w^2}$,  we have 
				\begin{align*}
[(q,u)]= 
					[(q,p_1\cdots p_s)]
\approx [(p_i q,p_1\cdots p_{i-1}p_{i+1}\cdots p_s)].
				\end{align*}
				By repeating this process for all $p_i\nmid \frac{N}{w^2}$ one at a time, we get 
				%\begin{align*}
					$[(q,u)]\approx[(q_1,b)] $ 
				%\end{align*}
				where $b\bmid \frac{N}{w^2}$ and $b \bmid k$.   
If $u=1$, we have the same conclusion for $b=1$.  
Next, using  Proposition~\ref{Prop2-0cusp} with $A:=1$, $v:=q_1$, $B:=b$, 
and $u:=1$, we derive that $[(q_1,b)]\approx[(1,b)]$ with $b\bmid (\frac{N}{w^2})^\flat$. 
This gives the union \eqref{equ:0cusp-decomp} for $\Sp(4,\Q)$. 
It remains to prove that the double coset decomposition is disjoint. 
The disjointness follows from Corollary~\ref{cordistinctnesszerocusps}.  
				\end{proof}
				
				\begin{remark}
					It follows from the decomposition \eqref{equ:0cusp-decomp} that the number of $0$-cusps for $\K_s(N)$ is 	
$$
\vert X(\K_s(N)) \vert = 
\sum_{w \vert f}\phi'(w) \, \tau\left( (N/w^2)^\flat \right), 
$$
where $\tau(n)=\vert  \{d \in \N: d \bmid n\}  \vert$, 
and $\phi'(w)=\vert  (\Z/w\Z)^{\times}/\{\pm 1\}  \vert$.  
				\end{remark}
				
%%%%%%%%%%%%%%%%%%%%%%%%%%%%%%%%%%%%%%
%%%%%%%%%%%%%%%%%%%
%%%%%%%%%%%%%%%%%%%
%%%%%%%%%%%%%%%%%%%
		\section{Incidence relations and the  proof of Theorem~\ref{Thm:Incidence}}
\label{secincidence}
%%%%%%%%%%%%%%%%%%%
%%%%%%%%%%%%%%%%%%%
%%%%%%%%%%%%%%%%%%%
%%%%%%%%%%%%%%%%%%%
%%%%%%%%%%%%%%%%%%% 			

We now explain which $0$-cusps are in the closure of which $1$-cusps and thereby classify the 
incidence relations in the cusp structure of the Satake compactification~$\SSS\left( K_s(N)\backslash \UHP_2 \right)$. 
We use the notation of the Introduction.    
Let $\Gamma \subseteq \Sp(4,\Q)$ be a subgroup commensurable with~$\Sp(4,\Z)$.  
Let $y \in Y(\Gamma)$ %be a representative of a $1$-cusp corresponding to the double 
%coset $\Gamma \gamma \KlQ(\Q)$, 
and set 
$\Gamma_{y} = \omega\left(y\inv \Gamma y \cap \KlQ(\Q)  \right)  \subseteq \SL(2,\Q)$.  
The Riemann surface~$\Gamma_{y} \backslash \UHP_1$ has its own 
Satake compactification~$\SSS\left( \Gamma_{y}\backslash \UHP_1 \right) 
=  \Gamma_{y}\backslash \UHP_1 \cup \Gamma_{y} \backslash \Pj^1(\Q)$ 
and its own $0$-cusps, which are $\Gamma_{y}$-orbits $\Gamma_{y}\left( \frac{a}{c} \right)$ 
for a finite set of $\frac{a}{c} \in \Pj^1(\Q)$.  
These $0$-cusps of~$\SSS\left( \Gamma_{y}\backslash \UHP_1 \right)$  have a natural mapping via 
$\Psi_{2,1,y}: \SSS\left(\Gamma_y \backslash \UHP_1 \right) \to 
\SSS\left(\Gamma \backslash \UHP_2 \right)$ 
into the 
Satake compactification 
$\SSS\left( \Gamma\backslash \UHP_2 \right) 
=  \Gamma\backslash \UHP_2 \cup \Gamma\backslash \UHP_{2,1}^* \cup \Gamma \backslash \GrisoQ$.  
This mapping sends the $\Gamma_{y}$-orbit $\Gamma_{y}\left( \frac{a}{c} \right) \subseteq \Pj^1(\Q)$ 
to the $\Gamma$-orbit 
$\Gamma 
\begin{bsmallmatrix}
			a&0\\
			0&1\\
			c&0\\
			0&0
		\end{bsmallmatrix}
\GL(2,\Q) \subseteq \GrisoQ$.  
By the general theory, all $0$-cusps of $\SSS\left( \Gamma\backslash \UHP_2 \right)$ 
that are in the closure of a $1$-cusp 
$\Gamma {y}j_1( \UHP_{1})$ are images of the $0$-cusps in  
$\SSS\left( \Gamma_{y}\backslash \UHP_1 \right)$, and all   $0$-cusps of 
$\SSS\left( \Gamma\backslash \UHP_2 \right)$ are in the closure of some 
$1$-cusp in $\SSS\left( \Gamma\backslash \UHP_2 \right)$.  
To describe this natural mapping~$\Psi_{2,1,y}$ in terms of double cosets, let 
$\rho=\begin{bsmallmatrix} a & b \\ c & d\end{bsmallmatrix} \in \SL(2,\Q)$ be a representative 
of the double coset $\Gamma_{y} \rho P_1(\Q)$ corresponding to 
the $0$-cusp  $\Gamma_{y}\left( \frac{a}{c} \right)$.   
Recall the monomorphism~$\iota_1$ from equation~{(\ref{omegaiotadef})}.   
The double coset corresponding to the orbit 
$\Gamma 
\begin{bsmallmatrix}
			a&0\\
			0&1\\
			c&0\\
			0&0
		\end{bsmallmatrix} \GL(2,\Q)$  
is $\Gamma y \iota_1\left( \rho \right) P(\Q)$.  

In summary, the double coset $\Gamma_{y} \rho P_1(\Q)$ 
corresponding to a $0$-cusp of $\SSS\left( \Gamma_{y}\backslash \UHP_1 \right) $ 
is identified via $\Psi_{2,1,y}$ 
with a $0$-cusp in $\SSS\left( \Gamma\backslash \UHP_2 \right)$ corresponding to the 
double coset $\Gamma y \iota_1( \rho ) P(\Q)$. 
Thus $0$-cusps of $1$-cusps are identified with $0$-cusps in the Satake compactification 
$\SSS\left( \Gamma\backslash \UHP_2 \right)$ according to the rule: %  
\begin{equation}
\label{eqcuspidentification}
\Gamma_{y} \rho P_1(\Q) \longmapsto \Gamma y \iota_1\left( \rho \right) P(\Q), \quad 
%\text{for $\gamma \in Y(\Gamma)$ and $\rho \in \SL(2,\Q)$.  }
\end{equation}
for $y \in Y(\Gamma)$ and $\rho \in \SL(2,\Q)$.

%%%%%%%%%%%%%%%%%%%%%%%%%%%%%%
%%%%%%%%%%%%%%%%%%%%%%%%%%%%%%
\subsection{Incidence in the Satake compactification of the paramodular group}
\label{subsecparincidence}
%%%%%%%%%%%%%%%%%%%%%%%%%%%%%%
%%%%%%%%%%%%%%%%%%%%%%%%%%%%%%

The incidence of the boundary curves and points 
in $\SSS\left( K(N) \backslash \UHP_2 \right)$ 
was worked out in~\cite{PoorYuen2013} without using invariant theory for the $0$-cusps.  
We review the result here and give a second proof that does use invariant theory.  
The $1$-cusps for~$\Gamma=K(N)$ are parameterized by $m \in \N$ with $m \bmid N$.  
Let $\ell= \gcd(m, N/m)$ and $N = m\ell \delta$.  
For $\Cone(m) \in Y\left(K(N) \right)$ we have 
$\Gamma_{\Cone(m)} = 
\begin{bsmallmatrix}1&0\\ 0&\delta \end{bsmallmatrix}
\tilde{\Gamma}_1(\ell) 
\begin{bsmallmatrix}1&0\\ 0&\delta \end{bsmallmatrix}\inv$, as in equation~{(\ref{eqparacusp})}.

The following lemma gives  double coset representatives 
for $\tGoneo \backslash \SL(2,\Z)/P_1(\Z)$.   
The case~$\ell=\ell_1=\ell_2$ corrects 
Lemma~{4.4} from~\cite{PoorYuen2013}, which incorrectly let $\dbar$ run over 
$ \left( \Z/\ell\Z\right)^{\times}/\{ \pm 1\}$ instead of 
$ \left( \Z/\lcm(q,\ell/q)\Z\right)^{\times}/\{ \pm 1\}$.  
%Set $\phi(n)= \vert \left(\Z/n\Z\right)^{\times} \vert$ and 
%$\phi'(n)= \vert \left(\Z/n\Z\right)^{\times}/\{ \pm 1\} \vert$. 
%
\begin{lemma}
\label{lemcorrection}
Let $\ell_1, \ell_2 \in \N$ with $\ell_1 \bmid \ell_2$.  
For each $q \bmid \ell_2$ and $\ubar \in \left( \Z/ \gcd(q, \ell_2/q) \Z\right)^{\times}$, 
fix a representative~$u$, coprime to~$\ell_2$, and 
$\begin{bsmallmatrix}u &x\\ q&y \end{bsmallmatrix} \in \SL(2,\Z)$.  
The left coset 
$\begin{bsmallmatrix}u &x\\ q&y \end{bsmallmatrix} P_1(\Z)$ is 
independent of the choice of~$x$ and~$y$, and we denote it by 
$\begin{bsmallmatrix}u &*\\ q&* \end{bsmallmatrix}P_1(\Z)$. 

For each such $\begin{bsmallmatrix}u &x\\ q&y \end{bsmallmatrix}$ and 
$\dbar \in \left( \Z/ \gcd(\ell_1, \lcm(q, \ell_2/q)) \Z\right)^{\times}/\{ \pm 1\}$, 
fix a representative~$d$, coprime to~$\ell_2$, and 
$\begin{bsmallmatrix}a &b\\ c &d \end{bsmallmatrix} \in \Gamma_0(\ell_2)$.  
The right coset %henri
$(\tGammaone(\ell_1) \cap \Gamma_0(\ell_2))\begin{bsmallmatrix}a &b\\ c&d \end{bsmallmatrix}$ is 
independent of the choice of~$a, b$, and~$c$, and we denote it by 
$(\tGammaone(\ell_1) \cap \Gamma_0(\ell_2))\begin{bsmallmatrix}* &*\\ *&d \end{bsmallmatrix}$.

We have a disjoint double coset decomposition 
\begin{equation}
\label{eqsl2zcusps}  %% 29
\SL(2,\Z)= 
\bigcup_{q,\ubar,\dbar} 
\left( \tGoneo \right) 
\begin{bsmallmatrix}*&*\\ *&d \end{bsmallmatrix} 
\begin{bsmallmatrix} u &*\\ q&* \end{bsmallmatrix} 
P_1(\Z),
\end{equation}
for $q \bmid \ell_2$, $\ubar \in \left( \Z/ \gcd(q, \ell_2/q) \Z\right)^{\times}$,  and 
$\dbar \in \left( \Z/ \gcd(\ell_1, \lcm(q, \ell_2/q)) \Z\right)^{\times}/\{ \pm 1\}$.  
\end{lemma}

\newcommand\dotunion{\overset{\cdot}{\cup}}
\begin{proof}
	%The last assertion follows from Lemma~\ref{lemcoprimelift}. 
	 Recall the classical parametrization of
	the cusps of $\Gamma_0(\ell_2)$,
	\begin{equation}
		\label{eqgammazerocusps}
		\Gamma_0(\ell_2) \backslash \SL(2,\Z)/P_1(\Z)
		= \dot{\cup}_{q,\ubar} \Gamma_0(\ell_2)
		\begin{bsmallmatrix}u&*\\ q&* \end{bsmallmatrix} P_1(\Z),
	\end{equation}
	with $q \bmid \ell_2$ and $\ubar \in \left( \Z/ \gcd\left(q, \ell_2/q\right) \Z\right)^{\times}$,
	where $u \in \ubar$ is chosen coprime to~$\ell_2$. For $ \dbar\in \left( \Z/\ell_1\Z\right)^{\times}$, fix $d$ such that 
	$\gcd(d,\ell_2)=1$. Given such $d$, we choose 	$\begin{bsmallmatrix}a &b\\ c &d \end{bsmallmatrix} \in \Gamma_0(\ell_2)$.  	Next, writing $\tGamma=\tGammaone(\ell_1) \cap \Gamma_0(\ell_2)$, we claim
	\begin{equation}
		\label{eqgammazerocosets}
		\Gamma_0(\ell_2) = \bigcup_{\dbar\ \in \left( \Z/\ell_1\Z\right)^{\times}/\{\pm 1\}} \tGamma
		\begin{bsmallmatrix}*&*\\ \ell_2*&d \end{bsmallmatrix}.
	\end{equation}
		
To see \eqref{eqgammazerocosets}, let $\begin{bsmallmatrix}\alpha&\beta\\ \ell_2\gamma&\delta \end{bsmallmatrix} \in \Gamma_0(\ell_2)$.
	Then $\gcd(\delta,\ell_2)=1$, so $\gcd(\delta,\ell_1)=1$ because $\ell_1 \bmid \ell_2$, and any fixed
	set of representatives of $\left( \Z/\ell_1\Z\right)^{\times}/\{ \pm 1\}$ contains a~$d$ with
	$d \equiv \pm \delta \bmod \ell_1$. For such a~$d$ one checks that the lower right
	entry of
	$\begin{bsmallmatrix}\alpha&\beta\\ \ell_2\gamma&\delta \end{bsmallmatrix}
	\begin{bsmallmatrix}*&*\\ \ell_2*&d \end{bsmallmatrix}\inv$
	is congruent to $ \pm 1 \bmod \ell_1$, whence the product lies in~$\tGamma$.

	Now, 
	combining~\eqref{eqgammazerocusps} and~\eqref{eqgammazerocosets}, we have
	$$
	\tGamma \backslash \SL(2,\Z)/P_1(\Z)
	= \dot{\bigcup}_{q,\ubar} \left( \bigcup_{\dbar\ \in \left( \Z/\ell_1\Z\right)^{\times}/\{ \pm 1\}}
	\tGamma
	\begin{bsmallmatrix}*&*\\ \ell_2*&d \end{bsmallmatrix}
	\begin{bsmallmatrix}u&*\\ q&* \end{bsmallmatrix} P_1(\Z) \right),
	$$
	but this inner union need not be disjoint.  We must therefore find, for each fixed $q$ and~$u$,
	necessary and sufficient conditions for two representatives $d_1, d_2$ to give the same double coset.
	
	Fix $\begin{bsmallmatrix}u&x\\ q&y \end{bsmallmatrix} \in \SL(2,\Z)$ and $\dbar \in \left( \Z/\ell_1\Z\right)^{\times}/\{ \pm 1\}$. For two representatives $d_1, d_2$
	coprime to~$\ell_2$, fix
	$\begin{bsmallmatrix}a_1&b_1\\ \ell_2 c_1&d_1 \end{bsmallmatrix},
	\begin{bsmallmatrix}a_2&b_2\\ \ell_2 c_2&d_2 \end{bsmallmatrix} \in \Gamma_0(\ell_2)$.
	The two double cosets agree if and only if there is a $t \in \Z$ with
	$$
	\begin{bsmallmatrix}a_1&b_1\\ \ell_2 c_1&d_1 \end{bsmallmatrix}
	\begin{bsmallmatrix}u&x\\ q&y \end{bsmallmatrix}
	\begin{bsmallmatrix}1&t\\ 0&1 \end{bsmallmatrix}
	\begin{bsmallmatrix}u&x\\ q&y \end{bsmallmatrix}\inv
	\begin{bsmallmatrix}a_2&b_2\\ \ell_2 c_2&d_2 \end{bsmallmatrix}\inv
	\in \tGamma.
	$$
	Since $-I \in \tGamma$, we do not need to separately consider
	$\begin{bsmallmatrix}-1&t\\ 0&-1 \end{bsmallmatrix}$.  Since $u y - xq=1$, multiplying out gives
\begin{equation}
	\label{threematrices}
		\begin{bsmallmatrix}a_1&b_1\\ \ell_2 c_1&d_1 \end{bsmallmatrix}
	\begin{bsmallmatrix}1-u q t& u^2 t\\ -q^2 t& 1+u q t \end{bsmallmatrix}
	\begin{bsmallmatrix}d_2&-b_2\\ -\ell_2 c_2&a_2 \end{bsmallmatrix}.
\end{equation}
Since the matrices on the left and right of \eqref{threematrices} are in $\Gamma_0(\ell_2)$, 
the exact condition for the product to lie in
	$\Gamma_0(\ell_2)$ is $\ell_2 \bmid q^2 t$, that is,
	\begin{equation}
		\label{eqtcond}
		\frac{\ell_2}{\gcd(\ell_2,q^2)} \bmid t .
	\end{equation}
	Such $t$ certainly exist and any such may be written $t = \frac{\ell_2}{\gcd(\ell_2,q^2)}\, t_2$ for some $t_2 \in \Z$.
	
	For the condition that the product lies in $\tGammaone(\ell_1)$ it suffices to look at the lower right
	entry, since the product lies in $\Gamma_0(\ell_2) \subseteq \Gamma_0(\ell_1)$ and has determinant~$1$,
	so its diagonal entries are inverse to one another modulo~$\ell_1$.  Modulo~$\ell_1$, using
	$\ell_1 \bmid \ell_2$, the three matrices in \eqref{threematrices} become
	$\begin{bsmallmatrix}a_1&b_1\\ 0&d_1 \end{bsmallmatrix}$,
	$\begin{bsmallmatrix}1-u q t& u^2 t\\ 0& 1+u q t \end{bsmallmatrix}$,
	$\begin{bsmallmatrix}d_2&-b_2\\ 0&a_2 \end{bsmallmatrix}$,
	and the product is
	$\begin{bsmallmatrix}*&*\\ 0& a_2 d_1 (1+u q t) \end{bsmallmatrix} \bmod \ell_1$.
	So the condition is %that we may choose $t_2$ with
	\begin{equation}
		\label{eqmaincond}
\exists t_2 \in \Z: \quad
		a_2 d_1 \left( 1 + u\, \frac{q \ell_2 t_2}{\gcd(\ell_2,q^2)}\right) \equiv \pm 1 \bmod \ell_1 .
	\end{equation}
Next, we let $x=1 + u\, \frac{q \ell_2 t_2}{\gcd(\ell_2,q^2)}$.
	Then \eqref{eqmaincond} can written as two simultaneous congruences  	
\begin{equation}
		\label{eqmaincond1}
\exists x \in \Z: \quad
		a_2 d_1x \equiv \pm 1 \bmod \ell_1, \text{ and } 
x \equiv 1 \bmod  \frac{u q \ell_2 }{\gcd(\ell_2,q^2)}.
	\end{equation}
%	and 
%	\begin{equation}
%		\label{eqmaincond2}
%		x \equiv 1 \bmod  \frac{u q \ell_2 }{\gcd(\ell_2,q^2)}.
%	\end{equation}
%	Next we will show that \eqref{eqmaincond} is the necessary and sufficient condition. 	
By Lemma~\ref{lemmatwocongruence}, there exists such an $x$ satisfying  \eqref{eqmaincond1}   if and only if 
\begin{equation}
	\label{eqmaincond3}
	a_2 d_1 \equiv \pm 1 \bmod \gcd\left(\ell_1, u q \ell_2/\gcd(\ell_2,q^2)\right), 
\text{ or }  
a_2 d_1 \equiv \pm 1 \bmod \gcd\left(\ell_1,  q \ell_2/\gcd(\ell_2,q^2)\right).
\end{equation}
Since $	a_2 d_2 \equiv  1 \bmod \ell_2$,  multiplying by $d_2$ on the both side of equivalence of \eqref{eqmaincond3}, we get
\begin{equation}
	\label{eqmaincond6}
	 d_1 \equiv \pm d_2	  \bmod \gcd\left(\ell_1,  q \ell_2/\gcd(\ell_2,q^2)\right).
\end{equation}
	 In other words, $d_1$ and $d_2$ represent the same class 
	$\dbar\in\left( \Z/\gcd\left(\ell_1, q \ell_2/\gcd(\ell_2,q^2)\right)\Z\right)^{\times}/\{ \pm 1\}$.  Since
	$q \bmid \ell_2$ we have 
	$
q \ell_2/\gcd(\ell_2,q^2) = \ell_2/\gcd\left(\ell_2/{q},q\right)
	= \lcm\left(\ell_2/q, q\right),
	$
	Thus letting $\dbar$ run over
	 $\left( \Z/ \gcd(\ell_1, \lcm(q, \ell_2/q)) \Z\right)^{\times}/\{ \pm 1\}$ gives a disjoint decomposition and
	proves~\eqref{eqsl2zcusps}. 
	
\end{proof}
\begin{remark}
The conclusions of the theorems in~\cite{PoorYuen2013} are correct even though Lemma~{4.4} was incorrect.  
Proposition~{6.2}, which cited Lemma~{4.4}, only required~$d$ to be integral, not to run over the classes 
of $ \left( \Z/\lcm(q,\ell/q)\Z\right)^{\times}/\{ \pm 1\}$.  
Theorem~{1.4} counted the ramification of the map 
$\Psi_{2,1,\Cone(m)}:\SSS\left( K(N)_{\Cone(m)} \backslash \UHP_1 \right)\to \SSS\left( K(N) \backslash \UHP_2 \right)$ 
at each $0$-cusp of  $\SSS\left( K(N) \backslash \UHP_2 \right)$.  
The proof of Theorem~{1.4}, however, did not cite Lemma~{4.4} and implicitly used a correct version of the lemma.  
\end{remark}

We continue with the paramodular case.  
The case $\ell=\ell_1=\ell_2$  gives double coset representatives for 
$\tGammaone(\ell) \backslash \SL(2,\Z)/P_1(\Z)$, which correspond to the $1$-cusps of the 
paramodular group.  
The $\Psi_{2,1,\Cone(m)}$    
map of the cusps of $\SSS\left( K(N)_{\Cone(m)} \backslash \UHP_1 \right)$ 
to the $0$-cusps of $\SSS\left( K(N) \backslash \UHP_2 \right)$ induces:
\begin{equation}
\label{eqcuspidentificationkn}  %% 30 
\begin{bsmallmatrix}1&0\\ 0&\delta \end{bsmallmatrix}
\tilde{\Gamma}_1(\ell) 
\begin{bsmallmatrix}*&*\\ *&d \end{bsmallmatrix} 
\begin{bsmallmatrix}u&*\\ q&* \end{bsmallmatrix} 
\begin{bsmallmatrix}1&0\\ 0&\delta \end{bsmallmatrix}\inv 
P_1(\Z)
\longmapsto 
K(N) \Czero\left( \tfrac{\ell}{q} d\right) P(\Q),
\end{equation}
so that for the representative $\Czero(wz) \in X\left( K(N) \right)$ 
of the resulting double coset we may take 
$w=\ell/q$ and $ \pm z \equiv \pm d \bmod w$, see~\cite[Th.~6.2]{PoorYuen2013}.    
\smallskip

We now show how to reproduce these results by using invariants for the $0$-cusps.  % tom
We let 
$ \rho= 
\begin{bsmallmatrix}1&0\\ 0&\delta \end{bsmallmatrix}
\begin{bsmallmatrix}*&*\\ *&d \end{bsmallmatrix} 
\begin{bsmallmatrix}u&*\\ q&* \end{bsmallmatrix} 
\begin{bsmallmatrix}1&0\\ 0&\delta \end{bsmallmatrix}\inv 
\in X\left(\begin{bsmallmatrix}1&0\\ 0&\delta \end{bsmallmatrix}
\tilde{\Gamma}_1(\ell) \begin{bsmallmatrix}1&0\\ 0&\delta \end{bsmallmatrix}\inv   \right)$ 
parameterize a $0$-cusp of  $\SSS(\Gamma_{\Cone(m)} \backslash \UHP_1)$.   
From the equality of double cosets 
$
K(N) \Cone(m)
\iota_1\left(\begin{bsmallmatrix}1&0\\ 0&\delta \end{bsmallmatrix}\begin{bsmallmatrix}*&*\\ *&d \end{bsmallmatrix} \begin{bsmallmatrix}u&*\\ q&* \end{bsmallmatrix} \begin{bsmallmatrix}1&0\\ 0&\delta \end{bsmallmatrix}\inv \right)
P(\Q)=K(N) \Czero(w z) P(\Q)$, we need to determine $w$ and $\pm z \bmod w$.  
Upon multiplication,  
\begin{align*}
\rho &= 
\begin{bsmallmatrix}1&0\\ 0&\delta \end{bsmallmatrix}
\begin{bsmallmatrix}\alpha &1\\ \ell \beta &d \end{bsmallmatrix}
\begin{bsmallmatrix}u &x\\ q&y \end{bsmallmatrix}
\begin{bsmallmatrix}1&0\\ 0&1/\delta \end{bsmallmatrix} 
=\begin{bsmallmatrix}\alpha u  + q&\frac{\alpha x + y}{\delta}\\ \delta(\ell\beta u +d  q)&\ell\beta x + d y \end{bsmallmatrix}\\
\sigma &= \Cone(m) \iota_1(\rho)=
\begin{bsmallmatrix}
			1&m& & \\
			0&1& & \\
			 & &1&0\\
			 & &-m&1
		\end{bsmallmatrix}
\begin{bsmallmatrix}
			\alpha u  + q&0&\frac{\alpha x + y}{\delta}&0\\
			0&1&0&0\\
			\delta(\ell\beta u +d q)&0&\ell\beta x + d y&0\\
			0&0&0&1
		\end{bsmallmatrix}
=
\begin{bsmallmatrix}
			\alpha u  + q&m&\frac{\alpha x + y}{\delta}&0\\
			0&1&0&0\\
			\delta(\ell\beta u +d q)&0&\ell\beta x + d y&0\\
			-m \delta(\ell\beta u +d q)&0&-m (\ell\beta x + d y)&1
		\end{bsmallmatrix}.  
\end{align*}
We compute $\ww= \sigma_1 \wedge \sigma_2 \in W$  so that we can compute the invariant 
$\zeroinv(\sigma)=w\Z$ of Proposition~\ref{propzeroinvinvariance},  
which is equal to $\zeroinv(\ww)=(\ww, \LamN)_N (\ww, \LamNstar)_N\inv$.  
Demonstrating $(\ww, \LamNstar)_N=\frac{q}{\ell} \Z$ and $(\ww, \LamN)_N= \Z$ will give us 
$\zeroinv(\sigma)=\frac{\ell}{q} \Z$, so that we recover $w=\frac{\ell}{q}$.  
We work out the more involved case $(\ww, \LamNstar)_N=\frac{q}{\ell} \Z$ 
and leave $(\ww, \LamN)_N= \Z$ to the reader.  If we set 
$\begin{bsmallmatrix}A&B\\ C&D \end{bsmallmatrix} =
\begin{bsmallmatrix}\alpha u  +q&*\\ \ell \beta u  + d q&* \end{bsmallmatrix} = 
\begin{bsmallmatrix}\alpha&1\\ \ell \beta&d  \end{bsmallmatrix} 
\begin{bsmallmatrix}u &x\\ q&y \end{bsmallmatrix} 
\in \SL(2,\Z)$, then we note for future use that $\ell = \ell( AD-BC) \in \ell A \Z + C \Z$ so that $\ell A \Z + C \Z=\ell  \Z + C \Z$.  
We use $m \bmid N$ in the fourth equality and $d $ coprime to~$\ell$ in the eleventh.  
\begin{align*}
\ww = \sigma_1 \wedge \sigma_2  &= 
(\alpha u  +q) e_1 \wedge e_2 + m^2 \delta(\ell \beta u  + d q) e_1 \wedge e_4 
-m\delta (\ell \beta u  + d q) \shat -\delta (\ell \beta u  + d q) e_2 \wedge e_3   \\
(\ww,\LamNstar)_{N} &= 
\frac{1}{N} 
\left( N (\alpha u  +q)\Z + m^2 \delta(\ell \beta u  + d q) \Z +m\delta (\ell \beta u  + d q) \Z +N\delta (\ell \beta u  + d q)\Z \right) \\ 
&= 
\frac{1}{N} 
\left( N (\alpha u  +q)\Z   +m\delta (\ell \beta u  + d q) \Z  \right) 
= 
\frac{m \delta}{N} 
\left( \ell (\alpha u  +q)\Z + (\ell \beta u  + d q) \Z  \right)\\ 
&= 
\frac{m \delta}{N}  \left( \ell A\Z + C \Z \right) =
\frac{m \delta}{N}  \left( \ell \Z + C \Z \right) =
\frac{1}{\ell}  \gcd(\ell, C) \Z= \frac{1}{\ell}  \gcd(\ell, \ell \beta u  + d q) \Z\\ 
&=  \frac{1}{\ell}  \gcd(\ell,  d q) \Z =  \frac{1}{\ell}  \gcd(\ell,  q) \Z=  \frac{q}{\ell}  \Z.  
\end{align*}

Now we check the discriminant group invariant~$\secondzeroinv(\sigma)= \pm \frac{2N}{w}z \bmod 2N$.  
We have already mentioned that $(\sigma_1 \wedge \sigma_2, \LamN)_N=(\ww, \LamN)_N= \Z$, 
so, for $(\ww, \LamN)_N= \beta_o\Z$, we may take $\beta_o=1$.  We see that 
\begin{align*}
\secondzeroinv(\sigma) &= 
( \pm \frac{\ww}{\beta_o}, \shat ) \bmod 2N = 
( \pm \frac{-m\delta (\ell \beta u  + d q)}{1} \shat, \shat ) \bmod 2N \\
&= 
\pm\left( 2 m \ell \delta \beta u  + 2 m \delta d  q \right) \bmod 2N =  
\pm 2 m \delta d  q  \bmod 2N
\end{align*}
is an invariant of the double coset 
$K(N) \Cone(m) \iota_1(\rho) P(\Q)$.  
Dividing through by $2 m \delta q$ we see that $\pm d  \bmod w$ is also an invariant and this shows that we 
may take $\pm z \equiv \pm d  \bmod w$ by Proposition~\ref{propsecondzeroinvinvariance}.    
This completes the recovery of the two $0$-cusp invariants 
$w$ and $\pm z\bmod w$ for the double coset 
$$
K(N)\Cone(m)
\iota_1\left(\begin{bsmallmatrix}1&0\\ 0&\delta \end{bsmallmatrix}\begin{bsmallmatrix}*&*\\ *&d \end{bsmallmatrix} \begin{bsmallmatrix}u&*\\ q&* \end{bsmallmatrix} \begin{bsmallmatrix}1&0\\ 0&\delta \end{bsmallmatrix}\inv \right)
P(\Q)=K(N)  \Czero(wz) P(\Q).  
$$

%%%%%%%%%%%%%%%%%%%%%%%%%%%%%%
%%%%%%%%%%%%%%%%%%%%%%%%%%%%%%
\subsection{Incidence in the Satake compactification of the stable Klingen}
%%%%%%%%%%%%%%%%%%%%%%%%%%%%%%
%%%%%%%%%%%%%%%%%%%%%%%%%%%%%%

This entire subsection is devoted to the proof of Theorem~\ref{Thm:Incidence}.  
The $1$-cusps of the stable Klingen~$K_s(N)$ are parameterized by 
$\Cone(m,a)=\iota_2\left(\begin{bsmallmatrix}a&1/N\\ -N&0\end{bsmallmatrix}\right)\Cone(m) \in Y(K_s(N))$ 
for $m,a \in \N$ with $m \bmid N$ and $a \bmid m^\flat$.    
Again let $\ell= \gcd(m, N/m)$ and $N = m\ell \delta$.  
Also select $v \in \Z$ such that $va \equiv 1 \bmod \frac{k}{a}$.  
%We know that~$v$ exists because $a$ is squarefree and so $a$ and~$\frac{k}{a}$ are coprime for $k=N^\flat$.    
Set $\gggcd=\gcd(\delta, \frac{k}{a})$.  We have, 
by Theorem~\ref{Thm:Gammay},  
$$
\Gamma_{\Cone(m,a)}= 
\begin{bsmallmatrix}\gggcd&-v \frac{m}{\ell}\\ 0&\delta\end{bsmallmatrix}\, 
%{\tilde \Gamma}_1(\ell \gggcd)\,  
\left( {\tilde \Gamma}_1(\ell ) \cap \Gamma_0(\ell \gggcd) \right)
\begin{bsmallmatrix}\gggcd&-v \frac{m}{\ell}\\ 0&\delta\end{bsmallmatrix}\inv.  
$$

We may choose the same representatives for the double cosets of 
$ {\tilde \Gamma}_1(\ell ) \cap \Gamma_0(\ell \gggcd)  \backslash \SL(2,\Q)/P_1(\Q)$ and 
$ {\tilde \Gamma}_1(\ell ) \cap \Gamma_0(\ell \gggcd)  \backslash \SL(2,\Z)/P_1(\Z)$ 
because $ \SL(2,\Q)=\SL(2,\Z) P_1(\Q)$.  
Making use of Lemma~{\ref{lemcorrection}}, 
the $0$-cusps of $\SSS\left(\Gamma_{\Cone(m,a)} \backslash \UHP_1 \right)$ are parameterized by the 
$\begin{bsmallmatrix}\gggcd&-v \frac{m}{\ell}\\ 0&\delta\end{bsmallmatrix}$ conjugate of 
\begin{equation}
\label{eqsl2zcuspsstable}
\SL(2,\Z)= 
\bigcup_{q,\ubar,\dbar} 
%\tilde{\Gamma}_1(\ell\gggcd) 
{\tilde \Gamma}_1(\ell ) \cap \Gamma_0(\ell \gggcd) 
\begin{bsmallmatrix}*&*\\ \ell \gggcd*&d \end{bsmallmatrix} 
\begin{bsmallmatrix}u&*\\ q&* \end{bsmallmatrix} 
P_1(\Z),
\end{equation}
where $q \bmid \ell \gggcd$, $\ubar \in \left( \Z/ \gcd(q, \ell \gggcd/q) \Z\right)^{\times}$, 
$\dbar \in \left( \Z/\gcd\left(\ell,\lcm(q,\ell \gggcd/q)\right)\Z\right)^{\times}/\{ \pm 1\}$, 
and $u\in \ubar$, $d \in \dbar$ may be safely chosen coprime to~$N$.  
Set $\GGgcd=\gcd(\gggcd,q)$.  
We will prove Theorem~\ref{Thm:Incidence} by showing 
that $\Psi_{2,1,{\Cone(m,a)}}$ maps $0$-cusps according 
to the following action on their corresponding double cosets:  
\begin{equation}
\label{eqcuspidentificationksn}  %% 32
\begin{bsmallmatrix}\gggcd&-v \frac{m}{\ell}\\ 0&\delta\end{bsmallmatrix}
%\tilde{\Gamma}_1(\ell\gggcd) 
{\tilde \Gamma}_1(\ell ) \cap \Gamma_0(\ell \gggcd) 
\begin{bsmallmatrix}*&*\\ \ell\gggcd*&d \end{bsmallmatrix} 
\begin{bsmallmatrix}u&*\\ q&* \end{bsmallmatrix} 
\begin{bsmallmatrix}\gggcd&-v \frac{m}{\ell}\\ 0&\delta\end{bsmallmatrix}\inv 
P_1(\Z)
\longmapsto 
K_s(N) \iota_2\left(\begin{bsmallmatrix}1&b/N\\ 0&1 \end{bsmallmatrix}  \right) 
\Czero\left( w z \right) P(\Q),
\end{equation}
for $w=\ell \GGgcd/q$ and $ \pm z \equiv \pm d \bmod w$, and 
$b=\frac{\gggcd}{\GGgcd} \gcd(a, \frac{m q}{\ell})  = \frac{\gggcd}{\GGgcd} \gcd(a, \frac{m}{w}) $.  
\smallskip

For appropriate $d_1, d_2, x_o, y_o \in \Z$, with $d_1$ coprime to~$N$, let  
$$
\rho= 
\begin{bsmallmatrix}\gggcd&-v \frac{m}{\ell}\\ 0&\delta\end{bsmallmatrix}
\begin{bsmallmatrix}d_1&N^3\\ N^3d_2&d \end{bsmallmatrix} 
\begin{bsmallmatrix}u&x_o\\ q&y_o \end{bsmallmatrix} 
\begin{bsmallmatrix}\gggcd&-v \frac{m}{\ell}\\ 0&\delta\end{bsmallmatrix}\inv 
\in Y\left( \begin{bsmallmatrix}\gggcd&-v \frac{m}{\ell}\\ 0&\delta\end{bsmallmatrix}\left(\tilde{\Gamma}_1(\ell)\cap\Gamma_0(\ell\gggcd)\right) \begin{bsmallmatrix}\gggcd&-v \frac{m}{\ell}\\ 0&\delta\end{bsmallmatrix}\inv   \right)  
$$
parameterize a $0$-cusp of 
$\SSS\left(\Gamma_{\Cone(m,a)} \backslash \UHP_1 \right)$.    
Multiplied partially out,  
\begin{align*}
\rho&= 
\begin{bsmallmatrix}1&0\\ 0&\delta \end{bsmallmatrix}
\begin{bsmallmatrix}\gggcd&-v \frac{m}{\ell}\\ 0&1\end{bsmallmatrix}
\begin{bsmallmatrix}d_1&N^3\\ N^3d_2&d \end{bsmallmatrix} 
\begin{bsmallmatrix}u&x_o\\ q&y_o \end{bsmallmatrix} 
\begin{bsmallmatrix}\gggcd&-v \frac{m}{\ell}\\ 0&1\end{bsmallmatrix}\inv 
\begin{bsmallmatrix}1&0\\ 0&\delta \end{bsmallmatrix}\inv
=
\begin{bsmallmatrix}1&0\\ 0&\delta \end{bsmallmatrix}
\begin{bsmallmatrix}S&*\\ T&* \end{bsmallmatrix}
\begin{bsmallmatrix}1&0\\ 0&\delta \end{bsmallmatrix}\inv, \text{ where} \\
\gggcd S &= d_1 \gggcd u  - d\,  \frac{m}{\ell} q v +N^3\left(\gggcd q - d_2 \frac{m}{\ell} u  v \right); \quad
\gggcd T = dq +d_2 N^3 u  = q \left( d+ N^2 \frac{N}{q} d_2 u  \right).  
\end{align*}
\begin{lemma}
We have $\gcd( \gggcd S, \gggcd T) = \gcd(\gggcd, q)=\GGgcd$.  
\end{lemma}
\begin{proof}
The matrix 
$ \begin{bsmallmatrix}\gggcd S&\sharp\\ \gggcd T& \sharp \end{bsmallmatrix} =
\begin{bsmallmatrix}S&*\\ T&* \end{bsmallmatrix}
\begin{bsmallmatrix}\gggcd&-v \frac{m}{\ell}\\ 0&1\end{bsmallmatrix}
=
\begin{bsmallmatrix}\gggcd&-v \frac{m}{\ell}\\ 0&1\end{bsmallmatrix} 
\begin{bsmallmatrix}d_1&N^3\\ N^3d_2&d \end{bsmallmatrix} 
\begin{bsmallmatrix}u&x_o\\ q&y_o \end{bsmallmatrix} $ 
is integral and has determinant~$\gggcd$, so that 
$\gcd( \gggcd S, \gggcd T) \bmid \gggcd$.  
However, $\gcd( \gggcd T, \gggcd ) = \gcd( dq, \gggcd ) = \gcd( q, \gggcd ) $ 
since $d$ is coprime to~$N$, and $\gggcd \bmid N$.  
Therefore $\gcd( \gggcd S, \gggcd T) \bmid \gcd(\gggcd, q)$.  
Every term of $\gggcd S$ and $\gggcd T$, however, is divisible by $\gggcd$ or~$q$, so that 
$\gcd( \gggcd S, \gggcd T) = \gcd(\gggcd, q)=\GGgcd$.  
\end{proof}
In order to compute the three invariants of the double coset 
$K_s(N) \Cone(m,a) \iota_1(\rho) P(\Q)$, we set 
\begin{align*}
\sigma &= \Cone(m,a) \iota_1(\rho)=
\Cone(m,a) \iota_1
\left(\begin{bsmallmatrix}1&0\\ 0&\delta \end{bsmallmatrix}\begin{bsmallmatrix}S&*\\ T&* \end{bsmallmatrix}\begin{bsmallmatrix}1&0\\ 0&1/\delta \end{bsmallmatrix}  \right)  =
\Cone(m,a) \iota_1
\left(\begin{bsmallmatrix}S&*\\ \delta T&* \end{bsmallmatrix}  \right) 
\\
&=
\begin{bsmallmatrix}
			1&m& 0&0 \\
			0&a& -m/N& 1/N\\
			0& 0&1&0\\
			0 & -N&0&0
		\end{bsmallmatrix}
\begin{bsmallmatrix}
			S &0&*&0\\
			0&1&0&0\\
			\delta T&0&*&0\\
			0&0&0&1
		\end{bsmallmatrix}
=
 \begin{bsmallmatrix}
			S &m&*&0\\
			-\frac{m}{N} \delta T &a&*&1/N\\
			\delta T&0&*&0\\
			0&-N&0&0
		\end{bsmallmatrix}.
\end{align*}
Each invariant is computed in terms of $\ww=(\wedge \circ \pi)\sigma=\sigma_1 \wedge \sigma_2 \in W$, 
and we have   
\begin{align}
\label{eqwwtime}
\ww = \sigma_1 \wedge \sigma_2  &= 
(aS +\frac{m^2 \delta}{N} T) e_1 \wedge e_2 -NS e_1 \wedge e_4 
-m\delta T\shat -a\delta T e_2 \wedge e_3  -N \delta T e_3 \wedge e_4 .  
\end{align}
The following proposition verifies the value $w=\frac{\ell \GGgcd}{q}$ in equation~{(\ref{eqcuspidentificationksn})}.  
\begin{proposition}
\label{prop72}
We have $(\ww,\LamNstar)_{N}=\frac{q}{\ell \gggcd} \Z$, 
$(\ww,\LamN)_{N}=\frac{G}{\gggcd} \Z$, and 
$\zeroinv(\sigma)=\frac{\ell \GGgcd}{q} \Z$.  
\end{proposition}
\begin{proof}
We have, recalling $m \bmid N$,  and $N=m \ell \delta$, 
\begin{align*}
(\ww,\LamNstar)_{N} &= 
\frac{1}{N} 
\left(  (aS +\frac{m^2 \delta}{N} T) N\Z + NS\Z +m\delta T\Z +Na\delta T\Z +N \delta T \Z\right) \\ 
&= 
\frac{1}{N} 
\left(  (aNS +m^2 \delta T) \Z + NS\Z +m\delta T\Z  \right)
= 
\frac{1}{N} 
\left(  m^2 \delta T \Z + NS\Z +m\delta T\Z  \right)\\ 
&= 
\frac{1}{N} 
\left( NS\Z +m\delta T\Z  \right)=
\frac{m \delta}{N} 
\left( \ell S\Z +T\Z  \right).  
\end{align*}
Now $\ell( S\Z+T\Z)=\frac{\ell}{\gggcd}(\gggcd S\Z+ \gggcd T\Z) =
\frac{\ell}{\gggcd} \gcd(\gggcd S, \gggcd T)\Z=\frac{\ell}{\gggcd} \GGgcd\, \Z$ 
is a sublattice of $\left( \ell S\Z +T\Z  \right)$, so we have, using $\GGgcd \bmid (\gggcd S)$, 
$\ell \GGgcd \bmid \ell \gggcd \bmid \ell \delta \bmid N$,  $d $ is coprime to~$N$, 
in steps $3, 5, 6$, respectively, 
\begin{align*}
(\ww,\LamNstar)_{N} &= 
\frac{m \delta}{N} 
\left( \ell S\Z +T\Z + \frac{\ell}{\gggcd} \GGgcd\, \Z \right)=
\frac{m \delta}{N \gggcd} 
\left( \ell \gggcd S\Z +\gggcd T\Z + {\ell}{\GGgcd}  \Z \right)=
\frac{1}{\ell \gggcd} 
\left( \gggcd T\Z + {\ell}{\GGgcd}  \Z \right) \\
&= 
\frac{1}{\ell \gggcd} 
\left( (dq +d_2 N^3 u  )\Z + {\ell}{\GGgcd}  \Z \right) =
\frac{1}{\ell \gggcd} 
\left( dq \Z + {\ell}{\GGgcd}  \Z \right) =
\frac{1}{\ell \gggcd} 
\left(  q \Z + {\ell}{\GGgcd}  \Z \right) \\
&= \frac{1}{\ell \gggcd}  \gcd(q, \ell \GGgcd) \Z = 
 \frac{q}{\ell \gggcd} \Z.  
\end{align*}  
The final step uses $q \bmid (\ell \GGgcd)$.  
This follows from $q \bmid (\ell \gggcd)$ and $\gggcd=\GGgcd\left(\frac{\gggcd}{\GGgcd} \right)$, 
noting $\gggcd/ \GGgcd= \gggcd/ \gcd(q, \gggcd)$ is coprime to~$q$ since $\gggcd$ is squarefree.  
\smallskip

Now we show $(\ww,\LamN)_{N}=\frac{G}{\gggcd} \Z$, 
using $\gcd(\frac{m}{\ell}, \delta)=1$ in the fifth step.    
\begin{align*}
(\ww,\LamN)_{N} &= 
\frac{1}{N} 
\left(  (aS +\frac{m^2 \delta}{N} T) N\Z + NS\Z +2Nm\delta T\Z +Na\delta T\Z +N \delta T \Z\right) \\ 
&= 
\frac{1}{N} 
\left(  (NaS +m^2 \delta T) \Z + NS\Z  +N \delta T \Z\right)
= 
\frac{1}{N} 
\left(  m^2 \delta T \Z + NS\Z +N\delta T\Z  \right)\\ 
&= 
\frac{m}{\ell} T\Z  +S \Z +\delta T\Z = S\Z+T\Z  =
\frac{1}{\gggcd}\left(\gggcd S\Z+\gggcd T\Z\right)=\frac{\GGgcd}{\gggcd} \Z.   
\end{align*}
Thus $\zeroinv(\sigma)=(\sigma_1 \wedge \sigma_2,\LamN)_{N}(\sigma_1 \wedge \sigma_2,\LamNstar)_{N}\inv=
\left( \frac{\GGgcd}{\gggcd} \Z\right)\left( \frac{q}{\ell\gggcd} \Z\right)\inv=\frac{\ell \GGgcd}{q} \Z$ 
is as stated.  
\end{proof}
\smallskip

Now we compute the discriminant group invariant for the stable Klingen.  
The following proposition verifies the value $\pm z \equiv \pm d \bmod w$ in equation~{(\ref{eqcuspidentificationksn})}. 
\begin{proposition}
\label{propsecondzeroproofks}
We have 
$\secondzeroinv(\sigma)=\pm \frac{2m\delta \gggcd T}{G} \bmod 2N$ 
and 
$\frac{w}{2N}\secondzeroinv(\sigma)\bmod w = \pm d \bmod w$. %  
\end{proposition}
\begin{proof}
The discriminant group invariant for $\sigma \in \Sp(4,\Q)$ is 
$\secondzeroinv(\sigma)= \left( \pm \frac{\sigma_1 \wedge \sigma_2}{\beta}, \shat \right) \bmod 2N$ 
where $(\ww,\LamN)_{N}=\beta \Z$.  We have seen in the proof of 
Proposition~{\ref{prop72}} that we may take 
$\beta= \frac{G}{\gggcd}$.  Using the value of $\sigma_1 \wedge \sigma_2$ 
from equation~{(\ref{eqwwtime})}, we have 
an invariant 
\begin{align*}
\secondzeroinv(\sigma)&= \left( \pm \frac{ -m\delta T \shat}{G/\gggcd}, \shat \right) \bmod 2N    
= \pm \frac{2m\delta \gggcd T}{G} \bmod 2N.  
\end{align*}
The congruence class 
$\pm \gggcd T \equiv \pm ( d q+N^3 d_2 u ) \equiv \pm d q \bmod \frac{N}{m(\delta/G)}$ is also invariant.  
Using $N=m\ell\delta$, this last invariant reduces to 
$ \pm d q \bmod \ell G$.  This shows that 
$\pm d  \bmod\frac{\ell G}{q}$ and hence $\pm d \bmod w$ is an invariant of~$\sigma$.  
This invariant is also the reduction of $\frac{w}{2N}\secondzeroinv(\sigma)$ modulo~$w$.  
\end{proof}
\smallskip

We now complete the specification of the 
second double coset in equation~{(\ref{eqcuspidentificationksn})} 
by computing the invariant $ \thirdzeroinv(\sigma)=b\Z$.  The computation is more involved than 
previously and we use two lemmas.  
\begin{lemma}
\label{lemoneend}
We have $\gcd(a, \frac{m}{\ell}) \gggcd T,\, a \gggcd S,\, a \GGgcd \in 
\left( a S +\frac{m}{\ell}  T \right) \Z+ k S \Z+ a \delta T \Z$.  
\end{lemma}
\begin{proof}
We consider a sublattice of $\left( a S +\frac{m}{\ell}  T \right) \Z+ k S \Z+ a \delta T \Z$ given by 
\begin{align*}
\frac{k}{a} \left( a S +\frac{m}{\ell}  T \right) \Z + k S \Z+ a \delta T \Z 
&=\frac{k}{a} \frac{m}{\ell}  T\Z + k S \Z+ a \delta T \Z 
= k S \Z+\gcd\left(\frac{k}{a} \frac{m}{\ell}, a \delta \right) T\Z \\
&= k S \Z+\gcd\left(\frac{k}{a},  \delta \right) \gcd\left(\frac{m}{\ell}, a \right) T\Z,  
\end{align*}
since $k/a$ is coprime to~$a$, and $m/\ell$ is coprime to~$\delta$.  
Thus $\gcd\left(\frac{k}{a},  \delta \right) \gcd\left(\frac{m}{\ell}, a \right) T=\gcd(a, \frac{m}{\ell}) \gggcd T$ is in the original lattice.  Similarly, 
a sublattice of $\left( a S +\frac{m}{\ell}  T \right) \Z+ k S \Z+ a \delta T \Z$ is given by 
\begin{align*}
&\frac{a}{ \gcd(a, \frac{m}{\ell})}\delta \left( a S +\frac{m}{\ell}  T \right) \Z + k S \Z+ a \delta T \Z 
= \frac{a^2 \delta S}{\gcd(a, \frac{m}{\ell})}  \Z + k S \Z+ a \delta T \Z= \\
 &\gcd\left(\frac{a^2 \delta }{\gcd(a, \frac{m}{\ell})}, k\right)  S\Z + a \delta T \Z  
=  \gcd\left(\frac{a \delta }{\gcd(a, \frac{m}{\ell})}, \frac{k}{a}\right) a S\Z + a \delta T \Z 
=  \gcd\left(\delta, \frac{k}{a}\right) a S\Z + a \delta T \Z, 
\end{align*}
since $a$ is coprime to~$k/a$.  
Thus $\gcd\left(\delta, \frac{k}{a}\right) a S = a\gggcd S$ is in the original lattice.  
Combining the first two elements we see that 
$a \GGgcd \Z=a( \gggcd S\Z +\gggcd T\Z) \subseteq 
a \gggcd S\Z +\gcd(a, \frac{m}{\ell}) \gggcd T\Z$ is a sublattice of the original lattice.  
\end{proof}

\begin{lemma}
\label{lemtwoend}
We have 
$\left( a S +\frac{m}{\ell}  T \right) \Z+ a \gggcd S \Z+ 
\gcd(a, \frac{m}{\ell}) \gggcd T\Z+a\GGgcd\Z =\gcd(a, \frac{m}{\ell} q) \Z$.  
\end{lemma}
\begin{proof}
We have 
\begin{align*}
&\left( a S +\frac{m}{\ell}  T \right) \Z+ a \gggcd S \Z+ 
\gcd(a, \frac{m}{\ell}) \gggcd T\Z+a\GGgcd\Z = \\
\frac{1}{\gggcd}&\left(\left( a \gggcd S +\frac{m}{\ell} \gggcd T \right) \Z+ a \gggcd^2 S \Z+ \gggcd\gcd(a, \frac{m}{\ell}) \gggcd T\Z+\gggcd a\GGgcd\Z\right) = \\
\frac{1}{\gggcd}& \gcd\left(a \gggcd \GGgcd, a \gggcd S +\frac{m}{\ell} \gggcd T, a \gggcd^2 S, \gggcd\gcd(a,\frac{m}{\ell}) \gggcd T\right) \Z.  
\end{align*}
Recall $va \equiv 1 \bmod \frac{k}{a}$. 
Notice that $a$ and $\GGgcd \gggcd$ are coprime since $\GGgcd \bmid \gggcd \bmid \frac{k}{a}$ 
and $k$ is squarefree.  We use this to write 
$\gcd(  a \GGgcd \gggcd, x)=\gcd(  a , x)\gcd( \GGgcd \gggcd, x)$ for any $x \in \Z$.   
\begin{align*}
 & \gcd\left(a \gggcd \GGgcd, a \gggcd S +\frac{m}{\ell} \gggcd T, a \gggcd^2 S, \gggcd\gcd(a,\frac{m}{\ell}) \gggcd T\right)   = \\
&\gcd\left(a , a \gggcd S +\frac{m}{\ell} \gggcd T, a \gggcd^2 S, \gggcd\gcd(a,\frac{m}{\ell}) \gggcd T\right)
\gcd\left( \GGgcd \gggcd, a \gggcd S +\frac{m}{\ell} \gggcd T, a \gggcd^2 S, \gggcd\gcd(a,\frac{m}{\ell}) \gggcd T\right) = \\
&\gcd\left(a ,\frac{m}{\ell} \gggcd T,  \gggcd\gcd(a,\frac{m}{\ell}) \gggcd T\right)
\gcd\left( \GGgcd \gggcd,  \gggcd S +v\frac{m}{\ell} \gggcd T, \gggcd^2 S, \gggcd^2 T\right) = \\
&\gcd\left(a ,\gcd\left(\frac{m}{\ell},  \gggcd\gcd(a,\frac{m}{\ell}) \right)\gggcd T\right)
\gcd\left( \GGgcd \gggcd,  \gggcd S +v\frac{m}{\ell} \gggcd T\right), 
\end{align*}
using $\GGgcd \bmid \gggcd S$ and $\GGgcd \bmid \gggcd T$ in the last step.    
Note that $\frac{m}{\ell}$ is coprime to~$\delta$ and $\gggcd \bmid \delta$, 
so that we may simplify 
$\gcd\left(\frac{m}{\ell},  \gggcd\gcd(a,\frac{m}{\ell}) \right)=
\gcd\left(\frac{m}{\ell}, \gcd(a,\frac{m}{\ell}) \right)= \gcd(a,\frac{m}{\ell}) $.  
We have 
\begin{align*}
&\gcd\left(a ,\gcd\left(\frac{m}{\ell},  \gggcd\gcd(a,\frac{m}{\ell}) \right)\gggcd T\right)
\gcd\left( \GGgcd \gggcd,  \gggcd S +v\frac{m}{\ell} \gggcd T\right) = \\
 &\gcd\left(a ,\gcd(a,\frac{m}{\ell})\gggcd T\right)
\gcd\left( \GGgcd \gggcd,  \gggcd S +v\frac{m}{\ell} \gggcd T\right) .  
\end{align*} 
Recall that $a, \GGgcd, \gggcd$ all divide~$N$ and that 
$\gggcd S \equiv d_1 \gggcd u  - d\,  \frac{m}{\ell} qv \bmod N$ and 
$\gggcd T \equiv dq \bmod N$.  Hence, 
\begin{align*}
 &\gcd\left(a ,\gcd(a,\frac{m}{\ell}) \gggcd T\right)
\gcd\left( \GGgcd \gggcd,  \gggcd S +v\frac{m}{\ell} \gggcd T\right) = \\
&\gcd\left(a ,\gcd(a,\frac{m}{\ell}) d q\right) 
\gcd\left( \GGgcd \gggcd,  d_1 \gggcd u  - d\,  \frac{m}{\ell} qv +v\frac{m}{\ell} d q\right)= 
\gcd\left(a ,\gcd(a,\frac{m}{\ell})  q\right) 
\gcd\left( \GGgcd \gggcd,  d_1 \gggcd u  \right), 
\end{align*}
since $d$ is coprime to~$N$.  Also, $d_1$ and $u $ are coprime to~$N$ so that 
\begin{align*}
 & \gcd\left(a ,\gcd(a,\frac{m}{\ell})  q\right) 
\gcd\left( \GGgcd \gggcd,  d_1 \gggcd u  \right)=  
\gcd\left( a, aq, \frac{m}{\ell}  q\right) \gcd\left( \GGgcd \gggcd,   \gggcd  \right)= 
\gcd\left( a, \frac{m}{\ell}  q\right) \gggcd.  
\end{align*}
Putting these together we have our conclusion, 
\begin{align*}
&\left( a S +\frac{m}{\ell}  T \right) \Z+ a \gggcd S \Z+ 
\gcd(a, \frac{m}{\ell}) \gggcd T\Z+a\GGgcd\Z = \\
\frac{1}{\gggcd}& \gcd\left(a \gggcd \GGgcd, a \gggcd S +\frac{m}{\ell} \gggcd T, a \gggcd^2 S, \gggcd\gcd(a,\frac{m}{\ell}) \gggcd T\right) \Z = %\\
\frac{1}{\gggcd} \gcd\left( a, \frac{m}{\ell}  q\right) \gggcd \Z=\gcd\left( a, \frac{m}{\ell}  q\right)\Z.  
\end{align*}
\end{proof}

\begin{proposition}
\label{propthirdzeroproofks}
We have 
$\thirdzeroinv(\sigma)=\frac{\gggcd}{G}\gcd(a, \frac{m}{\ell} q) \Z=\frac{\gggcd}{G}\gcd(a, \frac{m}{w}) \Z$.    
\end{proposition}
\begin{proof}
By definition, we have 
$\thirdzeroinv(\sigma)=(\sigma_1 \wedge \sigma_2, \LamNs)_{N_s}(\sigma_1 \wedge \sigma_2, \LamN)_{N}\inv $.  
We have already seen that $(\sigma_1 \wedge \sigma_2, \LamN)_{N}=\frac{G}{\gggcd} \Z$ in
the proof of Proposition~\ref{prop72}, so we compute 
$(\sigma_1 \wedge \sigma_2, \LamNs)_{N_s}=(\ww, \LamNs)_{N_s}$   
and show it equals 
$\gcd(a, \frac{m}{\ell} q) \Z$.   
Use $a \bmid m^\flat \bmid m$, $a \bmid m^\flat \bmid k$,  and $N =m \ell \delta$ in the third equality below.  
\begin{align*}
(\ww,\LamNs)_{N_s} &= 
\frac{1}{N_s} 
\left(  (aS +\frac{m^2 \delta}{N} T) N_s\Z + NS\Z +2N_s m\delta T\Z +N_s a\delta T\Z +N \delta T \Z\right) \\ 
&= 
(aS +\frac{m^2 \delta}{N} T) \Z + k S\Z +2 m\delta T\Z + a\delta T\Z +k \delta T \Z
= 
(aS +\frac{m}{\ell} T) \Z + k S\Z + a\delta T\Z.   
\end{align*}
We know that $\left( a S +\frac{m}{\ell}  T \right) \Z+ k S \Z+ a \delta T \Z$ 
contains the three elements $\gcd(a, \frac{m}{\ell}) \gggcd T, a \gggcd S$, and $a \GGgcd $ 
by Lemma~\ref{lemoneend}.   
We may thus write, somewhat redundantly, 
\begin{align*}
(aS +\frac{m}{\ell} T) \Z + k S\Z + a\delta T\Z 
&= 
\left( a S +\frac{m}{\ell}  T \right) \Z+ a \gggcd S \Z+ \gcd(a, \frac{m}{\ell}) \gggcd T\Z+a\GGgcd\Z, 
\end{align*}
since $ (a\gggcd) \bmid k$, because $ g \bmid \frac{k}{a}$, 
and since $(\gcd(a, \frac{m}{\ell}) \gggcd) \bmid (a\delta)$, because 
$\gcd(a, \frac{m}{\ell}) \bmid a$ and $ \gggcd \bmid \delta$.  
By Lemma~\ref{lemtwoend}, however, we have 
$\left( a S +\frac{m}{\ell}  T \right) \Z+ a \gggcd S \Z+ 
\gcd(a, \frac{m}{\ell}) \gggcd T\Z+a\GGgcd\Z =\gcd(a, \frac{m}{\ell} q) \Z$.  

Thus we have 
$\thirdzeroinv(\sigma)=(\ww, \LamNs)_{N_s}(\ww, \LamN)_{N}\inv =
(\gcd(a, \frac{m}{\ell} q) \Z)(\frac{G}{\gggcd} \Z)\inv=\frac{\gggcd}{G}\gcd(a, \frac{m}{\ell} q) \Z $ 
as stated.  Employing $w = \frac{\ell \GGgcd}{q}$, we have the variant 
$\gcd(a, \frac{m}{\ell} q)= \gcd(a, \frac{m}{w} \GGgcd) = \gcd(a, \frac{m}{w})$ 
since~$\GGgcd$ is coprime to~$a$. 
\end{proof}
\vskip0.1in

{\it Proof of Theorem~\ref{Thm:Incidence}.\/}  
It follows from Theorem~\ref{Thm:Gammay} that the modular group 
$\K_s(N)_{\Cone(m,a)}$ of the $1$-cusp 
corresponding to the double coset represented 
by~$\Cone(m,a) \in Y\left(\K_s(N) \right)$ 
is the conjugate of   
${\tilde \Gamma}_1(\ell ) \cap \Gamma_0(\ell \gggcd)$ by 
$\begin{bsmallmatrix}\gggcd&t\\ 0&\delta\end{bsmallmatrix}$.  
From the double 
coset decomposition of ${\tilde \Gamma}_1(\ell ) \cap \Gamma_0(\ell \gggcd) \backslash \SL(2,\Z)/ P_1(\Z)$ in
equation~{(\ref{eqsl2zcuspsstable})}, we see that double coset 
representatives~$\rho$ for 
$\K_s(N)_{\Cone(m,a)}\backslash \SL(2,\Q)/ P_1(\Q)$ 
may be enumerated as in Theorem~\ref{Thm:Incidence}.  
The $0$-cusps in the closure of the $1$-cusp for~$\Cone(m,a)$ 
correspond to the double cosets 
$\K_s(N) \Cone(m,a) \iota_1(\rho) P(\Q)$, which, by 
Theorem~\ref{Thm:0cups}, are equal to 
$K_s(N)\, 
			\iota_2\left(\begin{bsmallmatrix}1&b/N\\ 0&1\end{bsmallmatrix} \right)\mathcal{C}_0(wz) 
			\, \SigQ(\Q)$ 
for some $w\bmid f$, $b\bmid (N/w^2)^\flat$, and 
$z \in \Z$ coprime to~$N$.  
By Proposition~\ref{prop72}, 
for $\sigma \in \K_s(N) \Cone(m,a) \iota_1(\rho) P(\Q)$, we have 
$\zeroinv(\sigma)=\frac{\ell \GGgcd}{q} \Z$, and by Proposition~\ref{propzeroinvinvariance} 
we may take $  w=\frac{\ell \GGgcd}{q}$.  
By Proposition~\ref{propsecondzeroproofks}, 
we have 
$\frac{w}{2N}\secondzeroinv(\sigma)\bmod w = \pm d \bmod w$, and by Proposition~\ref{propsecondzeroinvinvariance} 
we may take $  z=d$.  
By Proposition~\ref{propthirdzeroproofks}, 
we have 
$\thirdzeroinv(\sigma)=\frac{\gggcd}{G}\gcd(a, \frac{m}{\ell} q) \Z$, and by Proposition~\ref{propthirdzeroinvinvariance} 
we have $  \thirdzeroinv(\sigma)= b \Z$.   Thus we may take 
$w$, $z$, and ~$b$, as given in Theorem~\ref{Thm:Incidence}. $\qed$
\vskip0.1in

%%%%%%%%%%%%%%%%%%%
%%%%%%%%%%%%%%%%%%%
%%%%%%%%%%%%%%%%%%%
%%%%%%%%%%%%%%%%%%%
\section{A refined global \texorpdfstring{$\Phi$}{} map, applications, and examples}
\label{secrefine}
%%%%%%%%%%%%%%%%%%%
%%%%%%%%%%%%%%%%%%%
%%%%%%%%%%%%%%%%%%%
%%%%%%%%%%%%%%%%%%%
%%%%%%%%%%%%%%%%%%% 

We give refinements, applications, extensions, and examples with somewhat less detailed proofs.  

\begin{definition}
\label{defgammapm}
Define $\KlQpm(\Q)=\{ p\in\KlQ(\Q): \pm p_{44}>0\}$.  
For $\Gamma \subseteq \Sp(4,\Q)$ and $y \in  \Sp(4,\Q)$, define 
$\Gammaypm= \omega\left( y\inv \Gamma y \cap \KlQpm(\Q) \right)$. 
\end{definition}

\begin{lemma}
The set $\KlQp(\Q)$ is a subgroup of~$\KlQ(\Q)$  and the disjoint union 
$\KlQ(\Q)= \KlQp(\Q) \cup \KlQm(\Q)$ is the associated coset decomposition 
with $\KlQm(\Q)=(-I_4)\KlQp(\Q)$.   

The set $\Gammayp$ is a subgroup of~$\Gamma_y$.  
If $-I_4 \in \Gamma$, then $\Gammaym=(-I_2)\Gammayp$ and the union 
$\Gamma_y = \Gammayp \cup \Gammaym$ is disjoint precisely when $-I_2 \not\in \Gammayp$.  
\end{lemma}
\begin{proof}
Left to the reader.  
\end{proof} 

\begin{proposition}
Let $N, m, a \in \N$ with $m \bmid N$ and $a \bmid m^\flat$.  
Set $\ell =\gcd(m, N/m)$, $\delta = N/(m\ell)$, $k=N^\flat$, and $g =\gcd(\delta, k/a)$.  
We have 
\begin{align*}
\left( K(N)_{\Cone(m)}\right)^{+}  
&= \diagonedelta  {\Gamma}_1(\ell)  \diagonedelta\inv, \\
\left( K_s(N)_{\Cone(m,a)}\right)^{+}  
&= \davetheta  
% {\Gamma}_1(\ell \gggcd)\,   
\left( {\Gamma}_1(\ell ) \cap \Gamma_0(\ell \gggcd) \right) 
\davetheta\inv,  
\end{align*}
for any $t=-v \frac{m}{\ell}$ with $v \in \Z$ satisfying $v\arep \equiv 1 \bmod k/\arep$.  
\end{proposition}
\begin{proof}
For $p \in \KlQ(\Q)$, add the constraint $p_{44} >0$ throughout the proofs of 
Theorem~{4.3} in~\cite{PoorYuen2013} and Theorem~{\ref{Thm:Gammay}} here.  
\end{proof} 

\begin{definition}
Let $\muhomo: \KlQ(\Q) \to \Q^{\times}$ be the group homomorphism sending 
$p \in \KlQ(\Q)$ to $p_{44} \in \Q^{\times}$.  
\end{definition}

The point of the subgroups $\Gammayp$ is that they preserve the triviality of the character in the 
global $\Phi_{Y(\Gamma)}$ map.  
For $f \in M_k(\Gamma)$, we define $\Phi(f) \in {\mathcal O}(\UHP_1)$  
by $\Phi(f)(\tau)=\lim_{\lambda \to +\infty} 
f {\begin{psmallmatrix}\tau&0\\ 0&i \lambda\end{psmallmatrix}}$ 
for $\tau \in \UHP_1$.  

\begin{proposition}
\label{proprefine}
Let $k \in \Z_{\ge 0}$. 
Let $\Gamma \subseteq \Sp(4,\Q)$ be a subgroup commensurable with $\Sp(4, \Z)$
and assume $-I_4 \in \Gamma$.  For $y \in  \Sp(4,\Q)$, we have:  
\smallskip

(1) The existence of a map 
$\Phi_y : M_k(\Gamma) \to M_k(\Gammayp)$ defined by $f \mapsto \Phi(f \vert y)$.  

(2) When $-I_2 \in \Gammayp$ we have $\Gammaym=\Gammayp$ and $M_k(\Gammayp)=\{0\}$ 
for odd~$k$.  
When $-I_2 \not\in \Gammayp$, the character $\chi:\Gamma_y \to \{\pm 1\}$,  
taking values $\pm 1$ on $(\pm I_2)\Gammayp$, satisfies  
$M_k(\Gammayp)=M_k(\Gamma_y, \chi^k)$.   

(3) Assume $-I_2 \not\in \Gammayp$.  
For all $g \in \Gamma_y$ and $ p \in y\inv \Gamma y \cap \KlQ(\Q)$ 
such that $\omega(p)=g$, we have $\chi(g)=\muhomo(p)$.  
In particular, we have $ \chi \circ \omega = \muhomo$ on $y\inv \Gamma y \cap \KlQ(\Q)$.  
\end{proposition}
\begin{proof}
Commensurability is preserved by intersection with subgroups and by applying homomorphisms.  
Therefore the group $\muhomo\left( y\inv \Gamma y \cap \KlQ(\Q) \right) \subseteq \Q^{\times}$ 
is commensurable with $\Z^{\times}=\{\pm 1\}$, which is only possible when 
$\muhomo:  y\inv \Gamma y \cap \KlQ(\Q) \to \{\pm 1\}$.  
A calculation shows, compare page~{2464} of~\cite{PoorShurmanYuen2020}, 
that $\Phi(f \vert p)=p_{44}^{-k} \Phi(f) \vert \omega(p)$ for any $ p \in \KlQ(\Q)$ 
and $f \in M_k(G)$ for~$G$ commensurable with~$\Gamma$.  Thus we have 
$\Phi_y(f) \vert \omega(p) = 
\Phi(f \vert y) \vert \omega(p) = 
(+1)^k \Phi(f \vert yp) = \Phi(f \vert y)=\Phi_y(f)$ 
for all $p \in y\inv \Gamma y \cap \KlQp(\Q)$.  
Thus $\Phi_y(f)  \in M_k(\Gammayp)$, which proves~(1).  

For the case $-I_2 \not\in \Gammayp$ of (2), we have 
$M_k(\Gammayp) \subseteq M_k(\Gamma_y, \chi^k)$ because the restriction of~$\chi$ 
to~$\Gammayp$ is the trivial character.  On the other hand, 
given $h \in M_k(\Gammayp)$ and $\gamma \in \Gammaym=(-I_2)\Gammayp$, 
we have 
$h \vert_k \gamma = h \vert_k (-\gamma)(-I_2) =  h \vert_k (-I_2) = (-1)^k h = \chi(\gamma)^k h$, 
so that $ h \in M_k(\Gamma_y, \chi^k)$.  

For (3), take $g \in \Gamma_y$ and $ p \in y\inv \Gamma y \cap \KlQ(\Q)$ 
such that $\omega(p)=g$.  By the definition of~$\Gamma_y$, the set of such~$p$ is nonempty.  
There cannot exist a $q \in y\inv \Gamma y \cap \KlQ(\Q)$ with both $\omega(q)=g$ and 
$\muhomo(q)=-\muhomo(p)$ or else, since $-I_4 \in \Gamma$, we have 
$\omega(-q\inv p)= -I_2$ and $\muhomo(-q\inv p)= 1$, 
contradicting $-I_2 \not\in \Gammayp$.  
Accordingly, there exists a unique $\epsilon_g \in \{\pm 1\}$, determined by~$g$, 
such that $\omega(p)=g$ implies $p \in y\inv \Gamma y \cap \KlQ^{\epsilon_g}(\Q)$.  
Thus, for all $g \in \Gamma_y$ and $ p \in y\inv \Gamma y \cap \KlQ(\Q)$ with $\omega(p)=g$, we have 
$p \in y\inv \Gamma y \cap \KlQ^{\epsilon_g}(\Q)$, $g=\omega(p) \in \Gamma_y^{\epsilon_g}(\Q)$, 
and $\chi(g)= \epsilon_g =\muhomo(p)$.  
\end{proof} 

As in part (2) of Proposition~\ref{proprefine}, 
if $f \in M_k(\Gamma)$ is automorphic with trivial character, 
it may be the case that $\Phi_y(f)  \in M_k(\Gamma_y, \chi^k)$ picks up a nontrivial character~$\chi^k$ 
when the automorphy group of $\Phi_y(f)$ is taken to be $\Gamma_y$ and the weight~$k$ is odd.  
However, by using the refined group~$\Gammayp$ instead, 
we preserve the triviality of the character in the global $\Phi$ map and we no longer need to distinguish 
the cases $-I_2 \in \Gammayp$ and $-I_2 \not\in \Gammayp$.  

\begin{definition}
Define the refined global map $\Phi_{Y(\Gamma)}$, with respect to a set of representatives, $Y(\Gamma)$, 
for the double coset decomposition $\Sp(4,\Z)= \cup_{y \in Y(\Gamma)} \Gamma y\, \KlQ(\Q)$.  
\begin{align*}
\Phi_{Y(\Gamma)}: M_k(\Gamma)
&\to  \oplus_{y \in Y(\Gamma)} \, M_k(\Gammayp) \\
f 
&\mapsto  \left( \Phi_y(f) \right)_{y \in Y(\Gamma)} .  
\end{align*}
\end{definition}

In the case of the paramodular and stable Klingen groups we have 
\begin{align*}
\Phi_{Y(K(N))}: M_k(K(N))
&\to  \oplus_{\substack{m \mid N:\,\,   \ell= \gcd(m,N/m), \\ \, \, N=m \ell \delta}} 
\,\, M_k(\Gamma_1(\ell)) \vert  \diagonedelta\inv \\
\Phi_{Y(K_s(N))}: M_k(K_s(N))
&\to \oplus_{\substack{m \mid N:\,\,   \ell= \gcd(m,N/m), \\ \, \, N=m \ell \delta}} 
\oplus_{\substack{a \mid m^\flat:\,\,   \gggcd= \gcd(\delta,N^\flat/a), \\ \, \, t=-v m/ \ell }} 
\,\, M_k({ \Gamma}_1(\ell ) \cap \Gamma_0(\ell \gggcd)) \vert  \davetheta\inv .  
\end{align*}

Satake found consistency conditions on the general global~$\Phi$ map.  
For each $y \in Y(\Gamma)$, there exist choices of~$Y(\Gamma_y)$ for which 
$\IM\left( \Phi_{Y(\Gamma)}\right)$ is contained in
\begin{align*}
\{ (f_y) \in \oplus_{y \in Y(\Gamma)} \, M_k(\Gammayp) &: 
\forall y_1,y_2 \in Y(\Gamma), \rho_1 \in Y(\Gamma_{y_1}), \rho_2 \in Y(\Gamma_{y_2}), \\
&\text{ if $\Gamma y_1 \iota_1(\rho_1) P(\Q)=\Gamma y_2 \iota_1(\rho_2) P(\Q)$ then 
$\Phi(f_{y_1}\vert \rho_1)=\Phi(f_{y_2}\vert \rho_2)$} \}.  
\end{align*}
The above space is denoted by $M_k\left( \Bd(\Gamma) \right)$ 
and is called the vector space of modular forms on the boundary of the Satake compactification.  
 Satake~\cite{Satake1957-1958} proved that 
$\Phi_{Y(\Gamma)}: M_k(\Gamma)\to  M_k\left( \Bd(\Gamma) \right)$ is onto for even~$k \ge 6$.  
In Lemma~\ref{crislemma} we will prove that~$\Phi_{Y(\Gamma_0'(p))}$ is onto for~$k=4$.  

%Rome
Consider the homomorphism $u: \GL(2,\R)\to \Sp(4,\R)$, 
given by $
u\left( g\right)=\begin{bsmallmatrix}
			g&0\\
			0&g^{*}\\
		\end{bsmallmatrix}
$.  In the following remark, note that 
${\bar {\mathcal P}}(\Q)= u\left(\SL(2,\Q) \right) t\left(M_{2\times 2}^{\rm sym}(\Q) \right) $  
is a subgroup of~$P(\Q)$.    
\begin{remark} 
\label{rk87}
The consistency conditions take the form 
$c_{y_1,\rho_1}\Phi(f_{y_1}\vert \rho_1)=c_{y_2,\rho_2}\Phi(f_{y_2}\vert \rho_2)$ 
for general choices of~$Y(\Gamma_y)$, for some constants~$c_{y,\rho} \in \Q^{\times}$.  
This was overlooked  in equation~{(1)} of~\cite[page 452]{PoorYuen2013}.  
By adjusting the representative in each~$\rho P_1(\Q)$, we may normalize to~$c_{y,\rho}=1$ 
as follows.    
We have $\Gamma y \iota_1(\rho) P(\Q)= \Gamma x P(\Q)$ for some $x \in X(\Gamma)$, 
and we may adjust~$\rho$ to ${\bar \rho}=\rho \delta \in \rho P_1(\Q)$, 
for some $\delta \in P_1(\Q)$, in order to make 
$y \iota_1({\bar \rho}) \in \Gamma x {\bar {\mathcal P}}(\Q)$.  

The issue is that for $p\in P(\Q)$ with $p=u(A)t(S)$, 
for $A \in \GL(2,\R)$ and $S \in M_{2\times 2}^{\rm sym}(\Q)$, 
we have $\Phi^2\left(f \vert p \right)=\det(A)^k \Phi^2\left(f \right)$.  
Therefore, for $y\in Y(\Gamma)$ and $\rho \in X(\Gamma_y)$ with 
$y \iota_1(\rho) = \gamma x p$, for $\gamma \in \Gamma$ and $p\in P(\Q)$, 
we have  
$\Phi(f_y \vert \rho)= \Phi( \Phi(f \vert y) \vert \rho)
= \Phi( \Phi(f \vert y \iota_1(\rho)) )=\Phi^2(f \vert xp)=\det(A)^k\Phi^2(f \vert x)$.  
By requiring that $y \iota_1({ \rho}) \in \Gamma x {\bar {\mathcal P}}(\Q)$, 
i.e., that $\det(A)=1$, we ensure that whenever $\Gamma y_j \iota_1(\rho_j) P(\Q)$, for $j=1,2$,  
are both equal to~$\Gamma x P(\Q)$, we also have that 
$\Phi(f_{y_j}\vert \rho_j)$ are both equal to $\Phi^2(f \vert x)$.  
\end{remark} 

We apply the global $\Phi$ map to show the following result, 
which was forward referenced in~\cite{MR3766220} for the paramodular case.    

\begin{proposition}
\label{daveprop}
Let $N \in \N$.   
If $N=ed$ for $e \bmid 8$ and $d$ an odd squarefree integer, 
then we have  $M_k(K(N))=S_k(K(N))$ and $M_k(K_s(N))=S_k(K_s(N))$
for all odd weights~$k$.   
\end{proposition}
\begin{proof}
Under the given hypotheses we always have $ \ell= \gcd(m,N/m) \in \{1,2\}$ for $m \bmid N$.  
Since $-I_2 \in \Gamma_1(\ell)$ for $\ell \in \{1,2\}$, the spaces $M_k(\Gamma_1(\ell)) $ are trivial 
for odd~$k$, as in item~(2) of~Proposition~\ref{proprefine}.   
Therefore $M_k(K(N))$ is the null space of $\Phi_{Y(K(N))}$.  
The same proof works for the stable Klingen because, under the given restrictions, 
the spaces $M_k \left(\Gamma_1(\ell) \cap \Gamma_0(\ell \gggcd) \right) $ are also trivial.  
\end{proof} 

We thank John F. R. Duncan for discussions about the above result in the paramodular case 
and for directing our attention 
to the following example of a paramodular odd weight noncusp form of the lowest possible level.    
It is simultaneously a stable Klingen odd weight noncusp form of the lowest possible level. 
\smallskip

{\bf Example.\/}   
The vector space $M_3(K(9))$ is one dimensional and $S_3(K(9))$ is trivial, 
so that for~$K(9)$ there is a paramodular form of odd weight that is not a cusp form.    
\vskip0.1in

We show that $\dim M_3(K(9))=1$.  The global $\Phi$ map 
\begin{align*}
\Phi_{Y(K(9))}: M_3(K(9))
&\xhookrightarrow{}   
M_3(\SL(2,\Z)) \vert 
{\begin{bsmallmatrix}1&0\\ 0&3\end{bsmallmatrix}}\inv
\oplus 
\,\, M_3(\Gamma_1(3)) 
\oplus 
M_3(\SL(2,\Z)) 
\end{align*} 
is injective because $S_3(K(9))=\{0\}$, see, for example, \cite[pg. 648, Table 2]{bpy16}.  
The first and third summands of the codomain are trivial.  
In view of the cusp structure of $K(9)$, the image of $\Phi_{\Cone(3)}$ 
must vanish at the~$\Czero(1)$ cusp.  
\begin{figure}
	\begin{tikzpicture}[x=1cm,y=1cm,line width=1pt,line cap=round,line join=round,
		blab/.style={penblue},
		rlab/.style={penred},
		nlab/.style={navy,font=\small}]
		% ---- blue 1-cusp  C_1(3) = Y_1(3) ----
		\draw[penblue] (0,0) -- (10,0);
		% ---- red 1-cusps  C_1(1) and C_1(9), crossing at C_0(1) ----
		\draw[penred] (2.8,1.2) -- (5.2,-1.2);   % C_1(1) --- SL(2,Z)
		\draw[penred] (2.8,-1.2) -- (5.2,1.2);   % C_1(9) --- SL(2,Z)
		% ---- 0-cusps (points) ----
		\fill[navy] (4,0)   circle (3.6pt);
		\fill[navy] (7.5,0) circle (3.6pt);
		% ---- labels ----
		\node[blab,left]  at (-0.15,0) {$C_1(3)$};
		\node[blab,right] at (10.15,0) {$\Gamma_1(3)$};
		\node[rlab] at (2.25,1.5)  {$C_1(1)$};
		\node[rlab] at (5.85,1.5)  {$\mathrm{SL}(2,\mathbb{Z})$};
		\node[rlab] at (2.25,-1.5) {$C_1(9)$};
		\node[rlab] at (5.85,-1.5) {$\mathrm{SL}(2,\mathbb{Z})$};
		\node[nlab] at (3.95,0.8)  {$C_0(1)$};
		\node[nlab] at (7.5,0.42)  {$C_0(3)$};
	\end{tikzpicture}
		\label{K9b}
	\caption{The cusp structure of $\K(9)$.}
\end{figure}
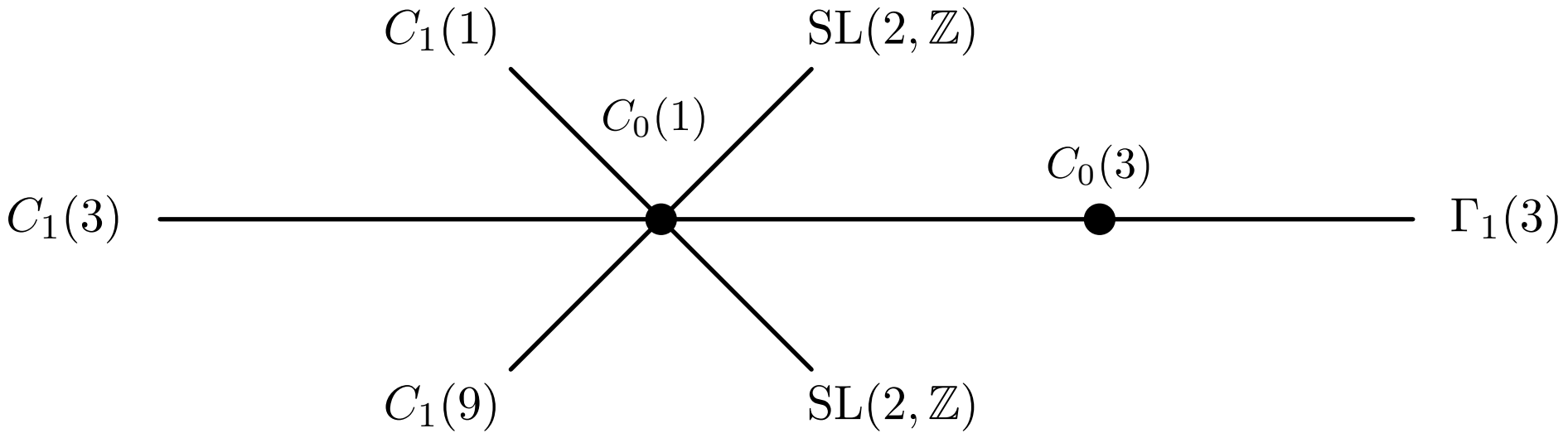
However, $M_3(\Gamma_1(3))$ has two cusps and is spanned by Eisenstein series supported at one cusp 
and vanishing at the other, see~\cite[pp. 87-88]{DiamondShurman2005}.     
From  $S_3(\Gamma_1(3))=\{0\}$ we see that   
$\Phi_{Y(K(9))}$ injects into a one dimensional space,   
and we may conclude $\dim M_3(K(9))=1$ by constructing one nontrivial element.  
We do this in two ways, thereby showing the equality of the constructions as a bonus.    
First, as in \cite[Theorem~{8.3}]{BPE2015} with $a_1=a_2=b_1=b_2=1$, we can take the Gritsenko lift of the theta block 
$\left( \vartheta(\tau,z)^2 \vartheta(\tau,2z)/\eta(\tau)\right)^3 \in J_{3,9}$, 
a third power of a theta quark, and obtain a nontrivial element of $M_3(K(9))$.   
A different construction is given in~\cite{MR3766220} by taking the cube, $X_{1,9}^3$, 
of a lift $X_{1,9}\in M_1(K(9), \omega_3)$ of weight one and character~$\omega_3$ of order three.  
\vskip0.2in

Recall that $\K_s(N)^{+}_{\Cone(m,a)}$ is conjugate to  $\Gamma_1(\ell) \cap \Gamma_0(\ell g)$.
In order to make the codimension formula~{(\ref{codim})}  
and the refined global~$\Phi$ map  ready for use,
we tabulate the data required, compare~\cite[Sections~2~and~3]{DiamondShurman2005}, to compute $\dim M_k\left(\Gamma \right)$  
and $\dim S_k\left(\Gamma \right)$  
for $\Gamma=\Gamma_1(\ell_1) \cap \Gamma_0(\ell_2)$, when $k \ge 2$ and $\ell_1 \bmid \ell_2$.  
We study this more general case even though our main concern is
restricted to  squarefree $g=\ell_2/\ell_1$.  
As usual, let $\psi(\ell)=\ell \prod_{p \mid \ell}\left( 1+\frac{1}{p} \right)$.
\begin{proposition}
	\label{propDS}
	Let $\ell_1, \ell_2 \in \N$ with $\ell_1 \bmid \ell_2$.  
	Let $\Gamma=\Gamma_1(\ell_1) \cap \Gamma_0(\ell_2)$ so that 
	$\tGamma=\langle\Gamma, -I_2 \rangle=\tGamma_1(\ell_1) \cap \Gamma_0(\ell_2)$.  
	Let $d(\Gamma)=[\SL(2,\Z):\tGamma]$ be the degree,
	$\epsilon_{\infty}(\Gamma)= \vert \tGamma \backslash \SL(2,\Z)/P_1(\Z) \vert$  the number of cusps,  and~$\epsilon_{\infty}^{\text{\rm irr}}(\Gamma)$ the number of cusps
	irregular with respect to~$\Gamma$.  
	Let $\epsilon_2(\Gamma)$,  and $\epsilon_3(\Gamma)$,  be the number of elliptic points of
	order two, and three, on~$\tGamma\backslash \UHP_1$, respectively.  
	We have
	\begin{alignat*}2
		\epsilon_{\infty}(\Gamma) &=
		\sum_{q \mid \ell_2} \phi\left( \gcd(q, \ell_2/q) \right) \phi'\left(\gcd\left(\ell_1, \lcm(q, \ell_2/q)\right) \right),  &
		d(\Gamma)&=  \phi'(\ell_1) \psi(\ell_2),
		\\
		\epsilon_{\infty}^{\text{\rm irr}}(\Gamma) &=
		1\text{\rm\  if $\ell_1=4$ and~$ \ell_2/4$ is odd, and $0$ otherwise,} & & \\
		\epsilon_{2}(\Gamma) &= \epsilon_{2}(\Gamma_0(\ell_2)) \text{\rm\  if $\ell_1 \bmid 2$, and $0$ otherwise,} \quad &
		\epsilon_{3}(\Gamma) &= \epsilon_{3}(\Gamma_0(\ell_2)) \text{\rm\  if $\ell_1 \bmid 3$, and $0$ otherwise.}
	\end{alignat*}
\end{proposition}

\begin{remark}
 Note that ~$\Gamma$ and~$\tGamma$  have the same cusps, and elliptic points of order two and three. Regularity
is not an intrinsic property of a cusp, but a relation between the cusp and the specific group~$\Gamma$. 
\end{remark}

\begin{proof}
	The number of cusps~$\epsilon_{\infty}(\Gamma)$ follows from Lemma~\ref{lemcorrection},  
	and the degree~$d(\Gamma)$ is a simpler result.  
	An elliptic point of order~$2$ requires an element in~$\tGamma$ of trace~$0$,
	and since the element is in $\tGamma_1(\ell_1)$, 
we have $0 \equiv \pm 2 \bmod \ell_1$, which implies~$\ell_1 \bmid 2$.  
	For order~$3$, an element in~$\tGamma$ of trace~$\pm 1$ is required,
	and $\pm 1 \equiv \pm 2 \bmod \ell_1$ implies~$\ell_1 \bmid 3$.  
	For $\ell_1 \in \{1,2,3\}$, however, we have $\tGamma=\Gamma_0(\ell_2)$ and the
	results on elliptic points follow.  

	By definition, a cusp~$s$ of width~$h$ is irregular with respect to~$\Gamma$  
	when $\sigma\inv \Gamma_s \sigma=\langle \begin{bsmallmatrix}-1 &h\\ 0&-1 \end{bsmallmatrix}\rangle$,
	for $\Gamma_s=\{ \gamma \in \Gamma: \gamma s =s\}$ and any $\sigma \in \SL(2,\Z)$
	with $\sigma \infty =s$.  

	When a cusp~$s$ is  irregular with respect to~$\Gamma$ there is
	an element in $\Gamma_s$ of trace~$-2$.  
	The congruence $-2 \equiv  2 \bmod \ell_1$ implies~$\ell_1 \bmid 4$.  
	For $\ell_1 \in \{1,2\}$, we have $\Gamma=\Gamma_0(\ell_2)$ so that
	$\epsilon_{\infty}^{\text{\rm irr}}(\Gamma)=0$.
	For $\ell_1=4$, the width of the cusp~$u/q$ in
	$\SL(2,\Z) = \cup_{q,u} \tGamma
	\begin{bsmallmatrix}u &*\\ q&* \end{bsmallmatrix}P_1(\Z)$ is
	$h=\vert \tGamma_{u/q}/\{\pm I\} \vert = \frac1q \lcm(q,\ell_2/q)$,
	compare the proof of Lemma~\ref{lemcorrection}.  
	The condition for~$u/q$ to be irregular with respect to~$\Gamma$ is
	$$
	\begin{bsmallmatrix}u &x\\ q&y \end{bsmallmatrix}\inv
	\Gamma_{u/q}
	\begin{bsmallmatrix}u &x\\ q&y \end{bsmallmatrix}  =
	\langle \begin{bsmallmatrix}-1 &h\\ 0&-1 \end{bsmallmatrix}\rangle,
	\text{ or, }
	\begin{bsmallmatrix}u &x\\ q&y \end{bsmallmatrix}
	\begin{bsmallmatrix}-1 &h\\ 0&-1 \end{bsmallmatrix}
	\begin{bsmallmatrix} y &-x\\ -q& u \end{bsmallmatrix}
	=-I + h
	\begin{bsmallmatrix} u q &u^2\\ -q^2& qu \end{bsmallmatrix}
	\in \Gamma.  
	$$
	The value of~$h$ makes $h q^2 \equiv 0 \bmod \ell_2$, hence the
	condition holds precisely when $-1-h u q \equiv  1 \bmod 4$,
	or $-h u q \equiv  2 \bmod 4$.  
	This implies that $q=2$ and $u$ is odd.  
	Hence the condition is $h u  \equiv  1 \bmod 2$, equivalently,
	$\lcm(1,\frac14 \ell_2) u  \equiv  1 \bmod 2$, which holds if and only if
	$\frac14 \ell_2$ is odd.  
\end{proof}
\smallskip

We may check our codimension formula~{(\ref{codim})}  in a few cases because the full rings 
$\oplus_{k=0}^{\infty} S_k(K_s(N)) \subseteq \oplus_{k=0}^{\infty} M_k(K_s(N)) $ are known for $N=1,2,3,4$.  
Let $\Codim(\Gamma)= \sum_{k=0}^{\infty} \dim 
\left( M_k(\Gamma)/S_k(\Gamma) \right) t^k$.  
For $N=2,3$, we have, if we use Ibukiyama~\cite[pp. 33-34]{MR3778391} and employ subtraction, 
\begin{align*}
\Codim(K_s(2))
&=  
\frac{1+t^4+t^6+t^8+t^{12}}{(1-t^4)(1-t^6)}; \qquad 
\Codim(K_s(3))
=  
\frac{1+t^4+2t^6+t^8+t^{12}}{(1-t^4)(1-t^6)}.
\end{align*} 
To check 
$\Coeff\left(\Codim(K_s(2)), t^k  \right) = 
\vert X\left( K_s(2)  \right)\vert +2 \dim S_k(\SL(2,\Z)) + \dim S_k(\Gamma_0(2))$ 
for even $k \ge 4$, one uses $\dim  S_k(\Gamma_0(2)) = \floor(k/4)-1$ for even integers~$k \ge 4$.  
One may similarly use $\dim  S_k(\Gamma_0(3)) = \floor(k/3)-1$, for even $k \ge 4$, to verify 
$\Coeff\left(\Codim(K_s(3)), t^k  \right) = 
\vert X\left( K_s(3)  \right) \vert +2 \dim S_k(\SL(2,\Z)) + \dim S_k(\Gamma_0(3))$ 
for even $k \ge 4$.  
The case $N=1$ is well known and the case~$N=4$ was checked in~\cite{RoySchmidtYi2023}.  
In all these cases Satake's bound remains valid for $k=4$.  
\vskip0.2in

We give new results about the generating series for $K_s(5)=\Gamma_0'(5)$.  
By~\cite{HashimotoIbukiyama1985} and~\cite{Ibukiyama2007}, the dimension 
$\dim S_k \left( \Gamma_0'(5) \right)$ is known for~$ k \ge 3$.  
From this we easily deduce that $ S_k \left( \Gamma_0'(5) \right)=\{0\}$ for $k \le 2$ since it holds for~$k=4$.  
We may hence report the entire generating function~$S(t)$ for the space of cusp forms.  
[Note that the twenty-first quantity in Theorem~{3.3} of~\cite{HashimotoIbukiyama1985},  
$t\left( {\hat{\hat\delta}}_3,k \right) +t\left( {\hat{\hat\delta}}_4,k \right) =
\left(3-\left( \frac{-1}{p}\right) \right)/2^4$,
should be multiplied by~$(-1)^k$ on the right hand side, see~\cite[pg. 34]{MR3778391}.]  
\begin{align*}
S(t)&= 
\sum_{k=0}^{\infty} \dim S_k \left( \Gamma_0'(5) \right) t^k =
\dfrac{s_{30}(t)}{(1-t^4)(1-t^5)(1-t^6)(1-t^{12})} \\ 
&= t^5 +2 t^6 +2 t^7 + 6 t^8 +6 t^9 +15 t^{10}+13 t^{11} + 27 t^{12} +20 t^{13} +42 t^{14} +37 t^{15} +68 t^{16}\\
&\hskip0.324in +55 t^{17} +96 t^{18} +80 t^{19} +134 t^{20} +113 t^{21} +181 t^{22} +156 t^{23}+239 t^{24}+\cdots    \\
s_{30}(t)&= 
t^5 +2 t^6 +2 t^7 +6 t^8 +5 t^9 +12 t^{10} +8 t^{11} +17 t^{12} +6 t^{13} +16 t^{14} +6 t^{15} 
+18 t^{16}\\
&\hskip0.324in+4 t^{17}   
+19 t^{18}+6 t^{19}+14 t^{20} + t^{21}+8 t^{22}+ 5 t^{24} -2 t^{25}+2 t^{26} - t^{29} + t^{30}.
\end{align*}

\begin{proposition}
\label{proplast}
The generating function for $K_s(5)=\Gamma_0'(5)$ is: 
\begin{align*}
&\sum_{k=0 \,}^{\infty} \dim M_k \left( \Gamma_0'(5) \right) t^k =
\dfrac{m_{30}(t)}{(1-t^4)(1-t^6)(1-t^{10})(1-t^{12})}  \\ 
&= 1+ 3 t^4 +t^5+5 t^6 +2t^7+11 t^8 +6t^9+20 t^{10} +13t^{11}+36 t^{12}+20t^{13} +49 t^{14}+37t^{15}\\ 
&\hskip0.28in +79 t^{16} +55t^{17}+107 t^{18}+80t^{19} +147 t^{20}  
+113t^{21} +194 t^{22}+156t^{23}+\cdots \\
m_{30}(t)&=
1 + 2 t^4 
 +4t^{6} +2t^{7}+8 t^{8} +3t^{9}+12 t^{10}+6t^{11} +17 t^{12} +4t^{13}+16 t^{14}+6t^{15} +16 t^{16}\\
&\hskip0.28in+4t^{17} +17 t^{18}+6t^{19} +12 t^{20}  
+3t^{21}+8 t^{22}+2t^{23}+4t^{24}+2t^{26}+t^{30}.        
\end{align*}
\end{proposition}
\begin{proof}
Since Satake's codimension formula addresses only even~$k \ge 6$, 
we must additionally study $M_k \left( \Gamma_0'(5) \right)$ for $ k\in \{2,4\}$.  
However, in a lemma following this proof, we will show that 
Satake's codimension formula still holds in the case of weight~$k=4$ 
and $\Gamma_0'(p)$ for 
any prime~$p$, not just $p=5$.  
The global $\Phi$ map is given by 
\begin{align*}
\Phi_{Y(\Gamma_0'(5))}: M_k(\Gamma_0'(5))
&\to
M_k(\SL(2,\Z)) 
\,\, M_k(\Gamma_0(5)) \vert 
{\begin{bsmallmatrix}5&-1\\ 0&5\end{bsmallmatrix}}\inv
\oplus 
M_k(\SL(2,\Z)).  
\end{align*} 
For $k=2$ this map injects because $ S_2 \left( \Gamma_0'(5) \right)=\{0\}$. 
The first and last summands vanish and the $\Phi_{\Cone(1,1)}$ images in the 
middle summand vanish at both cusps.  
We conclude that $ M_2 \left( \Gamma_0'(5) \right)=\{0\}$ from the map 
$\Phi_{\Cone(1,1)}: M_2(\Gamma_0'(5)) \xhookrightarrow{}  
S_2(\Gamma_0(5)) \vert 
{\begin{bsmallmatrix}5&-1\\ 0&5\end{bsmallmatrix}}\inv = \{0\}$.  

For $k=4$, Satake's codimension formula, 
$\dim M_4 \left(\Gamma_0'(5)\right) -\dim S_4 \left(\Gamma_0'(5)\right)=   
\vert X\left( K_s(5)  \right) \vert +2 \dim S_4(\SL(2,\Z)) + \dim S_4(\Gamma_0(5))$ still 
holds by the lemma to follow.  
Since $ S_4 \left( \Gamma_0'(5) \right)=\{0\}$,   we have 
$\dim M_4 \left(\Gamma_0'(5)\right) =2+0+1=3$.     
Using $\dim S_k(\Gamma_0(5))=2 \floor(k/4)-1$ for even $k \ge 4$, 
the generating function for these codimensions is  
$$
\dfrac{1+2t^4+2t^6+2t^8+t^{12}}{(1-t^4)(1-t^6)}
=1+3 t^4 +3 t^6 +5 t^8 +5 t^{10} +9 t^{12}+7 t^{14}+11 t^{16}+\cdots, 
$$
and if we add this to~$S(t)$, since every Siegel modular form of odd weight 
for $\Gamma_0'(p)$ is a cusp form by Proposition~\ref{daveprop}, we obtain the stated result.  
\end{proof}

For squarefree levels~$N$, 
by showing there are enough theta series, 
B{\"o}cherer and Ibukiyama~\cite{BochererIbukiyama2012} 
proved that the global~$\Phi$ map surjects from 
$M_4\left(\Gamma_0^{(2)}(N)\right)$ to the modular forms on the 
boundary of the Satake compactification.  
We use their ideas to prove the same result in the simpler 
but different case of~$\Gamma_0'(p)$.  
The powerful fact we use is B{\"o}cherer's solution~\cite{MR2208209} to the genus version of the basis problem 
for~$\Gamma_0^{(2)}(N)$, for squarefree~$N$.  
We use the notation  
$$
\UU=u\left( \begin{bsmallmatrix}
			0&1\\
			-1&0\\
		\end{bsmallmatrix}\right)= 
\begin{bsmallmatrix}
			0&1&0&0\\
			-1&0&0&0\\
			0&0&0&1\\
			0&0&-1&0
		\end{bsmallmatrix};\qquad 
\Eone=\iota_2\left( \begin{bsmallmatrix}
			0&1\\
			-1&0\\
		\end{bsmallmatrix} \right)
= 
\begin{bsmallmatrix}
			1&0&0&0\\
			0&0&0&1\\
			0&0&1&0\\
			0&-1&0 &0
		\end{bsmallmatrix}.  
$$

\begin{lemma}
\label{crislemma}
Let~$p$ be a prime.  
Set $M_k\left( \Bd(\Gamma_0'(p)) \right) =
\{(f_1,f_2,f_3) \in 
M_k(\SL(2,\Z)) 
\oplus 
\,\, M_k(\Gamma_0(p)) 
\oplus 
M_k(\SL(2,\Z)): \Phi(f_1)=\Phi(f_2) \text{ and }\Phi(f_2\vert J)=\Phi(f_3)\}$.  
The global Satake operator 
\begin{align*}
\Phi_{[I,\UU,\Eone]}: M_k(\Gamma_0'(p)) 
&\to    
M_k\left( \Bd(\Gamma_0'(p)) \right) \\
f &\mapsto 
\left( \Phi(f \vert I), \Phi(f \vert \UU), \Phi(f \vert \Eone) \right)
\end{align*} 
is surjective for even~$k \ge 4$.  
\end{lemma}

\begin{proof}
	For even $k \ge 6$ the result is due to Satake~\cite{Satake1957-1958}.  
In the proof below we do not restrict to $k=4$ until it is  necessary.
	The number of $1$-cusps for $\Gamma_0'(p) = \K_s(p)$ is $\tau(p^2)=3$, represented by
	$\Cone(1,1)$, $\Cone(p,1)$ and $\Cone(p,p)$.  The number of $0$-cusps is $\tau(p)=2$,
	represented by $\Czero(1,1)$ and $\Czero(1,p)$.  We may choose any convenient
	representatives for the double cosets $\K_s(p)\,\Cone(m,a)\,\KlQ(\Q)$, and
	the invariants $\oneinv$ and $\oneinvs$ show that, in general, 
the representatives~$I,\UU,\Eone$ are in the double cosets represented by 
$\Cone(N,1)$, $\Cone(1,1)$, $\Cone(N,N^\flat)$, which are 
$\Cone(p,1)$, $\Cone(1,1)$, $\Cone(p,p)$, for~$N=p$.  
	These representatives are signed permutation matrices, and their refined modular groups follow at
	once from Definition~\ref{defgammapm}, 

	\begin{equation}
		\label{refined-modular-groups}
		\Gamma_0'(p)^+_I = \SL(2,\Z), \qquad
		\Gamma_0'(p)^+_{\UU} = \Gamma_0(p), \qquad
		\Gamma_0'(p)^+_{\Eone} = \SL(2,\Z).
	\end{equation}
	The $1$-cusp represented by $I_4$ has a single $0$-cusp, represented by
	$I_2$, with
	\[
I_4	\iota_1(I_2) =I_4\in \Gamma_0'(p)\,\Czero(1,1)\,\SigQ(\Q).
	\]
	The $1$-cusp represented by $\UU$ has two $0$-cusps, represented by
	$I_2$ and $J$, with
	\[
\UU	\iota_1(I_2)=\UU \in \Gamma_0'(p)\,\Czero(1,1)\,\SigQ(\Q)
	\quad\text{and}\quad
\UU	\iota_1(J)=\Eone\UU  \in \Gamma_0'(p)\,\Czero(1,p)\,\SigQ(\Q).
	\]
	The $1$-cusp represented by $\Eone$ has a single $0$-cusp, represented by
	$I_2$, with
	\[
\Eone \iota_1(I_2)=\Eone \in \Gamma_0'(p)\,\Czero(1,p)\,\SigQ(\Q).
	\]
	The incidence of the two zero-cusps and these three one-cusps is displayed in Figure~\ref{figKsp}, and is
	verified by evaluating  
the third zero-cusp invariant $\thirdzeroinv$ of Definition~\ref{defthirdzeroinv} on 
$I_4  $, $\UU  $, $\Eone\UU	  $, and $\Eone$. 
The condition in Remark~\ref{rk87} is met if we take 
$X\left( \Gamma_0'(p)  \right)=\{I_4,\Eone\}$ and note 
$\UU \in {\bar {\mathcal P}}(\Q)$.  
This shows that $\Phi_{[I,\UU,\Eone]}$ indeed maps to 
$M_k\left( \Bd(\Gamma_0'(p)) \right)$.  
Note that, in Figure~\ref{figKsp}, the one-cusps are labelled by $\Cone(1,1)$, $\Cone(p,1)$, $\Cone(p,p)$, but the
		modular groups attached to them are the refined modular groups as computed  in \eqref{refined-modular-groups} from the 
		representatives $\UU$, $I$ and $\Eone$; 
in the diagrams, the labeled groups represent the $\SL(2,\Q)$-conjugacy classes 
of the refined modular groups, which are double coset invariants.

	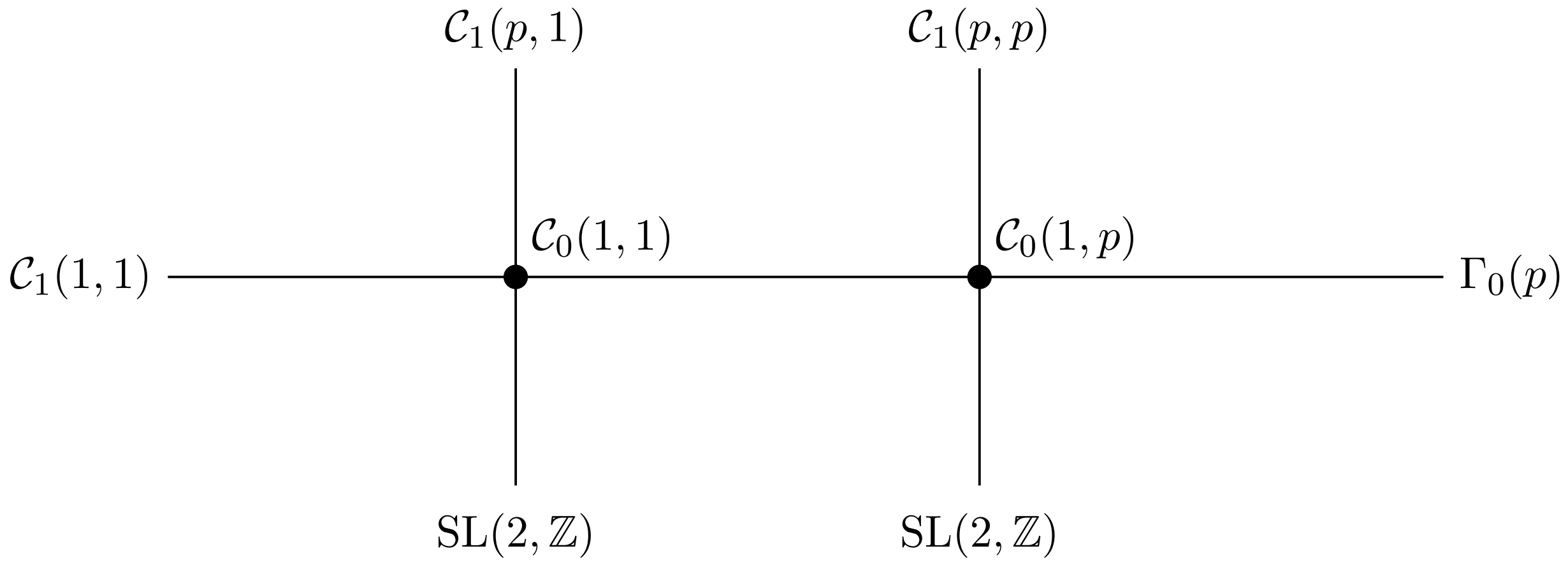
\begin{figure}[ht]
		\centering
		\resizebox{\textwidth}{!}{%
			\begin{tikzpicture}[>=stealth, line width=0.6pt]
				% --- the three one-cusps drawn as lines ---
				\draw (0,0) -- (11,0);            % horizontal one-cusp  C_1(1,1)
				\draw (3,-1.8) -- (3,1.8);        % vertical one-cusp     C_1(p,1)
				\draw (7,-1.8) -- (7,1.8);        % vertical one-cusp     C_1(p,p)
				% --- the two zero-cusps at the crossings ---
				\fill (3,0) circle (3pt);
				\fill (7,0) circle (3pt);
				% --- labels of the one-cusps ---
				\node[left]  at (0,0)    {$\Cone(1,1)$};
				\node[above] at (3,1.8)  {$\Cone(p,1)$};
				\node[above] at (7,1.8)  {$\Cone(p,p)$};
				% --- labels of the zero-cusps ---
				\node[above right] at (3,0) {$\Czero(1,1)$};
				\node[above right] at (7,0) {$\Czero(1,p)$};
				% --- modular groups at the ends of each one-cusp ---
				\node[right] at (11,0)   {$\Gamma_0(p)$};
				\node[below] at (3,-1.9) {$\SL(2,\Z)$};
				\node[below] at (7,-1.9) {$\SL(2,\Z)$};
			\end{tikzpicture}
		}
		\caption{$\K_s(p)=\Gamma_0'(p)$ for prime~$p$: the three one-cusps  
			$\Cone(1,1)$, $\Cone(p,1)$, $\Cone(p,p)$ and their crossings at the two zero-cusps
			$\Czero(1,1)$, $\Czero(1,p)$.}
		\label{figKsp}
	\end{figure}

	Our plan is to generate modular forms in $M_k(\Gamma_0'(p))$ by tracing theta
	series over from $M_k(\Gamma_0^{(2)}(p))$.  Note that $B(p)=\Gamma_0'(p)\cap \Gamma_0^{(2)}(p)$.  From the index $p+1$ coset decomposition of $B(p)$ in $\Gamma_0'(p)$
	\[
\Gamma_0'(p)\;=\; B(p)I_4\, \cup \bigcup_{j \bmod p} B(p)\iota_1{\begin{psmallmatrix}0&-1\\ 1&j\end{psmallmatrix}},\]
	one obtains the trace map
	\begin{align*}
	\operatorname{Tr} : M_k(\Gamma_0^{(2)}(p)) &\to M_k(\Gamma_0'(p)) \\
		\theta
		&\mapsto 	\theta+  \sum_{j \bmod p } \theta\vert{\iota_1{\begin{psmallmatrix}0&-1\\ 1&j\end{psmallmatrix}}}.
	\end{align*}
	
	In order to prove the surjectivity of
	\(
	\Phi_{[I,\UU,\Eone]},
	\)
	it suffices to prove the surjectivity of
	\(
	\Phi_{[I,\UU,\Eone]}\circ\operatorname{Tr}.
	\)
By composing this trace with the global $\Phi_{[I,\UU,\Eone]}$
	map we obtain
	\[
	\Phi_{[I,\UU,\Eone]}\circ\operatorname{Tr} :
	M_k(\Gamma_0^{(2)}(p)) \to M_k(\Bd(\Gamma_0'(p))), \qquad
	\theta \mapsto \big( \Phi(\operatorname{Tr}(	\theta)\vert I),\
	\Phi(\operatorname{Tr}(	\theta)\vert \UU),\
	\Phi(\operatorname{Tr}(	\theta)\vert \Eone) \big).
	\]

Using the identity
$\Phi(f\vert q)=q_{44}^{-k}\,\Phi(f)\vert_k\omega(q)$ for $q\in\KlQ(\R)$ from  \cite[Equation (8.1)]{PoorShurmanYuen2020}, the three components become
\begin{align}
	\label{eqphitrI}
	\Phi\big(\operatorname{Tr}(\theta)\vert I\big)   &= \operatorname{tr}_{\SL(2,\Z)}^{\Gamma_0(p)}\!\big(\Phi(\theta)\big),\\
	\label{eqphitrU}
	\Phi\big(\operatorname{Tr}(\theta)\vert \UU\big)   &= \Phi(\theta)+p^{1-k/2}\,\Phi\big(\theta\vert F_p^{(2)}\big)\big\vert F_p^{(1)},\\
	\label{eqphitrE}
	\Phi\big(\operatorname{Tr}(\theta)\vert \Eone\big)&= (-1)^k p^{-k/2}\,\operatorname{tr}_{\SL(2,\Z)}^{\Gamma_0(p)}\!\Big(\Phi\big(\theta\vert F_p^{(2)}\big)\big\vert F_p^{(1)}\Big),
\end{align}
where $F_N^{(n)}=\tfrac1{\sqrt N}\!\left[\begin{smallmatrix}0&I_n\\-N I_n&0\end{smallmatrix}\right]\in\Sp(2n,\R)^{\text{\rm pr}}=\{\sigma \in \Sp(2n,\R): \exists \lambda \in \R^{+}: \lambda \sigma \in M_{4\times 4}(\Q)\}$ 
is the Fricke involution (so $(F_p^{(n)})^2=-I_{2n}$ and $F_1^{(n)}=J$), and the second trace map
$\operatorname{tr}_{\SL(2,\Z)}^{\Gamma_0(p)}\colon M_k(\Gamma_0(p))\to M_k(\SL(2,\Z))$ is defined by
$g\mapsto g+\sum_{j\bmod p}g\vert_k\!\left(\begin{smallmatrix}0&-1\\1&j\end{smallmatrix}\right)$ using an index $p+1$ coset decomposition of $\Gamma_0(p)$ in $\SL(2,\Z)$.
The three identities \eqref{eqphitrI}~-~\eqref{eqphitrE} rest on the following 
matrix facts for 
$\zeta,\eta_j,\xi_j\in \KlQ(\R)^{\mathrm{pr}}
=\KlQ(\R) \cap \Sp(2n,\R)^{\text{\rm pr}}$: 
\begin{align*}
	\UU\in  \Gamma_0^{(2)}(p) \quad&\text{ \rm and }\quad 	\iota_1\!\left(\begin{smallmatrix}0&-1\\1&j\end{smallmatrix}\right)\UU=\UU F_p^{(2)}\xi_j,\quad
	\xi_j=\tfrac1{\sqrt p}\!\left(\begin{smallmatrix}0&0&-1&0\\0&-1&0&-j\\p&0&0&0\\0&0&0&-p\end{smallmatrix}\right),\\
	\Eone=F_p^{(2)}\zeta,\quad
	\zeta&=\tfrac1{\sqrt p}\!\left(\begin{smallmatrix}0&0&-1&0\\0&1&0&0\\p&0&0&0\\0&0&0&p\end{smallmatrix}\right),\quad \quad
	\iota_1\!\left(\begin{smallmatrix}0&-1\\1&j\end{smallmatrix}\right)\Eone=F_p^{(2)}\eta_j,\quad 
	\eta_j=\tfrac1{\sqrt p}\!\left(\begin{smallmatrix}-1&0&-j&0\\0&1&0&0\\0&0&-p&0\\0&0&0&p\end{smallmatrix}\right).
\end{align*}

	Now we look at theta series and the Fricke action on them. Let
	\( P_m(\R) \) be the positive-definite $m\times m$ symmetric real matrices,
	and $e(z) = e^{2\pi i z}$, $z \in \C$.  For $n \in \N$, $Q \in P_m(\R)$ and
	$\Omega \in \UHP_n$ define
	\[
	\theta^{(n)}(Q)(\Omega) = \sum_{\xi \in M_{m\times n}(\Z)}
	e\!\left( \tfrac12 \trace\big( \xi' Q \xi\, \Omega \big) \right).
	\]
	The function  
	\(
	\theta^{(n)}(Q) : \UHP_n \to \C
	\)
	defined by $\Omega\mapsto 	\theta^{(n)}(Q)(\Omega)$ is called the \emph{theta series} of $Q$.

	For $m$ divisible by~$4$ and even positive-definite $Q\in P_m(\Z)$ with square determinant and $NQ^{*}$ even integral, the degree~$n$
theta series satisfies, see Theorem~{2.2.2} of~\cite{MR884891}, 
	\[
	\theta^{(n)}(Q) \in M_{k}\big( \Gamma_0^{(n)}(N) \big), \quad k=\tfrac m2.
	\]
	The Siegel operator lowers the degree, $\Phi\big(\theta^{(n)}(Q)\big)=\theta^{(n-1)}(Q)$, with
	$\theta^{(0)}(Q)=1$.  For $\ell \in \N$, the Fricke involution $F_{\ell}^{(n)}$ acts on theta series
	$\theta^{(n)}(Q)$ according to the following rule:
	\begin{equation}
		\label{glodenrule}
	\theta^{(n)}(Q)\big\vert F_{\ell}^{(n)}
= {i^{nk}}{\ell}^{\frac{nm}2}\, \det(Q)^{-n/2}\, 
\theta^{(n)}\big(\ell Q^{*} \big), \quad k=\tfrac m2,
	\end{equation}
	with the elementary identity
	$\theta^{(n)}(\ell Q)(\Omega)=\theta^{(n)}(Q)(\ell \Omega)$. 
\smallskip
	
Now we restrict to the case weight $k=4$, i.e., $m=8$. 
 Let $Q$ be even positive definite of rank~$8$ with $pQ^{*}=pQ^{-1}$ even integral
and $\det Q=p^{2t}$, for $t\in\{0,1,2,3,4\}$.   We claim
\begin{equation}
\label{eq:globalphiTr}
	\Phi_{[I,\UU,\Eone]}\big(\operatorname{Tr}(\theta^{(2)}(Q))\big)	= (f_1,f_2,f_3)
	=\Big((1+p^{1-t})\,E_4,\ \ (1+p^{1-t})\,\theta^{(1)}(Q),\ \ p^{-t}(1+p^{1-t})\,E_4\Big).
\end{equation}
	where
	\(
	E_4(\tau) = 1 + 240 \sum_{n \ge 1} \sigma_3(n)\, q^n \in M_4(\SL(2,\Z))
	\)
	is the elliptic Eisenstein series of weight~$4$.  
	It suffices to compute the middle entry, because
	$M_4(\SL(2,\Z))=\C\,E_4$, $\Phi(E_4)=1$, and the compatibilities of $M_4(\Bd(\Gamma_0'(p)))$ then determine 
	$f_1,f_3\in\C\,E_4$ from $\Phi(f_1)=\Phi(f_2)$ and $\Phi(f_3)=\Phi(f_2\vert J)$. 
	
Applying~\eqref{eqphitrU}
with $\Phi(\theta^{(2)}(Q))=\theta^{(1)}(Q)$ and~\eqref{glodenrule} twice,
$$
\theta^{(2)}(Q)\big\vert F_p^{(2)}=i^{8}\,p^{4}\det(Q)^{-1}\,\theta^{(2)}(pQ^{*}),\qquad
\Phi\big(\theta^{(2)}(Q)\vert F_p^{(2)}\big)=p^{4}\det(Q)^{-1}\,\theta^{(1)}(pQ^{*}),
$$
and, since $(pQ^{*})^{*}=p^{-1}Q$ so that $p\,(pQ^{*})^{*}=Q$ and $\det(pQ^{*})=p^{8-2t}$,
$$
\theta^{(1)}(pQ^{*})\big\vert F_p^{(1)}=i^{4}\,p^{2}\,(p^{8-2t})^{-1/2}\,\theta^{(1)}(Q)=p^{\,t-2}\,\theta^{(1)}(Q).
$$
Multiplying and inserting the prefactor $p^{1-k/2}=p^{-1}$ from~\eqref{eqphitrU},
$$
\Phi\big(\operatorname{Tr}(\theta^{(2)}(Q))\vert \UU\big)
=\theta^{(1)}(Q)+p^{-1}\cdot p^{4}\det(Q)^{-1}\cdot p^{\,t-2}\,\theta^{(1)}(Q)
=\big(1+p^{\,1-t}\big)\,\theta^{(1)}(Q),
$$
using $\det(Q)^{-1}=p^{-2t}$; this is the middle entry of~\eqref{eq:globalphiTr}.  For the outer entries,
$\Phi(f_2)=(1+p^{1-t})\Phi(\theta^{(1)}(Q))=(1+p^{1-t})\theta^{(0)}(Q)=(1+p^{1-t})$, whence $f_1=(1+p^{1-t})E_4$;
and $\theta^{(1)}(Q)\vert J=i^{4}\det(Q)^{-1/2}\theta^{(1)}(Q^{*})$ gives
$\Phi(f_2\vert J)=(1+p^{1-t})p^{-t}$, whence $f_3=p^{-t}(1+p^{1-t})E_4$.

	Since the two $\SL(2,\Z)$ pieces $f_1$ and $f_3$ are determined by the middle
piece $f_2$, to prove the surjectivity of
\(
\Phi_{[I,\UU,\Eone]}\circ\operatorname{Tr} 
\) it suffices to prove the surjectivity of
	\[
	\Phi_{\UU}\circ\operatorname{Tr} : M_4(\Gamma_0^{(2)}(p)) \to M_4(\Gamma_0(p)),
	\]
	which satisfies $\theta^{(2)}(Q) \mapsto (1+p^{1-t})\,\theta^{(1)}(Q)$.
	Now the space $M_4(\Gamma_0(p))$ is spanned by the two Eisenstein series
	$E_4(\tau)$ and $E_4(p\tau)$, and by the cusp forms $S_4(\Gamma_0(p))$. We hit each.

Let~$E_8$ represent a Gram matrix of the $E_8$ root lattice.  
For $Q=E_8$ we have $\det E_8=1=p^{0}$, so $t=0$ and, since
	$\theta^{(1)}(E_8)=E_4$,
	\[
	\big(\Phi_{\UU}\circ\operatorname{Tr}\big)\big(\theta^{(2)}(E_8)\big)=(1+p)\,E_4(\tau).
	\]
	For $Q=pE_8$ we have $\det(pE_8)=p^{8}$, so $t=4$, and using $\theta^{(1)}(pE_8)(\tau)=\theta^{(1)}(E_8)(p\tau)=E_4(p\tau)$,
	$$
	\big(\Phi_{\UU}\circ\operatorname{Tr}\big)\big(\theta^{(2)}(pE_8)\big)=(1+p^{-3})\,E_4(p\tau).
	$$
	As $1+p\ne0$ and $1+p^{-3}\ne0$, the image contains $E_4(\tau)$ and $E_4(p\tau)$.
	
For the cusp part,  
it is essential for this proof to have a (nonempty) genus  
$\mathcal G$  of $8 \times 8$,  positive~definite, even quadratic 
forms of level~$p$ and square determinant, 
so that we may apply  B{\"o}cherer's Theorem~{8.1}~\cite{MR2208209}.  
One way to show the existence of such a genus $\mathcal G$ is to 
write down a well-formed genus symbol and to check the global relation, 
$\text{signature} + \sum_{p \ge 3} \text{$p$-excess} \equiv \text{oddity} \bmod 8$, 
see Theorem~{11} of \cite[pg. 383]{MR1194619}, which then promises the existence of an 
integral quadratic form with this symbol.  
For odd primes~$p$, $({+})^{8}({-})^{0}\, 1_{\infty}^{8}\, 1^{4}p^{4}$ 
is such a genus symbol with signature~$8$, $p$-excess $4(p-1)$, and oddity~$0$.  
For~$p=2$, we may use $({+})^{8}({-})^{0}\, 1_{\infty}^{4}2_{\infty}^{4}$ 
with signature~$8$, and oddity~$0$.  
Integral forms with this symbol necessarily have level~$p$ and determinant~$p^4$ 
because the largest scale factor is~$p$ and its constituent has dimension~$4$.  
	
	Every $Q\in\mathcal G$ has $\det Q=p^{4}$, so $t=2$ and
	$(\Phi_{\UU}\circ\operatorname{Tr})(\theta^{(2)}(Q))=(1+p^{-1})\theta^{(1)}(Q)$.  
Since $S_4(\SL(2,\Z))=\{0\}$
	there are no oldforms, so $S_4(\Gamma_0(p))=S_4(\Gamma_0(p))^{\new}$, and by B\"ocherer's solution of the
	genus form of the Basis Problem for squarefree level \cite[Theorem~8.1]{MR2208209}, the theta series
	$\theta^{(1)}(Q)$ for $Q\in\mathcal G$ span $S_4(\Gamma_0(p))^{\new}$.  Thus any $g\in S_4(\Gamma_0(p))$ is
	$g=\sum_j c_j\,\theta^{(1)}(Q_j)$ with $Q_j\in\mathcal G$, and setting
	$\theta=\sum_j c_j\,\theta^{(2)}(Q_j)\in M_4(\Gamma_0^{(2)}(p))$ gives
\[
	\big(\Phi_{\UU}\circ\operatorname{Tr}\big)(\theta)=	\Phi\big( \operatorname{Tr} (\theta)\vert \UU\big)	= \sum_j c_j\, 	\Phi_{\UU}\big( \operatorname{Tr}\big(\theta^{(2)}(Q_j)\big) \big)=\sum_j c_j\,(1+p^{-1})\,\theta^{(1)}(Q_j)=(1+p^{-1})\,g,
	\]
and this recovers $g$ using $1+p^{-1}\ne 0$.    
Hence $\Phi_{\UU}\circ\operatorname{Tr}$ is onto $M_4(\Gamma_0(p))$,
	so  the map $\Phi_{[I,\UU,\Eone]}\circ\operatorname{Tr}$ is onto $M_4(\Bd(\Gamma_0'(p)))$ and  $\Phi_{[I,\UU,\Eone]}$ is onto.  This completes the case $k=4$ and the proof.
\end{proof}

For primes $p>5$ we have $\dim S_4(\Gamma_0'(p)) >0$ and we cannot use the 
weight four space of cusp forms to automatically know that the weight two space of cusp forms is trivial.  So $p=5$ seems a natural place to stop.  
\smallskip

{\em Errata in \cite{PoorYuen2013}.\/}   

\noindent 
Read 
``$(\Z/\lcm(q,\ell/q) \Z)^{\times}/\{\pm 1\}$" 
for 
``$(\Z/\ell \Z)^{\times}$" on page~{448}, lines~{9} and~{13}.   

\noindent 
Read 
``$(\Z/\lcm(q,\ell/q) \Z)^{\times}/\{\pm 1\}$" 
for 
``$(\Z/\ell \Z)^{\times}/\{\pm 1\}$" on page~{449}, line~{24}, 
page~{450}, line~{7}, page~{456}, lines~{2} and~{4}.

\noindent 
Omit the incorrect sentence, 
``Furthermore, \ldots inside $\Gamma \backslash \Gr_{\Q}^{\text{\rm iso}}(2n,n)$"   
on page~{451}, lines~{17-18}.

\noindent 
Read 
``For even weights~$k$, the usual map \ldots"  
for 
``The usual map \ldots"   
on page~{452}, lines~{19-20}. 

\noindent 
Read 
``$\Phi^{(n-r)}(f\vert \delta)=(\text{unit}_{\delta})\left(\Phi^{(n-r)}(f)\right)\vert \omega_{n,r}$"  
for 
``$\Phi^{(n-r)}(f\vert \delta)=\left(\Phi^{(n-r)}(f)\right)\vert \omega_{n,r}$"   
on page~{452}, line~{22}.

\noindent 
Read 
``$k>2n$"  
for 
``$k>4$"   
on page~{452}, line~{31}.  

\noindent 
Read 
``$\Cone(m)\iota_{2,1}(D) \in K(N) \ldots$"  
for 
``$\iota_{2,1}(D) \in K(N) \ldots$"   
on page~{461}, line~{5}.   
\vskip0.1in

{\em Errata in \cite{bpy16}.\/} 

\noindent 
Read 
``$ 6^{++_5}_{--}$"  
for 
``$6^{{++}_4}_{{--}_2}$"   
on page~{649}, line~{14}.

\noindent 
Read 
``$\Gamma_1(3)$ but satisfying"  
for 
``$\Gamma_0(3)$ but satisfying"   
on page~{687}, line~{14}.

			\bibliographystyle{plain}
				\bibliography{Ks.bib}

\end{document}